\documentclass[11pt]{amsart}

\usepackage{geometry}
\usepackage{graphicx}
\usepackage{float} 
\usepackage{amssymb}
\usepackage{amsthm}
\usepackage{pdflscape}
\usepackage{algorithm}
\usepackage{algpseudocode}
\usepackage{mdframed}            % required by \solproof below
\usepackage{hyperref}            % load last
\usepackage{cleveref}
\usepackage{cite}

\usepackage{array,multirow,hhline}
\usepackage[table]{xcolor}

\usepackage{tikz}
\usetikzlibrary{arrows.meta,positioning}
\definecolor{hcol}{HTML}{534AB7}
\definecolor{vcol}{HTML}{0F6E56}
\newcolumntype{?}{!{\vrule width 1.2pt}}
\definecolor{fromw}{HTML}{E6F1FB}
\definecolor{fromv}{HTML}{E1F5EE}

\newcolumntype{A}{>{\centering\arraybackslash}m{1.45cm}}
\newcolumntype{Y}{>{\centering\arraybackslash}m{0.048\linewidth}}
\newcommand{\W}{\cellcolor{fromw}}
\newcommand{\V}{\cellcolor{fromv}}
\newcolumntype{I}{!{\color{black}\vrule width 0.7pt}}
\newcolumntype{L}[1]{>{\raggedright\arraybackslash}m{#1}}
\newcolumntype{C}[1]{>{\centering\arraybackslash}m{#1}}

\makeatletter
\renewcommand{\subsubsection}{%
  \@startsection{subsubsection}{3}%
  \z@{.7\linespacing\@plus\linespacing}{.3\linespacing}%
  {\normalfont\large\bfseries\boldmath}%
}
\makeatother

\newcommand{\CC}{\mathbb{C}}

\newcommand{\NN}{\mathbb{N}}

\newcommand{\RR}{\mathbb{R}}

\newcommand{\calD}{{\mathcal D}}

\newcommand{\calG}{{\mathcal G}}

\newcommand{\calM}{{\mathcal M}}

\newcommand{\calP}{{\mathcal P}}

\newcommand{\calV}{{\mathcal V}}

\newcommand{\eps}{\epsilon}

\renewcommand{\epsilon}{\varepsilon}   % safe: expansion happens at use time

\DeclareMathOperator{\ind}{ind}

\renewcommand{\Im}{\operatorname{Im}}
\renewcommand{\Re}{\operatorname{Re}}

\renewcommand{\phi}{\varphi}

\newcommand{\tlz}{\tilde{z}}

\newcommand{\hr}{\hat{r}}

\newcommand{\ha}{\hat{a}}
\newcommand{\hd}{\hat{\Delta}}

\newcommand{\tep}{\tilde{\epsilon}}
\newcommand{\lep}{\log\epsilon}

\newcommand{\C}{\mathbb C}

\DeclareMathOperator{\supp}{supp}

\theoremstyle{plain}
\newtheorem{thm}{Theorem}
\newtheorem{prop}{Proposition}[section]
\newtheorem{lemma}{Lemma}[section]

\theoremstyle{definition}

\newtheorem{rk}{Remark}[section]

\numberwithin{equation}{section}

\title{Scattering poles for thin Helmholtz resonators}
\author[A. Yusaini]{Alia Yusaini}
\email{yusaini.a@northeastern.edu}
\address{Department of Mathematics, Northeastern University, Boston, MA 02115}

 \author[X. Zhu]{Xuwen Zhu}
   \email{x.zhu@northeastern.edu} 
   \address{Department of Mathematics, Northeastern University, Boston, MA 02115}

\begin{document}

\begin{abstract}
A thin Helmholtz resonator is a cavity constructed from a closed curve in $ \mathbb R^2 $ from which an opening $\Gamma_\eps$ of size $ 0 < \varepsilon \ll 1$ is cut out. We show that the scattering poles/resonances of the Dirichlet Laplacian on $ \mathbb R^2 
\setminus \Gamma_\varepsilon $ converge to the Dirichlet eigenvalues of the interior of the original curve. We use 
 the geometric resolution of singularities/blow ups to obtain the complete asymptotic expansions  of the resonance and its corresponding state as $ \varepsilon \to 0 $. This extends and clarifies the results of Gadyl'shin \cite{Gad92} and provides a precise mathematical description of recent numerics by
 Bruno--Santana--Trefethen~\cite{bruno2024evaluationresonancesadaptivityaaa}. 
%problem regarding the resonances of a smooth closed domain with a small aperture of size $\epsilon$. As $\epsilon \to 0$, a resonance converges to a Dirichlet eigenvalue of the interior. In this paper we use the geometric blow up technique to obtain the complete asymptotic expansions of the resonance and state, which generalizes from the planar case in~\cite{Gad92}. We also prove the polyhomogeneity of the solutions on the fully resolved space, which gives a geometric explanation of how the interior and exterior physical waves interact through the small aperture.
\end{abstract}

\maketitle

%\tableofcontents 

\section{Introduction}
%We will discuss the Helmholtz resonator problem, which studies the resonances of a smooth simply connected closed domain with a small aperture.  
Let $\Gamma\subset\RR^2$ be a $C^\infty$ simple closed curve, and let
$\Omega$ be its bounded interior. Suppose  $ \mathbf 0 := (0,0) \in \Gamma$, and $\Gamma$ is tangent to the real line at $ \mathbf 0$. Then, near $ \mathbf 0 $, $ \Gamma $ is given by  $\gamma(x)=(x, f(x))$, $f(0)=f'(0)=0$. The thin Helmholtz resonator is given by
%Assume the inner pointing normal vector for $\Omega$ at $\mathbf 0 $ points up. Fix $c_1<0<c_2$, we  remove an aperture near $\b\mathbf 0 $, 
% $$
% I_{\epsilon}:=\{\gamma(x): c_1 \epsilon <x < c_2\epsilon\}
% $$ 
% to obtain an open screen
\begin{equation}
 \Omega_\varepsilon := \mathbb R^2 \setminus \Gamma_\varepsilon , \ \ \ \   \Gamma_\epsilon:=\Gamma\setminus I_\epsilon, \ \ \ \ 
    I_{\epsilon}:=\{\gamma(x): c_1 \epsilon <x < c_2\epsilon\}.
\end{equation}
The scattering resonances of $ \Omega_\varepsilon $ are defined as the poles of the meromorphic continuation of the Green function (see~\cite{dyatzwo}) and have been an object of many studies in mathematics, physics and numerical analysis -- see \S~\ref{s:literature}. Our first result is 
\begin{thm}\label{thm:main}
Suppose $ \lambda_0 > 0 $ is a simple eigenvalue of the Dirichlet problem in $ \Omega $. For $ 0 < \varepsilon \ll 1 $, 
and fixed $ \delta > 0 $, 
$ D ( \lambda_0 , \delta )$ contains 
a single algebraically simple scattering pole $ \lambda_\varepsilon$, and 
\begin{equation}\label{eq:main-expansion}
 \lambda_\eps\sim\lambda_0+
 \sum_{j\ge2}\sum_{0\le p\le\lfloor(j-2)/2\rfloor}
       \lambda_{jp}\eps^j(\log\eps)^p.
\end{equation}
The terms in the expansion are given in~\eqref{eq:main-lambda2} and depend on the 
structure of the eigenfunction of $ \lambda_0 $. 
\end{thm}
\begin{figure}[!b]
  \centering
  \includegraphics[width=0.83\linewidth]{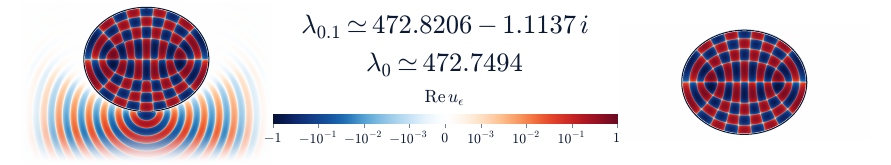}
  \caption{Real part of a resonant state of an ellipse with gap $|x|<0.1$
    (left) and the limiting eigenfunction (right). See a movie \href{https://youtu.be/z5sawfZpZQk}{here}.}
  \label{fig:ellipse}
\end{figure}

A striking feature already present in the work of Gadyl'shin \cite{Gad92} and rediscovered numerically by 
Bruno--Santana--Trefethen~\cite{bruno2024evaluationresonancesadaptivityaaa} is that $ \lambda_{20} \neq 0 $ generically but vanishes when a nodal line of the eigenfunction lands at the opening -- see discussion in \S~\ref{ss:intro-resonance}. In this paper we give recursive construction of the coefficients of expansion and explicit formulas for the highest logarithmic coefficients, providing a theoretical validation of the observation in~\cite[\S 6.4]{bruno2024evaluationresonancesadaptivityaaa}. Our formulas also reveal a finer structure of the expansion, proving the existence of logarithmic terms for generic cases.

Our analysis also provides a detailed description of resonant states explaining the behaviors seen in \cref{fig:numerical_lambda_41}\footnote{See also the numerical simulation in a movie  \href{https://youtu.be/z5sawfZpZQk}{https://youtu.be/z5sawfZpZQk} }. 
The formulation depends on the formalism of resolution of singularities introduced in \S \ref{s:blowup} and inspired by 
Melrose's approach to analysis on singular spaces~\cite{melrose1993atiyah, melrose1996differential}, see for instance \cite{MelroseZhu2018, MazzeoZhu1}. 
\begin{thm}\label{thm:polyhomogeneous}
    Let $\mathcal M$ be the  total space  obtained by blow up of $\RR^2\times [0,\epsilon_0)_\eps$ resolving the
collision and the two moving tip curves, as specified in
Section~\ref{s:blowup}. Normalize the resonant state by $q^*u_\eps=1$, where $q$ is chosen as
in Section~\ref{ss:grushin}. Then $u_\epsilon$ is polyhomogeneous conormal on $\mathcal M$.
Its index families are given by
\begin{equation}\label{eq:joint-index-family}
\begin{aligned}
 E_F&=\{(k,q):k\ge1,\ 0\le q\le\lfloor(k-1)/2\rfloor\},\\
 E_O&=\{(j,p):j\ge0,\ 0\le p\le
                \max(0,\lfloor(j-2)/2\rfloor)\},\\
 E_{T}&=\{(n/2,0):n\ge1\},\qquad
 E_{S}=\{(n,0):n\ge1\}.
\end{aligned}
\end{equation}
\end{thm}
The resolved space gives full geometric and analytic information on the degeneration of $u_\eps$. The central bubble $F$, obtained by zooming in near the opening, 
carries the geometric information on the interaction between the exterior and interior waves. Analytically, the boundary faces in $\calM$ introduce new polar coordinates for the resonance and resonant state expansions near the opening and two tips,  and we show that these are the appropriate coordinates for the full description of regularity. The resolution of singularity approach applies uniformly to any smooth curve $\Gamma$, which fully recovers
the expansion in the flat aperture case  by Gadyl'shin~\cite{Gad92}. The complete expansions in the curved case explicitly reveal the appearance of curvature terms,  which was mentioned briefly in the end of~\cite{Gad92}. See more discussion in~\S\ref{ss:resolution}. 

\subsection{Mathematical formulation} 
\begin{figure}[h]
    \centering
    \includegraphics[width=0.8\linewidth]{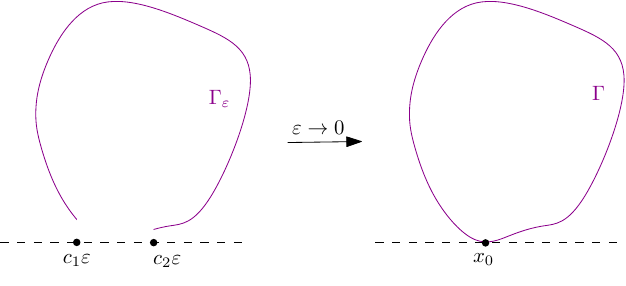}
    \caption{For $\epsilon>0$, we remove from $\Gamma$ the part  near $\mathbf 0 $ lying in the interval $(c_1\epsilon, c_2\epsilon)$ so that the boundary is the open curve $\Gamma_\epsilon= \Gamma \backslash I_\epsilon$. As $\epsilon \to 0$, the aperture shrinks near $x_0$, eventually at $\epsilon=0$ making the boundary a closed curve.} 
    \label{fig:aperture_growing}
\end{figure}

We now give the PDE set up for this model. Recall the Helmholtz resonator is given by $\Omega_\eps=\RR^2\setminus \Gamma_\eps$ (see Figure~\ref{fig:aperture_growing}). 
Denote the Dirichlet Laplacian on $\Omega_\epsilon$ as $\Delta_\epsilon$, we will solve for the resonance pole and the resonant state $(\lambda_\eps, u_\eps)$ satisfying
\begin{equation}\label{eq:original}
   \left\{ \begin{aligned}
        &(-\Delta_\epsilon-\lambda_\epsilon)u_\epsilon|_{\Omega_\epsilon} = 0\\
        &u_\epsilon|_{\Gamma_\epsilon}=0\\
        &u_\epsilon \text{ outgoing }
    \end{aligned}
    \right. .
\end{equation}
Here outgoing is understood by meromorphic continuation of the outgoing resolvent, equivalently by the outgoing Hankel expansion. For real positive spectral parameter it is the usual Sommerfeld condition $r^{1/2}(\partial_r u_\epsilon-i\sqrt{\lambda_\epsilon} u_\epsilon)\rightarrow 0$ as $r\rightarrow\infty$. 

\subsection{Expansion of resonance pole}\label{ss:intro-resonance} Recall $u_0$ is the simple eigenfunction of $\Omega$ near where the expansion is obtained. Put
\begin{equation}\label{eq:normalization-data}
 N=\int_\Omega u_0^2,\qquad a=(c_2-c_1)/2, \qquad
 b(x)=\partial_\nu u_0(\gamma(x)),\qquad \beta=-b(0),
\end{equation}
where $\nu$ is the outward cavity normal. Then in the expansion of $\lambda_\eps$ in ~\eqref{eq:main-expansion} we obtain explicit formula for the first two terms and 
top logarithm coefficients
\begin{equation}\label{eq:main-lambda2}
\begin{aligned}
    \lambda_{20}=-\frac{\pi a^2\beta^2}{4N},\qquad 
 \lambda_{30}=\frac{\pi a^2 (c_1+c_2)}{4N}\beta b'(0), \\
 \lambda_{41}=\frac{\pi\lambda_0a^4\beta^2}{16N},\qquad
 \lambda_{2n+2,n}=-\frac{\pi a^2\beta^2}{4N}
                   \left(-\frac{\lambda_0a^2}{4}\right)^n.
\end{aligned}
\end{equation}
The formula explicitly shows that, when $\beta=0$, $\lambda_{2n+2, n}=0$. A special case occurs when the nodal line of $u_0$ goes through $\bf 0$ and the opening is centered with $c_1=-c_2$, then the expansion of $\lambda_\eps$ is given by $\lambda_0  + \lambda_{40}\eps^4 + o(\eps^4)$, which gives a theoretical explanation for the numerical evidence in~\cite[Section 6.4]{bruno2024evaluationresonancesadaptivityaaa}.

\begin{figure}
        \begin{minipage}[b]{0.49\textwidth}
        \centering
        \includegraphics[width=0.9\linewidth]{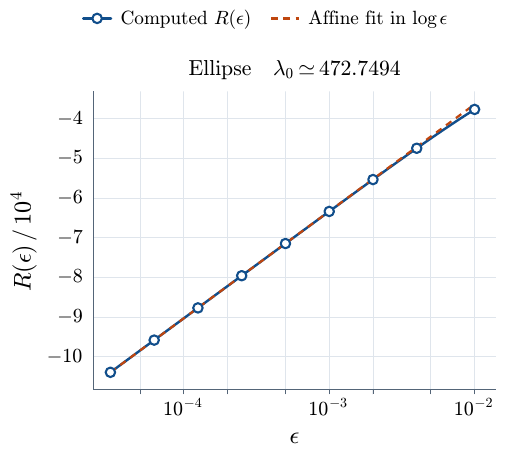}
    \caption{Take the ellipse in Figure~\ref{fig:ellipse} and a symmetric opening. Define $R(\epsilon):= \frac{\Re \lambda_\epsilon- \lambda_0 - \epsilon^2 \lambda_{20}}{\epsilon^4}$. The expansion in~\eqref{eq:main-lambda2} predicts $R(\epsilon)\sim \lambda_{41}\log \eps + \lambda_{40} + o(1)$.  In this plot we see a nonzero slope $R(\eps)/\log \eps$, which matches $\lambda_{41}\neq 0$.}
    \label{fig:numerical_lambda_41}
    \end{minipage}
    \begin{minipage}[b]{0.49\textwidth}
    \centering
        \includegraphics[width=\linewidth]{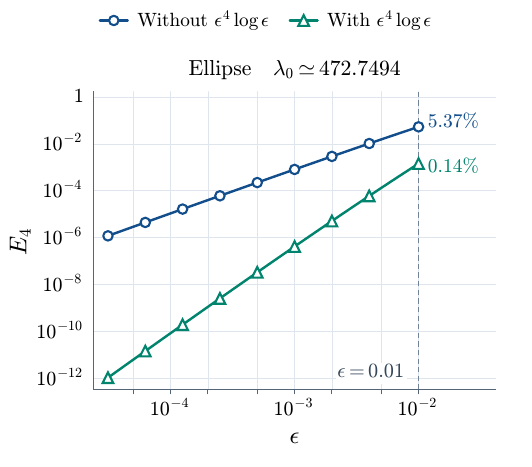}
    \caption{We compare the relative error $E_4$ defined in~\eqref{eq:E4} with and without $\lambda_{41}$ term in the expansion. The inclusion of $\eps^4 \log \epsilon$ term consistently reduces the relative error $E_4$ over the sampled range of $\epsilon$. }
    \label{fig:E4_error}
    \end{minipage}
 \end{figure}

On the other hand, the formula above also shows that, for generic cases, the expansions of $\lambda_\eps$ and $u_\eps$ contain nonzero logarithmic terms. To obtain a good numerical approximation one needs to include such terms. As an example, take the ellipse in Figure~\ref{fig:ellipse} and eigenvalue $\lambda_0\approx 472.7494$ and consider the expansion of $\lambda_\eps$ up to the 4th order, where the first nonzero log term is predicted to appear.
Comparing with numerically computed $\lambda_\eps$, Figures~\ref{fig:numerical_lambda_41} and~\ref{fig:E4_error} show that it is essential to include the $\lambda_{41} \eps^4 \log \eps$ term in the expansion.
As illustrated in \cref{fig:numerical_lambda_41}, we can numerically recover the existence of $\lambda_{41}\epsilon^4\log \epsilon$ term.

Let $P_4 $ be the expansion through order $4$ without $\eps^4 \log \eps$ term  and $\hat{P}_4$ with $\eps^4 \log \eps$ term. Let $E_4$ denote the relative error of $P_4$ and $\hat{P}_4$ with $\lambda_\epsilon$,
\begin{equation}\label{eq:E4}
    E_4(P) = \frac{|P-\lambda_\eps|}{|\lambda_\eps- \lambda_0|}.
\end{equation}
In Figure~\cref{fig:E4_error}, we can see the substantial effect on the relative error $E_4$ by including $\lambda_{41}$. For example, when $\epsilon =0.01$, incorporating the log terms reduces the relative error from $5.37\%$ to $0.14 \%$.

\subsection{Resolution of singularities}\label{ss:resolution}
The physical motivation for this problem is the model of Helmholtz resonator, which is a cavity communicating with its surroundings
through a small opening or neck.   Besides the low frequency ``breathing'' mode~\cite{brandao2020asymptotic}, a nearly closed cavity also has resonances associated with
its nonzero standing-wave frequencies; these approach the corresponding frequencies of the sealed
cavity~\cite{bigg1982two}, which is what we study in this paper.  Consider a standing wave of the sealed cavity $\Omega$. If we open a small gap, that oscillation can generate waves in the exterior. Energy initially concentrated in the cavity gradually leaves through the aperture. 

Using the blow up technique (see \cite{melrose1996differential}), we can show explicitly how the "leakage" happens. The collision face $F$ is obtained by continuously zooming in near the opening, where the moving boundary $\gamma(x)$ extends to two half lines on $F$, see\S\ref{s:blowup} for details. It is expected that when $\epsilon$ goes to 0 this face will capture the exchange of information through the opening. In our blow up analysis, it is straightforward to see how the interior data and exterior data communicate, as they serve as the upper and lower half boundary data for the model equation on $F$. 

The blow up construction also applies to any curved cases, where we see the same front face $F$, as any boundary curvature of $\gamma(x)$ disappears in the limit. On the other hand, the curvature shows up in the boundary conditions on the two half lines on $F$. This way we give a uniform treatment for all smooth curves, and fully recovers the flat case obtained in~\cite{Gad92}.

We also introduce the second blow up near the moving tips, and cut  $\Gamma_\eps$ to get separate screens. This construction uniformly extends to the front face $F$, and  gives an explicit explanation for the regularity of half-integer solutions near the tips.

In our analysis we construct explicitly the expansions of $u_\eps$ near all the boundary faces in $\calM$. Recall a pair $(a,p)$ in the index set means a term $\rho^a(\log\rho)^p$ in the expansion near a boundary face with a boundary defining function $\rho$. 
Being polyhomogeneous means all face expansions agree at their intersections and have full mixed
remainder estimates after applying boundary vector
fields. The geometric construction $\calM$ is equivalent to introduction of new suitable coordinates, and it is under these coordinates we get the full regularity of $u_\eps$.

\subsection{Structure of the paper}

The paper is structured as follows. In Section~\ref{s:literature} we discuss relevant literature. In Section~\ref{s:grushin} we construct the complex scaled operator and the Grushin version, and discuss its inverse on the proper domain. In Section~\ref{s:blowup} we construct the blow up space $\calM$. In Section~\ref{sec: equation_faces} we compute the equations on boundary faces near the corner, which will be used to obtain the approximate solution and all the indices. In Section~\ref{sec: sol_ff} we discuss the solutions on the front face $F$ and relevant mapping properties. In Section~\ref{sec: iteration_process} we iteratively solve for the approximate solution on the boundary faces. In Section~\ref{sec:exact} we obtain the exact solution by correcting the approximate solution and prove Theorem~\ref{thm:main} and~\ref{thm:polyhomogeneous}. We also include two appendices, ~\ref{appendix:firstfour} for detailed computation for the first four rounds of coefficients given in the iteration of Section~\ref{sec: iteration_process} and Appendix~\ref{appendix:circle} for explicit data applied to the case when $\Gamma$ is a circle.

\noindent\textbf{Acknowledgment:} We would like to thank Maciej Zworski and Semyon Dyatlov for suggesting the problem, generously sharing their insights and sharing their notes on the Grushin operator invertibility which we followed in Section~\ref{s:grushin}. We also would like to thank Richard Melrose and Peter Hintz for all the helpful discussions, in particular for the full blow up construction. The second author is supported by NSF DMS-2305363 and DMS-2602782.

\noindent\textbf{AI disclosure:} ChatGPT-6 Pro was used to (1) compute and check the general iteration formula in Section~\ref{sec: iteration_process} after the authors set up the iteration process and calculated the first four rounds by hand in Appendix~\ref{appendix:firstfour}; (2) do all the detailed computations involving  local vector fields In the proofs for conormality and polyhomogeneity in Section~\ref{sec:exact}; (3) generate the explicit expansion coefficient formula~\eqref{eq:vw-all-lambda-recursion}; (4)  proofread the draft and fix inconsistency. ChatGPT 6.3 Astra was used to generate the plots  \cref{fig:numerical_lambda_41} and \cref{fig:E4_error} and refine the description of the plots. 
Claude Opus 5.5 was used to generate \cref{fig:u_epsilon} and \cref{fig:lambda_epsilon}, search for literature, editing of the blow-up diagrams and assists with deriving the explicit computation of the coefficients of the example $\Gamma=\{|w-i|=1\}$ in the appendix. 

\section{Related literature}\label{s:literature}
The problem we are solving in this paper has the same setup as the planar case described in Gadyl’shin's paper~\cite{Gad92}, among other related settings studied by the same author~\cite{GadylshinIlin1998, gadylshin1992helmholtz, Gad922, GadylshinPiatnitskiChechkin2018}. In his paper Gadyl’shin constructed the asymptotics of $\lambda_\epsilon$ near $\lambda_0$ using the method of matched asymptotics expansion. We recover Gadyl’shin’s results using blow-up constructions, Grushin framework \cite{sjoestrand2003} and complex scaling \cite{dyatzwo} instead. The existence of the resonance near the closed-cavity eigenvalues is discussed in \cite{beale73, Petras1975FAA}. 

Other approaches to this problem include layer potential methods along with the generalised Rouch\`e theorem  of Gohberg and Sigal ~\cite{ammari2009layer}, and zero-width aperture model of Popov ~\cite{YuPopov_1992}, which replaces the aperture by a point interaction constructed from self-adjoint extensions and computes the leading term of each resonance for a Neumann wall problem. 

There is extensive literature on how eigenvalues change under perturbations of the boundary or the boundary conditions. When the operator depends analytically on a parameter and acts on a fixed space, eigenvalues can be treated by regular perturbation theory~\cite{rellich1969perturbation, Kato1995, HillairetJudge2010, HillairetJudge2011}. In our problem, however, the domain itself changes with $\epsilon$, so the perturbation is singular. Both singular and regular perturbation problems of the Laplacian are also explored in ~\cite{ammari2009layer}. 

Singular perturbation problems are also extensively studied, but we would especially like to highlight the works of Ozawa–Roppongi ~\cite{Ozawa1992Singular,OzawaRoppongi1992} and Maz’ya et. al.~\cite{mazya1985asymptotic}. Ozawa and Roppongi ~\cite{Ozawa1992Singular, OzawaRoppongi1992} removes a small ball $B_\epsilon(x_0)$ around an interior point $x_0$ along with adding a Robin boundary condition on this ball. Maz’ya et al. ~\cite{mazya1985asymptotic} also removes $B_\epsilon(x_0)$ ball around an interior point $x_0$, but deals a few combinations of Dirichlet and Neumann boundary conditions between the original boundary and the ball. In both of these settings, the spectrum stays real. However, in our case, the removal of a piece of the boundary turns the eigenvalues into resonances. 

Another variation of this problem using thick walls where the interior part of the domain and the exterior part of the domain does not share the same wall is explored in ~\cite{Arsenev1972, SanchezPalencia1980, Petras1975, DuyckaertsGrigisMartinez2016} as opposed to our problem where the interior and exterior share the same wall. 

Resonance problems of this type have also been extensively studied numerically. By reducing the problem into nonlinear eigenvalue problems (NEP), Bruno et al.~\cite{bruno2024evaluationresonancesadaptivityaaa} obtained numerical realization using an adaptive eigenvalue search strategy based on AAA rational approximation combined with secant-method refinement, see also~\cite{EldarBoundary, alves2024wave,el2020rational,misawa2017boundary,steinbach2012convergence,zhao2015robust}.

The blow-up method has seen wide applications ~\cite{albin18,hassell1995analytic,  MelroseZhu2018, schroers2021dkgravitationalinstantonssuperpositions}, and for resonance and eigenvalue degeneration problems we highlight the work of Grieser~\cite{grieser17} and Hintz-Moser~\cite{hintz2025}. In \cite{grieser17}, Grieser explains the construction of quasimodes using manifolds with corners and the blow-up construction. Hintz and Moser~\cite{hintz2025} show that simple eigenvalues of a particle in a well of depth $h^{-2}$ depend smoothly on h down to $h=0$, by constructing $O(h^\infty)$ quasimodes on a blown-up space and correcting them with a contraction mapping argument. Our approach has the similar two-step structure, adapted to resonances by complex scaling and a Grushin problem. We also mention \cite{schroers2021dkgravitationalinstantonssuperpositions, MelroseZhu2018, MazzeoZhu1} for applications of the blow-up method in other geometric settings, in particular the polyhomogeneity argument in our paper follows the same strategy in~\cite{MazzeoZhu1}.

\section{A Grushin operator with complex scaling}\label{s:grushin}

 In this section we perform two operations on  the operator in~\eqref{eq:original}. We first  use the standard complex scaling method, converting the resonances into eigenvalues for a non-self-adjoint operator. To uniformly deal with the eigenvalues, we construct a Grushin system and prove the uniform invertibility, of which the main ingredient is a trace estimate on the shrinking aperture.  We also carefully describe the actual operator domain, which is a subspace of usual $H_0^1$ domain using the graph norm.

\subsection{Exterior complex scaling and the operator domain}
To study the invertibility of this operator, we introduce the following space (identified with $H_0^1(\Omega_\eps))$:
\begin{equation}
    V_\epsilon := \{u\in H^1(\RR^2): \ u|_{\Gamma_\epsilon}=0\}.
\end{equation}
Note this is a subspace of $H^1$ with the same norm.

\begin{rk}
     Note that the solutions will be smooth away from $\Gamma_\epsilon$ following usual elliptic regularity, however near the ends of the slit we need to include singular functions modelled by local expansions $r^{1/2}\sin(\vartheta/2)$, which explains why the domain $V_\epsilon$ is defined as a subspace of $H^1$ rather than $H^2(\RR^2)$.   
\end{rk}

Choose $R_0<R_1$ with $\overline\Omega\subset B(R_0)$ and fix a sufficiently
small angle $\theta>0$.  An exterior analytic distortion is the identity
on $B(R_0)$ and equals $x\mapsto e^{i\theta}x$ for $|x|>R_1$.
After the usual pullback~\cite[Definition 4.31]{dyatzwo} we denote the resulting closed operator on the
fixed space $L^2(\mathbb R^2)$ by $A_{\epsilon,\theta}$.
It is $-\Delta$ near the screen and $e^{-2i\theta}(-\Delta)$ at infinity.
Using the $L^2$ pairing, the weak realization
is the bounded map
\[
 A_{\eps,\theta}^{\mathrm w}:V_\eps\longrightarrow V_\eps^*,
 \qquad
 \langle A_{\eps,\theta}^{\mathrm w}u,v\rangle
       =a_{\eps,\theta}(u,v),
\]
where $V_\eps^*$ is the anti-dual. The $L^2$ pairing is linear in its first argument, and $f\in L^2$ is identified with the functional $v\mapsto(f,v)_{L^2}$. In the weak equation below, adding $M$ means adding the mass form $M(u,v)_{L^2}$.

For a small fixed $\theta$ the coefficients in $A_{\eps, \theta}$ are bounded perturbations
of the Euclidean Laplacian, so there are constants $c,C,M>0$,
independent of $\epsilon$, such that
\begin{equation}\label{eq:scaled-coercivity}
 |a_{\epsilon,\theta}(u,v)|\leq C\|u\|_{H^1}\|v\|_{H^1},\qquad
 \operatorname{Re}\big(a_{\epsilon,\theta}(u,u)+M\|u\|_{L^2}^2\big)
       \geq c\|u\|_{H^1}^2.
\end{equation}
Consequently the weak operator
\begin{equation}\label{eq:shifted-weak-inverse}
 B_\epsilon=A_{\epsilon,\theta}+M:
 V_\epsilon\longrightarrow V_\epsilon^*
\end{equation}
is an isomorphism with uniformly bounded inverse, by the complex
Lax--Milgram theorem.  Here $V_\epsilon^*$ denotes the space of anti-linear functionals on $V_\eps$ with respect to the $L^2$ pairing, and the norm is induced by the ambient $H^1$ norm.
Now define the scaled operator domain 
\begin{equation}
D_{\epsilon,\theta}:=\{u\in V_\eps: \exists f\in L^2(\RR^2), a_{\eps, \theta}(u,v) =(f,v)_{L^2}, \forall v\in V_\eps\}.
\end{equation} 
The norm of this space  is the graph norm
\begin{equation}
    \|h\|_{{\rm gr},\eps}=\|h\|_{H^1}+\|A_{\eps,\theta}h\|_{L^2}
\end{equation}
which uniformly controls $H^1$ by \eqref{eq:scaled-coercivity}.

The black-box complex-scaling theorem applies to this Dirichlet screen
operator: its localized resolvent is compact because the energy estimate
maps $L^2$ into $H^1$ and the restriction to a fixed ball is compact in
$L^2$.  Thus $A_{\epsilon,\theta}-z$ is Fredholm of index zero for $z$ in
a sufficiently small fixed disk about $\lambda_0$, disjoint from the
rotated essential spectrum $e^{-2i\theta}[0,\infty)$.  Its discrete
eigenvalues  are precisely the outgoing resonances  of the unscaled operator with multiplicities; see
\cite[Theorems~4.36--4.38]{dyatzwo}. The unscaled resonant state belongs to $H^1_{\mathrm{loc}}(\Omega_\epsilon)$
with zero screen trace while  the scaled state belongs to $D_{\epsilon,\theta}$. 

\subsection{The limiting Grushin problem}\label{ss:grushin}
Recall for the enclosed domain $\Omega$, we start with the eigenvalue and eigenfunction
\[
 -\Delta u_0=\lambda_0u_0,\quad u_0|_\Gamma=0,\quad
 N=\|u_0\|_{L^2(\Omega)}^2>0,
\]
where $\lambda_0$ is simple and $u_0$ is real.  Fix a real
$q\in C_c^\infty(\Omega)$ with $(u_0,q)=1$, and extend $q,u_0$ by zero
outside $\Omega$.  Write $q^*u=(u,q)$ and define the Grushin operator
\begin{equation}\label{eq:grushin-corrected}
 \mathcal P_\epsilon(z)=
 \begin{pmatrix}A_{\epsilon,\theta}-z&q\\q^*&0\end{pmatrix}:
 D_{\epsilon,\theta}\oplus\mathbb C
 \longrightarrow L^2(\mathbb R^2)\oplus\mathbb C.
\end{equation}
At $\epsilon=0$ the operator decouples into the bounded interior and the
unbounded exterior $E=\mathbb R^2\setminus\overline\Omega$.
The exterior Dirichlet problem has no outgoing homogeneous solution at
the positive real frequency $\sqrt{\lambda_0}$: Green's identity and the
radiation condition give zero far field, Rellich's lemma gives zero in
the far exterior, and unique continuation gives zero throughout $E$.
Together with Fredholm index zero and complex scaling, this proves that
$A_{0,\theta}|_E-z$ is invertible in a disk about $\lambda_0$, see~\cite[Example 1 on Page 261]{dyatzwo}.

The interior Grushin problem is invertible at $\lambda_0$ directly.
For given $(f,c)$ its scalar component is $a=(f,u_0)$.
Let $R_\perp$ be the inverse of $-\Delta-\lambda_0$ on $u_0^\perp$,
with Dirichlet boundary conditions.  Since $(f-aq,u_0)=0$, set
\[
 w=R_\perp(f-aq),\qquad u=w+(c-q^*w)u_0.
\]
Then $(-\Delta-\lambda_0)u+aq=f$ and $q^*u=c$.
The same formulas with zero right-hand side prove injectivity.
The inverse is bounded, and a Neumann series in $z-\lambda_0$ gives a
holomorphic inverse in a fixed disk $U$ near $\lambda_0$.
Combining the interior and exterior inverses yields
\begin{equation}\label{eq:decoupled-inverse}
 \|u\|_{H^2(\Omega)}+\|u\|_{H^2(E)}+|a|
 \leq C(\|f\|_{L^2}+|c|),
\end{equation}
uniformly on a slightly smaller closed disk.  Note the $H^2$ norms here are
piecewise norms, since the glued $u$ lies in $H^1(\mathbb R^2)$ but
usually has a normal-derivative jump on $\Gamma$.

\subsection{The small-aperture trace estimate}
\begin{lemma}\label{lem:aperture-multiplier}
If the aperture length is $O(\epsilon)$, then
\[
 \|\mathbf 1_{I_\epsilon}h\|_{H^{-1/2}(\Gamma)}
 \leq C\epsilon\log(1/\epsilon)\|h\|_{H^{1/2}(\Gamma)}.
\]
%The product is defined by its distributional pairing with
%$H^{1/2}(\Gamma)$.
\end{lemma}
\begin{proof}
 For simplicity of notation we will prove the case for $-c_1=c_2=1$. Use the fixed graph coordinate $x$ near $x_0$ and a fixed cutoff to localize near the aperture. The smooth arclength density is a bounded multiplier on $H^{1/2}$, so the trace pairing reduces to the interval $(-\eps,\eps)\subset\RR$, with comparison constants independent of $\eps$. Translation and dilation by the fixed constants $c_1,c_2$ give the general case. With the unitary Fourier transform, for $u,v\in H^{1/2}(\RR)$ we have
    \begin{equation}
        \begin{aligned}
            |\langle 1_{I_\eps}v, u \rangle| &=(2\pi)^{-1/2}\Big|\int_\RR \int_\RR \widehat{1_{(-\epsilon, \epsilon))}}(\xi-\eta)\hat v(\eta) \overline {\hat u(\xi)} d\xi d\eta\Big|\\
            &=\frac{1}{\pi} \Big|\int_{\RR^2}  \frac{\sin(\epsilon(\xi-\eta) )}{\xi-\eta} \hat v(\eta)  \overline {\hat u(\xi)} d\xi d\eta\Big|\\
            &\leq C\int \epsilon\langle \epsilon (\xi-\eta )\rangle^{-1} |\hat v| |\hat{\bar u}| d\xi d\eta\\
            &\leq C \|v\|_{H^{1/2}(\Gamma)} \|u\|_{H^{1/2}(\Gamma)} \epsilon \Big|\int  \langle \epsilon (\xi-\eta )\rangle^{-2}\langle\xi \rangle^{-1} \langle\eta\rangle^{-1}  d\xi d\eta\Big|^{1/2}\\
            &\leq C' \epsilon \log (1/\epsilon) \|v\|_{H^{1/2}(\Gamma)} \|u\|_{H^{1/2}(\Gamma)}
            \end{aligned}
    \end{equation}
    which implies the $H^{-1/2}$ bound.
    Here we used 
    \[
 |\widehat{\mathbf 1_{(-\epsilon,\epsilon)}}(t)|
 =\Big|\sqrt{\frac2\pi}\frac{\sin(\epsilon t)}t\Big|
 \le C\epsilon\langle\epsilon t\rangle^{-1}
\]
  for the first inequality, and  Cauchy-Schwarz for the second inequality. For the last inequality we used the bound  $\int  \langle \epsilon (\xi-\eta )\rangle^{-2}\langle\xi \rangle^{-1} \langle\eta\rangle^{-1}d\xi d\eta =O(\log^2(1/\epsilon) )$. 

\end{proof}

\subsection{A right parametrix and its correction}
\begin{thm}\label{thm:uniform-grushin}
After reducing $U$ and $\epsilon_0$ if necessary,
$\mathcal P_\epsilon(z)$ is invertible for
$z\in U$ and $0\leq\epsilon<\epsilon_0$, and
\begin{equation}\label{eq:uniform-grushin-estimate}
 \|u\|_{H^1}+\|A_{\epsilon,\theta}u\|_{L^2}+|a|
 \leq C\big(\|(A_{\epsilon,\theta}-z)u+aq\|_{L^2}
                  +|q^*u|\big).
\end{equation}
Its inverse is holomorphic in $z$ and, as an operator into the common
ambient space $H^1(\mathbb R^2)\oplus\mathbb C$, satisfies
\begin{equation}\label{eq:inverse-convergence}
 \|\mathcal P_\epsilon(z)^{-1}-\mathcal P_0(z)^{-1}\|
 \leq C\epsilon\log(1/\epsilon).
\end{equation}
\end{thm}
\begin{proof}
Given $(f,c)$ let $(u_0,a)=\mathcal P_0(z)^{-1}(f,c)$.
Let $\nu_I$ and $\nu_E$ be the respective outward normals of $\Omega$ and
$E$ and put
\[
 J=\partial_{\nu_I}u_0|_\Omega+\partial_{\nu_E}u_0|_E.
\]
By \eqref{eq:decoupled-inverse} and the normal trace theorem,
$\|J\|_{H^{1/2}(\Gamma)}\leq C(\|f\|+|c|)$.
Since $u_0$ has zero trace on the whole of $\Gamma$, it belongs to
$V_\epsilon$.  Integration by parts in the two components gives, for
$v\in V_\epsilon$,
\[
 a_{\epsilon,\theta}(u_0,v)-z(u_0,v)+a(q,v)
 =(f,v)+\int_{I_\epsilon}J\overline v\,ds.
\]
Denote the last functional by $S_\epsilon\in V_\epsilon^*$.
The trace theorem and Lemma~\ref{lem:aperture-multiplier} imply
\[
 \|S_\epsilon\|_{V_\epsilon^*}
 \leq C\epsilon\log(1/\epsilon)(\|f\|+|c|).
\]
Solve $B_\epsilon W=S_\epsilon$ using
\eqref{eq:shifted-weak-inverse}.  Then
\begin{equation}\label{eq:jump-correction-small}
 \|W\|_{H^1}\leq C\epsilon\log(1/\epsilon)(\|f\|+|c|).
\end{equation}
Define $Q_\epsilon(z)(f,c)=(u_0-W,a)$.
Although neither $u_0$ nor $W$ need belong to $D_{\epsilon,\theta}$
separately, their interface distributions cancel, and
\[
 (A_{\epsilon,\theta}-z)(u_0-W)+aq=f+(z+M)W\in L^2.
\]
Thus $Q_\epsilon(z)$ takes values in the correct operator domain and
\[
 \mathcal P_\epsilon(z)Q_\epsilon(z)=I+R_\epsilon(z),\qquad
 R_\epsilon(z)(f,c)=((z+M)W,-q^*W).
\]
The norm of $R_\epsilon$ on $L^2\oplus\mathbb C$ is
$O(\epsilon\log(1/\epsilon))$.  Hence
$Q_\epsilon(z)(I+R_\epsilon(z))^{-1}$ is a bounded right inverse.
The Fredholm index of $\mathcal P_\epsilon(z)$ is zero: it is a finite
rank perturbation of the direct sum of $A_{\epsilon,\theta}-z$ and the
zero operator on the one-dimensional space $\mathbb C$.
Surjectivity therefore implies injectivity and proves invertibility.

For the parametrix output $u=u_0-W$, \eqref{eq:jump-correction-small} and
$A_{\epsilon,\theta}u=f+zu-aq+(z+M)W$ give uniform graph bounds. Apply these bounds with input $(I+R_\eps(z))^{-1}(f,c)$ to obtain \eqref{eq:uniform-grushin-estimate} for the exact inverse. Moreover, $Q_\eps-\mathcal P_0^{-1}$ and $(I+R_\eps)^{-1}-I$ are both $O(\eps\log(1/\eps))$, which proves \eqref{eq:inverse-convergence}.
Holomorphy follows from the resolvent identity for the Grushin system;
Cauchy estimates give convergence of all $z$ derivatives on smaller disks.
\end{proof}

For the differentiation in the conormality proof later, we also
need the inverse on the weak spaces. Given
$(F,c)\in V_\eps^*\oplus\C$, use the uniformly coercive shifted
operator $B_\eps=A_{\eps,\theta}+M$ from
\eqref{eq:shifted-weak-inverse} and put
\[
 \omega=B_\eps^{-1}F,\qquad
 (h,d)=\mathcal P_\eps(\zeta)^{-1}
             \bigl((\zeta+M)\omega,\ c-q^*\omega\bigr).
\]
Then $\mathcal P_\eps(\omega+h,d)=(F,c)$ weakly. Coercivity and
the theorem above yield
\begin{equation}\label{eq:merged-weak-grushin-bound}
 \|\mathcal P_\eps(\zeta)^{-1}(F,c)\|_{H^1\oplus\C}
 \le C\bigl(\|F\|_{V_\eps^*}+|c|\bigr).
\end{equation}
A weak kernel element $(h,d)$ satisfies
$A_{\eps,\theta}h=\zeta h-qd\in L^2$, hence belongs to the strong
domain and vanishes by the established invertibility. This proves
the weak inverse bound uniformly in $\eps$ and $\zeta$.

\subsection{The unique resonance}\label{ss:resonance-unique}
Define $(u_\epsilon(z),\alpha_\epsilon(z))$ by
\begin{equation}\label{eq:effective-scalar}
 \mathcal P_\epsilon(z)
    \binom{u_\epsilon(z)}{\alpha_\epsilon(z)}=\binom01.
\end{equation}
Then 
\begin{lemma}
    $A_{\epsilon,\theta}-z$ has a kernel if and only if
$\alpha_\epsilon(z)=0$.
\end{lemma} 
\begin{proof}
 A nonzero kernel vector $v$ must have
$q^*v\ne0$, because otherwise $(v,0)$ would be in the kernel of the
invertible Grushin system.  Normalizing by $q^*v$ and applying uniqueness
in \eqref{eq:effective-scalar} gives $\alpha_\epsilon(z)=0$; the converse
is immediate.
\end{proof} 

At $\epsilon=0,z=\lambda_0$, $(u_0(z),\alpha_0(z))=(u_0,0)$.
Pair the first equation with the interior eigenfunction $u_0$:
\[
 (\lambda_0-z)(u_0(z),u_0)+\alpha_0(z)=0.
\]
Consequently
\begin{equation}\label{eq:scalar-derivative-sign}
 \alpha_0'(\lambda_0)=N.
\end{equation}
Thus the derivative is $1$ when $N=1$, and is positive for the convention $A-z$ and the $+q$ Grushin column.
Uniform inverse convergence and Cauchy estimates show that, after reducing
the disk,
\begin{equation}\label{eq:scalar-bilipschitz}
 |\alpha_\epsilon'(z)-N|\leq\tfrac N2.
\end{equation}
Rouch\'e's theorem on its boundary gives exactly one zero
$\lambda_\epsilon$ in the disk, counted with multiplicity.
It is simple, and $\lambda_\epsilon\to\lambda_0$.
For any $z,w$ in this disk, integration along the straight segment and
\eqref{eq:scalar-bilipschitz} give
\begin{equation}\label{eq:scalar-zero-control}
 |\alpha_\epsilon(z)-\alpha_\epsilon(w)|\geq\tfrac N2|z-w|.
\end{equation}
Write the block inverse as
\[
 \mathcal P_\epsilon(z)^{-1}
   =\begin{pmatrix}E_\epsilon(z)&E_{+,\epsilon}(z)\\
                   E_{-,\epsilon}(z)&\alpha_\epsilon(z)\end{pmatrix}.
\]
The block inverse formula
$ (A_{\epsilon,\theta}-z)^{-1}
 =E_\epsilon(z)-E_{+,\epsilon}(z)\alpha_\epsilon(z)^{-1}E_{-,\epsilon}(z)$
also shows that this is an algebraically simple eigenvalue and hence a
simple resonance.

% Let $\epsilon< \|P(\lambda)^{-1}\|^{-1}/|{\tilde \eps}_1|$. If $\zeta= \lambda_0+ \sum_{n=1}\epsilon^n{\tilde \eps}_n$ for ${\tilde \eps}_n $ all constants, we have that the proposition is satisfied...
% We need $\|P(\lambda)-P(\zeta)\|<\|P(\lambda)^{-1}\|^{-1}$. Check maybe if our form of zeta and lambda gives me this form or not.

%$$\|P(\lambda_0)-P(\zeta)\| <|\lambda_0-\zeta\|$$
% Note $q$ and $range(-\Delta-\lambda^{0})$ is transversal which gives surjectivity. 
% Injectivity is a direct calculation with integration again $u_{0}$. 

% Suppose that $\zeta$ is close to $\lambda_0$ such that in the assumption
% Based on lemma [Lemma 6.5 Jacob Shapiro's notes.], we have that if $\|T\|<1$, $I+T$ is invertible.

% We can write $P(\zeta)$ in the form of $P(\zeta)= P(\lambda)(I + P(\lambda)^{-1}(P(\lambda)-P(\zeta)))$. Let $T = -  P(\lambda)^{-1}(P(\lambda)-P(\zeta))$. 
% $$\|T\|\leq \|P(\lambda)^{-1}\|\|P(\lambda)-P(\zeta) \|<1,$$

% giving us invertibility of $I+T$ and thus invertibility of $P(\zeta)$.

\section{The blow up space}\label{s:blowup}
To understand the behavior and expansion of the eigenfunctions, we will perform two blow ups. The first one is to separate the collision of the two tips at $\epsilon=0$. This is the main step and will produce a front face which carries all the information on how the leakage between interior and exterior happens. The second blow up is an auxillary one that we also blow up the two tips at all levels of $\epsilon$.  This is due to the fact that the solutions near the tips have half power "conical-type" terms, and to give a uniform description it is natural to introduce polar coordinates. Finally we also cut up $\Gamma_\epsilon$ for all $\epsilon$ so that the interior and exterior screens are separated, since the interior and exterior expansion does not need to match on the boundary. 
\subsection{Blow up of collision point}

Recall that we assume $x_0=(0,0) \in \RR^2$ and $\Gamma$ at $x_0$ is tangent to the real line. 
We start by blowing up the domain $M:=\RR^2_{(x,y)}\times [0, \epsilon_0)_\epsilon$ at the origin, 
 \begin{equation}
 \tilde M =[M;%[(\RR^2\backslash \Gamma_\epsilon) \times [0,\infty)_\epsilon;% 
 \{x=y=\epsilon=0\}].
 \end{equation} 
 Recall for manifolds with corners $M$, a real blow-up $[M;P]$ replaces a p-submanifold $P$  with its inward pointing normals~\cite{melrose1996differential}. It induces a blow down map $\beta: \tilde M \rightarrow M$ such that it is a diffeomorphism on $M\setminus P$. We give a detailed description of our blow up below. 

Let $\overline{\RR^2}:= \RR^2 \sqcup \mathbb{S}^1 $ be the radial compactification of $\RR^2$,  c.f.~\cite[section L1.2]{melrose25erceg}. Define the front face of the new blown-up manifold as $F :=\beta^{-1}(0)$ and identify this space with $\overline{\RR^2_{(X,Y)}}$ with $(X,Y)=\left (\frac{x}{\epsilon}, \frac{y}{\epsilon} \right )$.  Then the blowdown diffeomorphism is given by $\beta: \tilde M\setminus F \rightarrow M\setminus\{0\},  (X,Y, \epsilon) \mapsto \left (\epsilon X, \epsilon Y, \epsilon \right )$. 
\begin{rk}
Our choice of blow up will create a set of complicated boundary conditions later (see~\eqref{eq:w-bdy-left} to~\eqref{eq:w-bdy-right}). There is another choice of blow up corresponding to "flattening the boundary" $(X,Y) = (\frac{x}{\epsilon}, \frac{y-f(x)}{\epsilon})$, which simplifies the boundary condition but makes the right hand side of the equation complicated. Either blow up would generate the same format of expansions.
\end{rk}

Take a local graph representation of $\Gamma$ near $x_0$ as $(x,f(x))$. The endpoints of  $\Gamma_\epsilon$ are $(c_i\epsilon, f(c_i \epsilon)), i=1,2$ for any small $\epsilon>0$. Near the front face, after the change of variables $\left (\frac{x}{\epsilon}, \frac{y}{\epsilon}\right )$, we have the coordinates for those end points
\begin{equation}
    \begin{aligned}
        \left (c_i, \frac{f(c_i \epsilon)}{\epsilon}\right )\xrightarrow{\epsilon \to 0} (c_i, 0)
    \end{aligned}
\end{equation}
Here we used that assumption that $f$ is a smooth function which is tangent to the real line at $(0,0)$ therefore $f(\epsilon)=O(\epsilon^2).$
% Near the endpoints $(\pm\epsilon, 1-\sqrt{1-\epsilon^2})$ of $\Gamma_\epsilon$, we perform the change of variables $(X,Y) = \left(\frac{x}{\epsilon}, \frac{y}{\epsilon}\right)$. Under this change of variables, the endpoints map to $\left(\pm 1, \frac{1-\sqrt{1-\epsilon^2}}{\epsilon}\right)$, which as $\epsilon \to 0$ converge to $(\pm 1, 0)$. 
Moreover, we can write any points on $\Gamma_\epsilon$ in the form $\left(\alpha\epsilon, f(\alpha\epsilon)\right)$ for $\alpha<c_1$ or $\alpha>c_2$  map to $\left(\alpha, \frac{ f(\alpha\epsilon)}{\epsilon}\right)$, which in the limit $\epsilon \to 0$ converge to $(\alpha, 0)$. Therefore, in the front face coordinates $(X,Y)$, the boundary $\Gamma_\epsilon$ converges in the limit $\epsilon \to 0$ to the rays $(-\infty,c_1]\cup[c_2,\infty)$ along $\{Y=0\}$, emanating from the limiting endpoints $(c_i, 0)$; we will define these rays on $F $ as 
\begin{equation}\label{eq:tildeGamma}
    \begin{aligned}
      {\tilde \Gamma}:=\{(X,Y)\in F:Y=0,\ X\le c_1\ \text{or}\ X\ge c_2\}.
    \end{aligned}
\end{equation}

\begin{figure}[H]
    \centering
    \includegraphics[width= 1.0\linewidth]{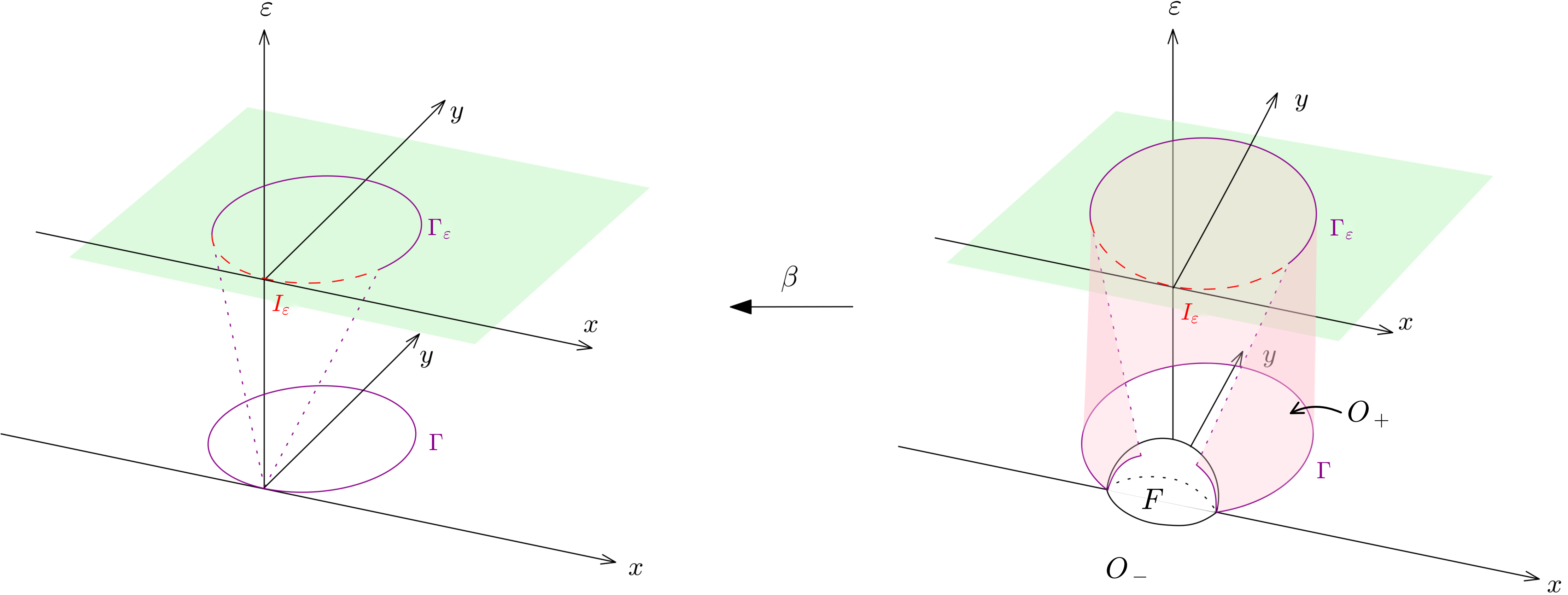}
    \caption{An illustration of the blow-up of the origin of the domain of $\Gamma= \{|w-i|=1\}$. Each $\epsilon$-slice represents an open domain and when $\epsilon=0$ the domain closes up. The blow up space on the right introduces new coordinates which are useful for obtaining asymptotics. }
    \label{fig:eigenvalue_problem}
\end{figure}

\begin{figure}[!ht]
    \centering
    \includegraphics[width= 0.7 \linewidth]{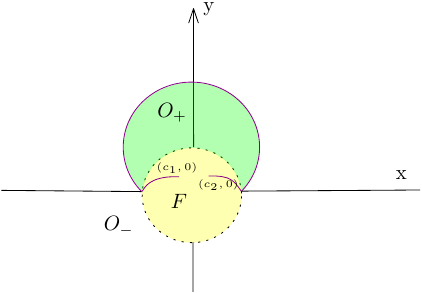}
    \caption{ The domain at $\epsilon=0$. The purple curve indicates the boundary $\Gamma$ and the yellow region represents $\overline{\RR^2}$, obtained after blowing-up the origin in the space $\RR^2\backslash \Gamma$.}
    \label{fig:domain_eps_0}
\end{figure}

We describe the geometry in an example. Suppose the boundary is a circle $\Gamma= \{|w-i|=1\}$ and the opening is symmetric $-c_1=c_2=1$. We see that in our total space $M$ in \cref{fig:eigenvalue_problem}, the origin is blown up to be a hemisphere. On the fiber $\epsilon=0$, \cref{fig:domain_eps_0} illustrated what it looks like when we treat the hemisphere from the blown-up total space as radially compactified $\RR^2$ with rays as boundary emerging through analysis in previous paragraph.

Now we introduce this blow up in coordinates. Write $z=x+iy$ by identifying $\RR^2$ with $\CC$, then the coordinates on $F$ are given by
\[
Z=X+iY, \ (x,y,\eps)=(\eps X,\eps Y,\eps),\qquad 
\]
The lifted boundary $\Gamma_\epsilon$ remains the curved graph
\[
 Y=F_\eps(X):=\frac{f(\eps X)}{\eps}.
\]
which intersect $F$ as $\tilde \Gamma$ in~\eqref{eq:tildeGamma}.

\begin{figure}[!ht]
    \centering
    \includegraphics[width=0.7\linewidth]{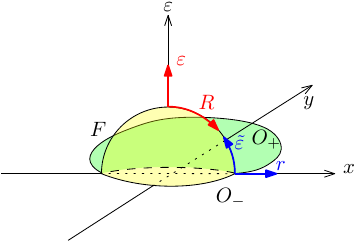}
    \caption{In the chart near $F$, $\epsilon$ defines the front face. Near $F\cap O_\pm$, $r$ defines $F$ and $\tilde\epsilon=\epsilon/r$ defines $O_\pm$, while $R=1/\tilde\epsilon$. The angular coordinate $\theta$ is not drawn explicitly.}
    \label{fig:bdf}
\end{figure}

To reach the outer faces, use the complementary projective chart
\begin{equation}\label{eq:short-corner-coordinates}
 (x,y)=r(\cos\theta,\sin\theta),\qquad
 {\tilde \epsilon}=\eps/r=R^{-1},\qquad \eps=r{\tilde \epsilon}.
\end{equation}
Here $r=0$ defines $F$, and we denote the inner and outer region of $\tilde \epsilon=0$ (the old faces) as $O_+\simeq[\overline{\Omega};\{x_0\}]$ and $O_-\simeq[\overline{\RR^2\setminus \Omega};\{x_0\}]$.
The corners $F\cap O_\pm$ describe $\eps\ll r\ll1$, the region in
which inner and outer expansions are compared.  In particular the
lift of $\eps$ vanishes as a product at this corner.
The coordinates near the front face and the corner intersection and boundary face are illustrated in \cref{fig:bdf}. 

\subsection{Blow up of tips}
We also introduce the auxilliary blow up of the two tip curves. 
The actual endpoint curves have finite coordinates in the blow up coordinates $(X+iY,\epsilon)$
\[
 C_i(\eps)=c_i+iF_\eps(c_i),\qquad
 p_i(\eps)=\gamma(\eps c_i)=\eps C_i(\eps),\qquad i=1,2.
\]
Now we blow up the lifted curves
$\{(\eps,C_i(\eps))\}$ in $\tilde M$.  They are disjoint smooth
submanifolds with boundary and meet
$F$ transversely at $Z=c_i$.  This operation replaces the tip
on each side by a circle of spatial approach directions.  The
corresponding new faces are denoted $T_i$. For coordinates near $F\cap T_i$ we use $\eps$ and polar coordinates
\begin{equation}\label{eq:Tlocal}
 \rho_j e^{i\vartheta_j}=Z-C_j(\eps).
\end{equation}
The polar angles $\vartheta_i$ range will include both ends to be $[0,2\pi]$ after the next step of cutting up the screens. The independent defining functions are $\eps$ for $F$ and $\rho_i$
for $T_i$.

\subsection{Cutting open the screen}
For the last step, we separate the lifted image of $\Gamma_\epsilon$ into two sheets up to the front face and call the interior and exterior screens $S_\pm$. The reason to do that is that the solutions approaching $\Gamma_\epsilon$ from inside and outside are disjoint. The separation is in particular useful when discussing expansions near the two tip faces $T_i$.
Then for each $\epsilon$ the
blow up tips become an unfolded angular interval $[0,2\pi]$. 
Near the two tips, we also "unwrap and straighten" the two screens and introduce the following coordinates on the upper half plane $v=v_1+iv_2, v_2>0$ with
\begin{equation}\label{eq:short-tip-map}
 z=p_i(\eps)+\eps\tau_i(\eps)\Psi_\eps(v)^2
\end{equation}
where $|\tau_i(e)|=1$ is a complex unit tangent vector pointing from the tip along the remaining screen, and $\Psi_\epsilon(v) = v+O(|v|^3)$. If $\Omega$ is flat around $x_0$ then $\Psi_\epsilon(v)=v$. Thus \eqref{eq:short-tip-map} parametrizes the physical slit neighborhood by a fixed upper half disk, with $v=0$ corresponding to the actual tip $p_i(\eps)$.

\begin{figure}[h]
    \centering
    \includegraphics[width=\linewidth]{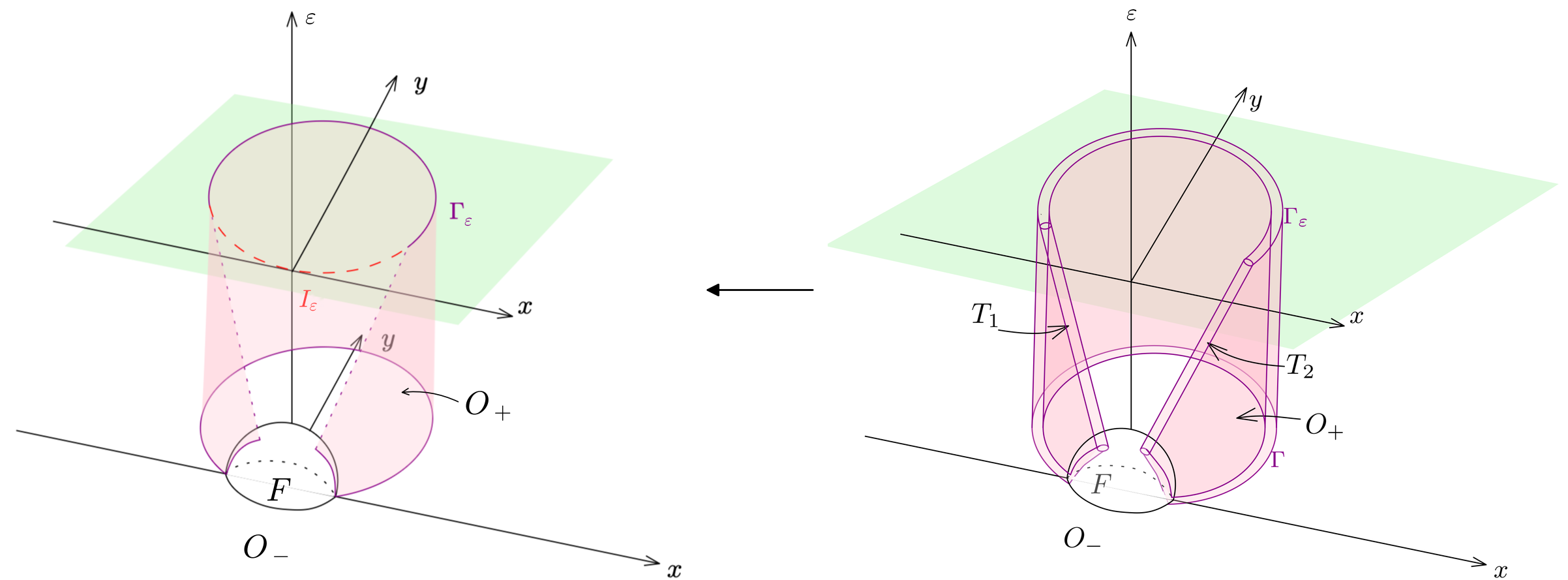}
    \caption{The blow-up of the tip-faces into $T_1$ and $T_2$ after the blow-up of the front face.}
    \label{fig:2nd_blowup}
\end{figure}

\begin{figure}[h]
    \centering
    \includegraphics[width=0.5\linewidth]{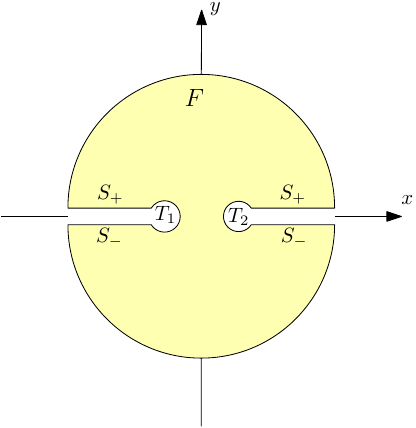}
    \caption{Close up of the front face $F$ from the top-view. By blowing up the tip into $T_1$ and $T_2$, we are separating the top and the bottom boundary of the front face into $S_+$ and $S_-$ respectively. }
    \label{fig:ff_boundary}
\end{figure}

We call the resulting manifold with corners $\mathcal M$.  Its boundary faces are the collision face
$F$, the two old faces $O_\pm$, the tip faces $T_1,T_2$, and
the two screens $S_\pm$, see \cref{fig:2nd_blowup} and \cref{fig:ff_boundary}. For positive $\eps$, the blow-down
map restricts to a diffeomorphism from the interior of the resolved
fiber onto the physical slit domain $\Omega_\eps$. When $\epsilon=0$ the limiting parameter fiber is
$F\cup O_+\cup O_-$, with the product relation
\eqref{eq:short-corner-coordinates} at its intersections.

\subsection{Boundary vector fields on $\calM$}\label{ss:VbM}
Write $\mathcal V_b(\mathcal M)$ for the smooth vector fields tangent
to every boundary hypersurface of $\calM$. We say a remainder $R$ has a
conormal bound with weight $\omega$ if, locally,
\begin{equation}\label{eq:geometry-conormal-seminorms}
 |W_1\cdots W_m\partial_\zeta^\ell R|\le C_{m\ell}\omega,
 \qquad W_j\in\mathcal V_b(\mathcal M),
\end{equation}
for every fixed product, uniformly on smaller spectral disks.

The most prominant vector field we will use is the following:
\begin{equation}\label{eq:geometry-material-field}
\mathcal D=\eps\partial_\eps\big|_{x,y}+V 
\end{equation}
where $V=x\partial_x+\bigl(y-f(x)+xf'(x)\bigr)\partial_y$ near $x_0$, which is tangent to $\Gamma$ and cut off to concentrate along $\Gamma$ and vanish near $\supp q$
and the complex scaled region. The reason to use this vector field is that it differentiates the solution with respect to the parameter $\eps$ while following the moving geometry, so does not create extra singularity when differentiating the half power terms near the tips. Another way to write $V$ is by taking local coordinates $(x,d)=(x,y-f(x))$, then $V=x\partial_x + d\partial_d$. In particular $V(p_i(\eps))=\eps p_i\prime(\eps)$, so $\mathcal D$ follows the actual endpoint curves and lifts to a field tangent to all faces.
When restricted to the function $\alpha_\eps$, it becomes the simple vector field $D_\epsilon=\eps\partial_\eps$.

Now we list the local frames  of $\calV_b(\calM)$  in different regions. Note $\calD$ is in the span everywhere. 
\begin{enumerate}
\item \emph{Away from the collision $F$ and tips $T_i$.}
Away from $x_0$, use $\eps\partial_\eps|_{x,y},\partial_x,\partial_y$
in the interior $\Omega_\eps$, and near the screen use $\eps\partial_\eps|_{s,d},\partial_s,d\partial_d$ where $(s,d)$ parametrizes the curve using with length and normal distance.
\item \emph{Near $F$, away from $O$.}
Away from screens and tips, use $\eps\partial_\eps|_{X,Y},\partial_X,\partial_Y$.
Near a screen $S_\pm$, away from the tips, put $\eta=Y-F_\eps(X)$ and use
\begin{equation}\label{eq:geometry-front-bank-fields}
 \eps\partial_\eps\big|_{X,Y}
   +\bigl(Xf'(\eps X)-F_\eps(X)\bigr)\partial_Y,
 \qquad \partial_X+f'(\eps X)\partial_Y,
 \qquad \eta\partial_Y.
\end{equation}

\item \emph{Near $F\cap O$.}
Away from the intersection with screens $S_\pm$ we use
\begin{equation}\label{eq:geometry-corner-fields}
 r\partial_r\big|_{\tilde\eps,\theta},
 \qquad \tilde\eps\partial_{\tilde\eps}\big|_{r,\theta},
 \qquad \partial_\theta.
\end{equation}
Near either screen, with $h=\sin\theta-f(r\cos\theta)/r$, use
\begin{equation}\label{eq:geometry-corner-bank-fields}
 r\partial_r-\frac{r h_r}{h_\theta}\partial_\theta,
 \qquad \tilde\eps\partial_{\tilde\eps},
 \qquad \frac{h}{h_\theta}\partial_\theta.
\end{equation}

\item \emph{The moving tips  $T_i$.}
In the chart \eqref{eq:Tlocal}, away from the screens $S_\pm$, use
\begin{equation}\label{eq:geometry-tip-fields}
 \eps\partial_\eps\big|_{\rho,\vartheta},
 \qquad \rho\partial_\rho\big|_{\eps,\vartheta},
 \qquad \partial_\vartheta.
\end{equation}
Near $S_\pm$ replace the angular field by
$\vartheta\partial_\vartheta$ and
$(2\pi-\vartheta)\partial_\vartheta$, respectively.
\end{enumerate}

\section{Equations on boundary faces $F$ and $O_\pm$}
\label{sec: equation_faces}

\subsection{Matching equations on $F$ and $O_\pm$}
\label{subsec: equation_faces}

 Recall the definition of the Grushin operator $\calP_\eps$ in~\eqref{eq:grushin-corrected}. We are going to solve~\eqref{eq:effective-scalar} using series approximations  when $\zeta$ is close to $\lambda_{0}$ and $\epsilon$ is small.
We will obtain $(u_\eps, \alpha_\eps)$, which both depend on $\zeta$ and have a polyhomogeneous expansion with $\epsilon$. 

Recall the coordinates near the front face and the corner intersection and boundary face are illustrated in \cref{fig:bdf}. We consider the following expansion near boundary face : (recall $\tep ={R}^{-1}= \epsilon/r$)
\begin{equation}\label{uv}
u_{\epsilon}=  \sum_{j\geq 0, j'\geq 0 } \tep^{j} (\log\tep)^{j'}   r^{j} v^{in/ex}_{jj'}(r,\theta).
\end{equation}
 The expansion is understood formally. At each fixed order $j$, assume that there is a finite $J_j$ such that $v_{jj'}=0$ for $j'>J_j$. Here the cutoff is unspecified; its numerical bound is obtained by the descending construction in Theorem~\ref{thm:vw-constructive-hierarchy}. Since $\log\tep=\log\epsilon-\log r$, its exact expression in powers of $\log\epsilon$ is
\[
\sum_{j'=0}^{J_j}(\log\tep)^{j'}v_{jj'}
=\sum_{n=0}^{J_j}(\log\epsilon)^n
  \sum_{j'=n}^{J_j}\binom{j'}n(-\log r)^{j'-n}v_{jj'}.
\]
Thus changing the logarithmic variable recombines the coefficients; we retain the $v_{jj'}$ defined in~\eqref{uv}.
Similarly near front face:
\begin{equation}\label{uw}
u=\sum_{k\geq 0, k'\geq 0} r^{k}(\log r)^{k'}  \tep^{k}  w_{kk'}({R}, \theta). 
\end{equation}
At each fixed order $k$, assume that $w_{kk'}=0$ for $k'>K_k$, with $K_k<\infty$. Using $r=\epsilon R$, the corresponding exact binomial conversion is
\[
\sum_{k'=0}^{K_k}(\log r)^{k'}w_{kk'}
=\sum_{m=0}^{K_k}(\log\epsilon)^m
  \sum_{k'=m}^{K_k}\binom{k'}m(\log R)^{k'-m}w_{kk'}.
\]
These finite-log assumptions are used in the coefficient calculations below.

Matching~\eqref{uv} and~\eqref{uw} near the corner, 
\begin{equation}\label{eq:v-coeff}
v_{jj'}^{in/ex}\sim \sum_{k,k'\geq 0} r^{k-j} (\log r)^{k'} a_{jj'kk'}^{in/ex}(\theta)
\end{equation}
and (using $\tep={{R}}^{-1}$)
\begin{equation}\label{eq:w-coeff}
w_{kk'}\sim\sum_{j,j'\geq 0}{{R}}^{k-j} (-\log{R})^{j'} a_{jj'kk'}(\theta)
\end{equation}
Here the relation is $a_{jj'kk'}|_{0\leq \theta\leq \pi}=a_{jj'kk'}^{in}$ and $a_{jj'kk'}|_{\pi\leq \theta\leq 2\pi} = a_{jj'kk'}^{ex}$.

Now we work out the equation for $v^{in}, v^{ex}$ and $w$ . Starting from~\eqref{uv}, we consider the first line of $\calP(\zeta)\hat u$: 
$$
(A_{\epsilon, \theta}-\zeta)u_{\epsilon} + q\alpha_{\epsilon}=0
$$
Recall near the collision the operator is just the Euclidean one: $A_{\eps, \theta}=-\Delta$. We also denote $L_\zeta:=-\Delta-\zeta$. For the complex scaled region, we conjugates the whole equation, including its logarithmic multipliers. Using $\tep=\epsilon/r$ and the fact that $\epsilon$ commutes with $L_\zeta$, we get
$$
L_\zeta\sum_{j\geq0,\,0\leq j'\leq J_j}
 \tep^j(\log\tep)^{j'}r^jv_{jj'}
=L_\zeta\sum_{j\geq0,\,0\leq j'\leq J_j}
 \epsilon^j(\log\epsilon-\log r)^{j'}v_{jj'}
=-q\alpha_\epsilon. 
$$
Expanding it out we get
$$
\sum_{j,n} \epsilon^j (\log \epsilon)^n \sum_{j' \geq n} L_\zeta \left(C_{j'}^n (-\log r)^{j'-n} v_{jj'} (r,\theta)\right)= -q\alpha_{\epsilon}. 
$$

Assuming $\alpha_{\epsilon}(\zeta) = \sum \epsilon^{j}(\lep)^{n} \alpha_{jn}(\zeta)$, we match coefficients for fixed $j, n$ to get
 \begin{equation}
 \sum_{j' \geq n} L_\zeta \left(C_{j'}^n (-\log r)^{j'-n} v_{jj'}\right) =-q\alpha_{jn}(\zeta).
 \end{equation}
Here $C_{j'}^n=\binom{j'}n$. We work at fixed $\zeta$ near $\lambda_0$, so $\alpha_{jn}$ is not assumed to vanish. The finite degree of the left side and $q\not\equiv0$ give $\alpha_{jn}=0$ for $n>J_j$. 

Expanding the physical operator in polar coordinates gives
\begin{equation}
\begin{aligned}
\sum_{j' \geq n} C_{j'}^{n} (-\log r )^{j'-n-2}\big((-\log r)^{2}(-\Delta-\zeta) v_{jj'}\\
+ 2(j'-n) (-\log r) r^{-1}\partial_{r} v_{jj'} - (j'-n)(j'-n-1) r^{-2}v_{jj'} \big)\\ = -q\alpha_{jn}.
\end{aligned}
\end{equation}
Reindex the last two sums. With $\ell=\log r$ and $p$ the logarithmic index, the preceding equation becomes
\[
\begin{split}
\sum_{p=n}^{J_j}\binom pn(-\ell)^{p-n}
\Bigl(L_\zeta v_{jp}
 +\frac{2(p+1)}r\partial_rv_{j,p+1}
 -\frac{(p+1)(p+2)}{r^2}v_{j,p+2}\Bigr)
=-q\alpha_{jn}.
\end{split}
\]
Here we used
\[
\binom{p+1}{n}(p+1-n)=(p+1)\binom pn,
\qquad
\binom{p+2}{n}(p+2-n)(p+1-n)=(p+1)(p+2)\binom pn.
\]
Solve this finite triangular system from $n=J_j$ down to $n=0$. We obtain
\begin{equation}\label{eq:v}
\begin{split}
(-\Delta-\zeta)v_{jj'}={}&
 -q\sum_{s=j'}^{J_j}\binom{s}{j'}(\log r)^{s-j'}\alpha_{js}\\
&-\frac{2(j'+1)}r\partial_rv_{j,j'+1}
 +\frac{(j'+1)(j'+2)}{r^2}v_{j,j'+2}.
\end{split} 
\end{equation}

Terms with logarithmic index greater than $J_j$ are zero. The term $s=j'$ is $-q\alpha_{jj'}$; the terms with $s>j'$ are known when solving downward.

We then work out the second line of $\calP(\zeta)$:
$$
\int_{\Omega} q \sum_{j\geq0,\,0\leq j'\leq J_j} \tep^{j} (\log\tep)^{j'}   r^{j} v^{in/ex}_{jj'}(r,\theta)=1
$$
Expanding in the  powers of $\log\epsilon$ before integrating gives
\begin{equation}
\int_{\Omega} q \sum_{j' \geq n} C_{j'}^{n} (-\log r)^{j'-n} v_{jj'}^{in}=\delta_{j0}\delta_{n0}. 
\end{equation}
Isolating the term $j'=n$ gives
\[
\int_\Omega qv_{jp}^{in}
=\delta_{j0}\delta_{p0}
 -\sum_{s>p}\binom sp
    \int_\Omega q(-\log r)^{s-p}v_{js}^{in}.
\]
Note this condition is only relevant for $v^{in}$ as $q$ is supported inside $\Omega$. 

Work on the similar operation on $w$:
$$
(-\Delta-\zeta)\sum_{k, k'} r^{k}(\log r)^{k'}  \tep^{k}  w_{kk'}({R}, \theta)=-q(r,\theta) \alpha_{\epsilon}. 
$$
Note that $q$ is compactly supported inside $\Omega$, so when restricting the equation to the bubble, the right hand side disappears. And there is no integral condition  for the same reason. 

Denote $\tilde\Delta=\Delta_Z$ as the flat Laplacian on the collision face $F$.  We use $-\Delta=-\epsilon^{-2} \tilde \Delta$ to split
$$
(-\epsilon^{-2}\tilde \Delta -\zeta) \sum_{k, k'} \epsilon^{k}(\lep + \log {R})^{k'}   w_{kk'}=0.
$$
In other words:
$$
(-\epsilon^{-2}\tilde\Delta-\zeta)
 \sum_{k\geq0}\sum_{k'\geq0}\sum_{m=0}^{k'}
 \epsilon^k C_{k'}^m(\lep)^m(\log R)^{k'-m}w_{kk'}=0.
$$
so
\begin{equation}\label{eq:w}
\begin{split}
&-\sum_{k\geq-2,\,m\geq0}\epsilon^k(\lep)^m\tilde\Delta
   \left(\sum_{k'\geq m}C_{k'}^m(\log R)^{k'-m}w_{k+2,k'}\right)\\
&\qquad-\zeta\sum_{k\geq0,\,m\geq0}\epsilon^k(\lep)^m
   \sum_{k'\geq m}C_{k'}^m(\log R)^{k'-m}w_{kk'}=0.
\end{split}
\end{equation}

The negative powers of $\epsilon$ is a slightly different equation.
For $\epsilon^{k}(\lep)^m, k=-2, -1$
$$
\tilde \Delta \sum_{k'\geq m} C_{k'}^m (\log {R})^{k'-m} w_{k+2, k'}=0
$$
For terms $\epsilon^k (\lep)^m, k\geq 0$ we have
$$
-\tilde \Delta \sum_{k'\geq m} C_{k'}^m (\log {R})^{k'-m} w_{k+2, k'} -\zeta \sum_{k'\geq m} C_{k'}^m (\log {R})^{k'-m} w_{kk'}=0.
$$
Apply the product rule and reindex as in the outer calculation. Since the logarithmic sums are finite, inversion of the binomial transformation with parameter $\log R$ gives the following raw equations, pointwise for $R>0$:
\begin{equation}
-\tilde\Delta w_{kk'}=\zeta w_{k-2, k'} +\frac{2(k'+1)}{{R}} \partial_{{R}} w_{k, k'+1} + \frac{(k'+1)(k'+2)}{{R}^{2}}w_{k, k'+2}.
\end{equation}

Here coefficients with negative first index are zero, and $w_{kk'}=0$ for $k'>K_k$ in the finite trial sum. The point $Z=0$ is an ordinary interior point of the aperture. Consequently, in addition to the equation above for $R>0$, we impose
\[
 w_{kq}+\sum_{s>q}\binom{s}{q}(\log R)^{s-q}w_{ks}
 \quad\hbox{is smooth at }Z=0.
\]
This is the coefficient of $\eps^k(\log\eps)^q$ in~\eqref{uw}. Individual coefficients $w_{kk'}$ need not be smooth there: for example, $w_{30}+\log R\,w_{31}$ should be smooth but each of them might have singularities. 

\subsection{Boundary conditions for $v$ and $w$}
We now consider how the boundary condition restriction, $u_\epsilon|_{\Gamma_{\epsilon}}=0$ transfers to the boundary condition of both $v_{jj'}$ and $w_{kk'}$.

For $v_{jj'}$, fix a point of $\Gamma$ away from $x_0$, which belongs to $\Gamma_\epsilon$ for all sufficiently small $\epsilon$. Substituting~\eqref{uv} into the zero trace condition and comparing powers of $\epsilon$ and $\log\epsilon$ gives a finite triangular system for the traces. Solving downward in the logarithmic index gives $v_{jj'}|_\Gamma=0$.

Taking the local graph representation $(x, f(x))$ near the origin, and expanding $f(x)$ in terms of Taylor's series with respect to $x=0$, $f(x)\sim f_2x^2+f_3x^3+\dots$. Changing into the $(r, \theta)$ variable, we have the equation for the boundary curve
$$r\sin\theta\sim f_2(r\cos\theta)^2+f_3(r\cos\theta)^3+\dots.$$

Let $H^+(r, \theta)= \sin \theta - \frac{f(r\cos \theta)}{r}$. We have that $H^+(r, \theta)$ is smooth by the smoothness of $f$. Since we have that $\partial_{\theta}H^+(0,0)=1$, we can write $\theta = g^+(r)$. 

For the horizontal aperture $c_1\epsilon<x<c_2\epsilon$, define the actual endpoint radii
\[
R_+(\epsilon)=\sqrt{c_2^2+\left(\frac{f(c_2\epsilon)}\epsilon\right)^2},
\qquad
R_-(\epsilon)=\sqrt{c_1^2+\left(\frac{f(c_1\epsilon)}\epsilon\right)^2}.
\]
They tend to $c_2$ and $-c_1$, respectively. On the right branch, the original boundary condition is $u_\epsilon(r,g^+(r))=0$ for $r>\epsilon R_+(\epsilon)$ within the coordinate neighborhood. In the front coordinates this reads

$$u_\epsilon(\epsilon {R}, g^+(\epsilon{R}))=0,\qquad R>R_+(\epsilon).$$

$$\sum \epsilon^{k} (\log \epsilon)^{k'}\tilde{w}_{kk'}({R}, g^+(\epsilon {R}))=0$$
where $\Tilde{w}_{kk'}=\sum_{m=k'}^{K_k}\binom m{k'}(\log R)^{m-k'}w_{km}(R,\theta)$. For each fixed $R>c_2$, the right-bank identity holds for all sufficiently small $\epsilon$. Thus the coefficient equations below are on the open limiting right ray $R>c_2$. 

Expanding $w_{kk'}$ using Taylor's series at $\theta =0$, we have that

$$\tilde{w}_{kk'}({R}, g^+(\epsilon {R})) = \sum_{m} \frac{(g^+(\epsilon {R}))^m}{m!} \partial^{m}_{\theta} {\tilde{w}_{kk'}({R}, 0)}$$

Gathering all this back to our original form $u_\epsilon({R}, \theta)$

$$\sum \epsilon^{k} (\log \epsilon)^{k'}\sum_{m} \frac{(g^+(\epsilon {R}))^m}{m!} \partial^{m}_{\theta} {\tilde{w}_{kk'}({R}, 0)}|_{{R}>c_2}=0$$

Expanding $g^+(r)$ in terms of Taylor's expansion centered at $r= 0$, we have that  
$$g^+(r)\sim\sum_{n\geq1}d_n^+r^n$$
$$g^+(\epsilon R)\sim\sum_{n\geq1}d_n^+(\epsilon R)^n.$$

For any $\epsilon^k (\log \epsilon)^{k'}$, we have that 
$$\Tilde{w}_{kk'}({R}, 0)= - \sum^k_{p=1}{R}^p \sum_{m=1}^p \frac{D^+_{m,p}}{m!}\partial_\theta^m \Tilde{w}_{k-p, k'}({R}, 0), \quad R>c_2 $$
where $D^+_{m,p}= \sum_{\substack{n_1+ \dots+ n_m =p\\ n_i\geq1}}d^+_{n_1}\cdot \cdot \cdot d^+_{n_m} $ . 
However, notice that this will only account for the boundary coming from the right hand side of the gap. 
In order to account for the left hand side, consider $(x, f(x))$ such that $x<0$. For this case, we will take into account the angle $(r, \pi-\phi)$ for small $r$. Substituting this into our $y = f(x)$ form,
we can write 
$$H^{-}(r, \theta) = \sin(\theta)- \frac{f(-r\cos \theta)}{r}$$
which gives $\partial_\theta H^{-}(0,0)\neq 0$ and $H^-{(0,0)}=0$; there exists $\phi =g^{-}(r)$ with the Taylor's expansion $g^-(r)\sim\sum_{n\geq1}d_n^-r^n$. The physical left-bank condition holds for $R>R_-(\epsilon)$, so its coefficient equations hold on the open limiting left ray $R>-c_1$.
Gathering this back to our form $u_\epsilon({R}, \theta)=0$

\begin{equation}\label{eq: pi_ray_bdry}
    \sum\epsilon^k (\log \epsilon)^{k'}\Tilde{w}_{kk'}({R}, \pi - g^-(\epsilon {R}))=0
\end{equation}

Expanding $\Tilde{w}_{kk'}(r, \theta)$ in terms of Taylor series centered at $\theta= \pi$,

$$\Tilde{w}_{kk'}({R}, \pi - g^-(\epsilon {R})) = \sum_{m} \frac{(-g^-(\epsilon R))^m}{m!}\partial_\theta^m \tilde{w}_{kk'}({R}, \pi)$$

Substituting the previous expansion to \cref{eq: pi_ray_bdry}, and gathering the previous boundary condition for the ray $\theta =0$, 

$$\Tilde{w}_{kk'}({R}, 0)= - \sum^k_{p=1}{R}^p \sum_{m=1}^p \frac{D^+_{m,p}}{m!}\partial_\theta^m \Tilde{w}_{k-p, k'}({R}, 0), \quad R>c_2 $$

and 
$$\Tilde{w}_{kk'}({R}, \pi)= - \sum^k_{p=1}{R}^p \sum_{m=1}^p \frac{(-1)^m D^-_{m,p}}{m!}\partial_\theta^m \Tilde{w}_{k-p, k'}({R}, \pi), \quad R>-c_1 $$
where 
$D^-_{m,p}= \sum_{\substack{n_1+ \dots+{n_m} =p\\ n_i\geq1}} d^-_{n_1}\cdot \cdot \cdot d^-_{n_m} $. For both signs, these are the Taylor coefficients $D^\pm_{m,p}=[r^p](g^\pm(r))^m$. We use the conventions
\[
D^\pm_{0,0}=1,\qquad D^\pm_{0,p}=0\ (p>0),\qquad
D^\pm_{m,p}=0\ (p<m).
\]
The angular derivatives commute with the binomial recombination defining $\Tilde w$. Inverting this recombination gives the following conditions for $w_{kk'}$ on the right ray $R>c_2$:
\begin{equation}\label{eq:w-bdy-left}
    \begin{aligned}
w_{kk'}({R},0^{+}) &= -\sum_{p=1}^{k}{R}^{\,p}\sum_{m=1}^{p}\frac{D^{+}_{m,p}}{m!}\,
\partial_\theta^{m} w_{k-p,k'}({R},0^{+}),\\
w_{kk'}({R},2\pi^{-}) &= -\sum_{p=1}^{k}{R}^{\,p}\sum_{m=1}^{p}\frac{D^{+}_{m,p}}{m!}\,
\partial_\theta^{m} w_{k-p,k'}({R},2\pi^{-}),
\end{aligned}
\end{equation}
and on the left ray $R>-c_1$,
\begin{equation}\label{eq:w-bdy-right}
    \begin{aligned}
w_{kk'}({R},\pi^{-}) &= -\sum_{p=1}^{k}{R}^{\,p}\sum_{m=1}^{p}\frac{(-1)^{m}D^{-}_{m,p}}{m!}\,
\partial_\theta^{m} w_{k-p,k'}({R},\pi^{-}),\\
w_{kk'}({R},\pi^{+}) &= -\sum_{p=1}^{k}{R}^{\,p}\sum_{m=1}^{p}\frac{(-1)^{m}D^{-}_{m,p}}{m!}\,
\partial_\theta^{m} w_{k-p,k'}({R},\pi^{+}).
\end{aligned}
\end{equation}

These equations prescribe the trace on the open limiting rays; the separate conditions at the moving tips are not replaced by them. We would also like to see what the asymptotics of the boundary condition looks like as ${R} \to \infty$. From \cref{fig:xitransform}, we can see that the boundary condition converges from four directions, $0_+$, $\pi_-$, $\pi_+$ and $2\pi_-$. 

By the boundary condition for $v_{jj'}$, notice that for small $r>0$, we have 
\begin{equation}
\begin{split}
     v_{jj'}^{in}(r, g^{+}(r))=0\\
     v_{jj'}^{ex}(r, 2\pi + g^+(r))=0\\
\end{split}
   \end{equation}
for the boundary coming from the right side of ${\tilde \Gamma}$ and
   \begin{equation}
       \begin{split}
            v_{jj'}^{in}(r, \pi -g^{-}(r))=0\\
     v_{jj'}^{ex}(r, \pi -g^{-}(r))=0
       \end{split}
   \end{equation}
for the boundary condition coming from the left side of ${\tilde \Gamma}$. For these small $r>0$, $v_{jj'}$ also takes it asymptotic form.

Using the Taylor's expansion about $\theta =0$, and $\theta= 2\pi$ respectively,  $a_{jj'kk'}(g^+(r))= \sum_{m}\frac{(g^+(r))^m}{m!}\partial^m_{\theta} a_{jj'kk'}(0)$ and $a_{jj'kk'}(2\pi + g^+(r))= \sum_{m}\frac{(g^+(r))^m}{m!}\partial^m_{\theta} a_{jj'kk'}(2 \pi)$;

\begin{equation}
\begin{split}
     v_{jj'}^{in}(r, g^{+}(r))= \sum_{k, k'\geq 0 }r^{k-j}(\log r)^{k'}\sum_{m}\frac{(g^+(r))^m}{m!}\partial^m_{\theta} a^{in}_{jj'kk'}(0)=0 \\
    v_{jj'}^{ex}(r, 2\pi + g^{+}(r))= \sum_{k, k'\geq 0 }r^{k-j}(\log r)^{k'}\sum_{m}\frac{(g^+(r))^m}{m!}\partial^m_{\theta} a^{ex}_{jj'kk'}(2\pi) =0
\end{split}
\end{equation}

Similarly, for the other side of the boundary condition, after expanding $a_{jj'kk'}(\pi - g^-(r))$ about $\pi$, 
\begin{equation}
    \begin{split}
        v^{in/ex}_{jj'}(r, \pi- g^-(r))=\sum_{k, k'\geq 0 }r^{k-j}(\log r)^{k'}\sum_{m}\frac{(-g^-(r))^m}{m!}\partial^m_{\theta} a^{in/ex}_{jj'kk'}(\pi)=0
    \end{split}
\end{equation}

Each of the coefficient of $r^{k-j} ( \log r)^{k'}$ term vanishes here, giving us the relation
\begin{align}
\sum_{p=0}^{k}\sum_{q=0}^{p}\frac{D^{+}_{q,p}}{q!}\,\partial_\theta^{q}\,a^{in}_{jj'(k-p)k'}(0) &= 0,
&& \text{right branch, cavity side } (\theta = 0^{+}),\\
\sum_{p=0}^{k}\sum_{q=0}^{p}\frac{(-1)^{q}D^{-}_{q,p}}{q!}\,\partial_\theta^{q}\,a^{in}_{jj'(k-p)k'}(\pi) &= 0,
&& \text{left branch, cavity side } (\theta = \pi^{-}),\\
\sum_{p=0}^{k}\sum_{q=0}^{p}\frac{D^{+}_{q,p}}{q!}\,\partial_\theta^{q}\,a^{ex}_{jj'(k-p)k'}(2\pi) &= 0,
&& \text{right branch, exterior side } (\theta = 2\pi^{-}),\\
\sum_{p=0}^{k}\sum_{q=0}^{p}\frac{(-1)^{q}D^{-}_{q,p}}{q!}\,\partial_\theta^{q}\,a^{ex}_{jj'(k-p)k'}(\pi) &= 0,
&& \text{left branch, exterior side } (\theta = \pi^{+}).
\label{eq: boundary_compatibility}
\end{align}

We will use the equation above to see what does the boundary condition coming from the front face looks like as ${R}\to \infty$ in the iteration process below.

Combining all these boundary condition with the original equation; for a fixed $j$ and $j'$, we need to solve for $(v_{jj'}, \alpha_{jj'})$ such that 
\begin{equation} \label{eq: v_jj'}
\begin{split}
   L_\zeta v_{jj'}
   &=-q\sum_{s=j'}^{J_j}\binom{s}{j'}(\log r)^{s-j'}\alpha_{js}\\
   &\quad-\frac{2(j'+1)}r\partial_rv_{j,j'+1}
       +\frac{(j'+1)(j'+2)}{r^2}v_{j,j'+2},\\
   v_{jj'}|_\Gamma&=0,\\
   \int_\Omega qv_{jj'}^{in}
   &=\delta_{j0}\delta_{j'0}
     -\sum_{s>j'}\binom{s}{j'}
       \int_\Omega q(-\log r)^{s-j'}v_{js}^{in},\\
    v_{jj'} &\sim \sum_{k, k'\geq 0} r^{k-j}(\log r)^{k'}a_{jj'kk'}(\theta), \quad r\to 0
\end{split}
\end{equation}
Here the coefficients with $k\leq j-1$ are predetermined and the rest are to be determined. The exterior equation is outgoing and has no $q$ source or independent normalization. 

On the front face, for a fixed $k$ and $k'$, we have to solve for $w_{kk'}$ such that
\begin{equation} \label{eq: w_kk'}
\begin{split}
-\tilde{\Delta} w_{kk'} &= \zeta\, w_{k-2,k'} + \frac{2(k'+1)}{{R}}\,\partial_{{R}} w_{k,k'+1}
  + \frac{(k'+1)(k'+2)}{{R}^{2}}\, w_{k,k'+2},\\
w_{kk'}({R},0^{+}) &= -\sum_{p=1}^{k}{R}^{\,p}\sum_{m=1}^{p}\frac{D^{+}_{m,p}}{m!}\,
  \partial_\theta^{m} w_{k-p,k'}({R},0^{+}), \qquad R>c_2,\\
w_{kk'}({R},2\pi^{-}) &= -\sum_{p=1}^{k}{R}^{\,p}\sum_{m=1}^{p}\frac{D^{+}_{m,p}}{m!}\,
  \partial_\theta^{m} w_{k-p,k'}({R},2\pi^{-}), \qquad R>c_2,\\
w_{kk'}({R},\pi^{-}) &= -\sum_{p=1}^{k}{R}^{\,p}\sum_{m=1}^{p}\frac{(-1)^{m}D^{-}_{m,p}}{m!}\,
  \partial_\theta^{m} w_{k-p,k'}({R},\pi^{-}), \qquad R>-c_1,\\
w_{kk'}({R},\pi^{+}) &= -\sum_{p=1}^{k}{R}^{\,p}\sum_{m=1}^{p}\frac{(-1)^{m}D^{-}_{m,p}}{m!}\,
  \partial_\theta^{m} w_{k-p,k'}({R},\pi^{+}), \qquad R>-c_1,\\
w_{kk'} &\sim \sum_{j,j'\geq0}{R}^{\,k-j}(-\log{R})^{j'}\,a_{jj'kk'}(\theta), \qquad {R}\to\infty.
\end{split}
\end{equation}
where $a_{jj'kk'}$ where $j\leq k$ is predetermined and the rest are to be determined.

\section{The Laplace operator on the front face $F$}
\label{sec: sol_ff}
The limiting screen and its connected slit domain are
\[
 \tilde\Gamma=\bigl(({-\infty},c_1]\cup[c_2,\infty)\bigr)\times\{0\},
 \qquad S=\mathbb R^2\setminus\tilde\Gamma.
\]
The finite interval $I=(c_1,c_2)$ is the limiting aperture.
\subsection{Inverse on the front face}
Define $\mathcal D^{1,2}_0(S)$ as the completion of $C_c^\infty(S)$
for $\|\nabla v\|_{L^2(S)}$. The following estimate makes that completion
a space of locally $H^1$ functions with zero screen trace.

\begin{lemma}\label{lem:front-Hardy}
There is a constant depending only on the fixed interval such that
\begin{equation}\label{eq:front-Hardy}
 \int_S\frac{|v(Z)|^2}{1+|Z|^2}\,dZ
       \le C\int_S|\nabla v|^2\,dZ,
       \qquad v\in C_c^\infty(S).
\end{equation}
\end{lemma}
\begin{proof}
Take any $R>\max{|c_i}|$, the domain $S\setminus B_R(0)$ is the union of two
sectors of angle $\pi$. On either sector the angular Dirichlet
Poincar\'e inequality is
\[
 \int_0^\pi|v(R,\theta)|^2\,d\theta
       \le\int_0^\pi|\partial_\theta v(R,\theta)|^2\,d\theta.
\]
Multiply by $R^{-1}$ and integrate in $R$ to control the weighted norm
at both ends. On the other hand, on any sufficiently large bounded disk $S\cap B_{R'}(0)$, Poincar\'e's
inequality with a nonempty Dirichlet screen segment controls the local
$L^2$ norm. One can prove it by covering the two sides by
half-disks and the aperture by an ordinary disk: a sequence with
vanishing gradient converges to the same constant on their overlaps,
and the zero screen trace forces that constant to vanish. Combining
the bounded and unbounded estimates proves \eqref{eq:front-Hardy}.
\end{proof}

\begin{lemma}[Front-face inverse]\label{lem:front-inverse}
Every bounded functional $F$ on $\mathcal D^{1,2}_0(S)$ has a unique
solution $v\in\mathcal D^{1,2}_0(S)$ of
\[
 \int_S\nabla v\cdot\nabla\overline\phi=F(\phi).
\]
In particular this holds for $-\Delta v=f_*$ if
$(1+R)f_*\in L^2(S)$, with
\[
 \|\nabla v\|_2+\|(1+R)^{-1}v\|_2
       \le C\|(1+R)f_*\|_2.
\]
One may also add a compactly supported $H^{-1}$ source.
\end{lemma}
\begin{proof}
The Dirichlet energy is the Hilbert norm in the definition of the space.
The functional defined by $f_*$ is bounded by Cauchy--Schwarz and
\eqref{eq:front-Hardy}. Riesz representation proves existence,
uniqueness, and the bound. The local $H^1$ estimate from
\eqref{eq:front-Hardy} also handles compactly supported $H^{-1}$ sources.
\end{proof}

A source $O(R^{-3}(1+\log R)^M)$ at infinity has square-integrable product with $1+R$. This controls the noncompact part of the matching error. Its behavior at the aperture center and at the tips will  also be checked before this energy inverse is applied.

\subsection{Explicit conformal transformation}\label{ss:conformal}
\begin{figure}[H]
    \centering
    \includegraphics[width=1\linewidth]{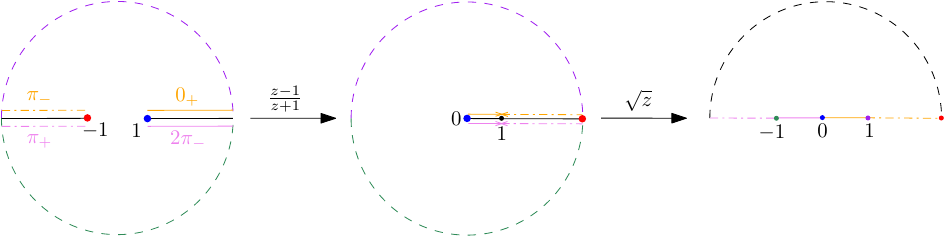}
    \caption{This diagram represents the images of radially compactified space $\CC \backslash {\tilde \Gamma}$ under the map $\tau$ and then $\sqrt{\cdot}$. The dashed circles represent the boundary at infinity. The orange and the pink lines represents the points coming from the top and bottom of the boundary rays.}
    \label{fig:xitransform}
\end{figure}

For a smooth compactly supported source an explicit inverse is available.
Consider the conformal map and its inverse
\begin{equation}\label{eq:front-conformal}
 \Xi(Z)=\sqrt{\frac{Z-c_2}{Z-c_1}},\quad\operatorname{Im}\Xi>0,
 \qquad Z=\frac{c_2-c_1\Xi^2}{1-\Xi^2}.
\end{equation}
They identify the slit plane $S$ with the upper half-plane. 
As $R \to \infty$ and $\theta \in (0, \pi)$, $\Xi \to 1$. As $R \to \infty$ and $\theta \in (\pi, 2\pi)$, $\Xi \to -1$. The explicit mapping regions are shown in Figure~\ref{fig:xitransform}. At $\epsilon=0$ this map is related to the unwrapped coordinates~\eqref{eq:short-tip-map} by a smooth invertible change of the square-root variable, explicitly given in~\eqref{eq:tip-root-change}. 

% In the sector $\theta \in (0,\pi)$ we write $\xi = \sum_{n=0}^\infty \xi_n z^{-n}$, where
% $$\xi_{2m}= \binom{2m}{m}4^{-m}, \qquad \xi_{2m+1}= -\binom{2m}{m}4^{-m},$$
% so $\xi_0 =1$, $\xi_1 = -1$, $\xi_2 = \frac{1}{2}$, $\xi_3 = -\frac{1}{2}$, $\xi_4 = \frac{3}{8}$, $\xi_5=-\frac{3}{8}$. In the sector $\theta \in (\pi, 2\pi)$ the same series holds with an overall minus sign. \textcolor{red}{This is for asymptotic expansion, ${R} \rightarrow \infty$}

%Let $\tau = \frac{z-1}{z+1}$. Notice that for any circle with radius $r$, for any $\theta \in [0, 2\pi)$, $\tau(r e^{i \theta})$ is mapped to a circle with a smaller radius around $1$ with $\theta$ mapped to the same $\theta $ through $\tau$. Mapping this circle around 1 through the map $f(z) = \sqrt{z}$, for $\theta \in (0, \pi)$, the point got mapped to a upper-half semicircle around 1 and for $\theta \in (\pi, 2\pi)$, the point got mapped to a upper half semi-circle around -1. 
% The convergence to 1/ -1 as r\to \infty instead of just value 1 is due to the choice of our branch cut (our boundary introduce discontinuity on the function \sqrt z.

To solve $-\Delta v=f_*$ on this domain, recall its positive
Green kernel is
\begin{equation}\label{eq:front-green}
 G_S(Z,Z')=-\frac1{2\pi}
 \log\left|\frac{\Xi(Z)-\Xi(Z')}{\Xi(Z)-\overline{\Xi(Z')}}\right|,
 \qquad v(Z)=\int_SG_S(Z,Z')f_*(Z')\,dZ'.
\end{equation}
Recall $Z$ tends to the two ends,
$\Xi(Z)\to1$ and $-1$ respectively. Therefore as $|R|\rightarrow \infty$ the numerator and denominator then
have equal modulus, so $|G(Z,Z')|\rightarrow 0$. Expansion gives
$v=O(R^{-1})$ and full harmonic multipole expansions at both ends.
At a tip $Z=c_i$ the generic behavior is $\rho_i^{1/2}\sin(\vartheta_i/2)$,
$0<\vartheta<2\pi$. Note it has finite energy but is not generally $H^2$, which is why we need the second blow up.

\subsection{Prescribed growth and indicial terms}
We will now prove two lemmas regarding the existence of solutions of Laplace and Poisson equations on $S$ with prescribed growth terms.
\begin{lemma}\label{lemma:W-harmonic}
Given any $N_\pm\in\NN$, $d_n^\pm\in\RR$, let 
\begin{equation}\label{eq:front-harmonic-leading-data}
 H^\pm(R,\theta_\pm)
   =\sum_{n=1}^{N_\pm}d_n^\pm R^n\sin(n\theta_\pm).
\end{equation}
be the growing terms at the upper end $\theta_+\in (0,\pi)$ and lower end $\theta_- \in (\pi, 2\pi)$. Choose a cutoff $\chi$ equal to one at both ends and zero near the tips. Then there exists a unique function $W$ on $S$ such that
\begin{equation}
 \Delta W=0,\qquad W|_{\tilde\Gamma}=0,\qquad
 W-\chi H^\pm\in\mathcal D^{1,2}_0(S).
\end{equation}
In particular,
\begin{equation}
 W=H^\pm+O(R^{-1}),\qquad R\longrightarrow\infty.
\end{equation}

\end{lemma}
\begin{proof}
%Let $\chi$  be a cutoff function such that it equals 1 when $R$ is large and 0 when $R<2\max{|c_1|, |c_2|}$ so that it vanishes near the tips. 
Take  $H_*=\chi H^\pm$. 
We can solve out $W$  by
\begin{equation}\label{eq:front-harmonic-correction}
 W=H_*+\mathcal G(\Delta H_*),
\end{equation}
where $\mathcal{G}$ is the inverse of $-\Delta_S$.
Note  $W-H_*\in \mathcal D^{1,2}_0(S)$. At each end, we write out in polar coordinates and note $H_\pm$ are indicial kernels of $\Delta_Z$, therefore
\begin{equation}\label{eq:front-harmonic-tail}
 W\sim H^\pm+\sum_{n\ge1}b_n^\pm R^{-n}\sin(n\theta_\pm).
\end{equation}

Note The energy condition excludes additional negative-power singularities at the tips. Near each tip of $\partial I$,  $H_*=0$, and $W$ is a finite-energy harmonic function with vanishing trace on $\tilde \Gamma$. Its terms by local expansion of $\mathcal G$ are 
$a_{i,n}\rho_i^{n/2}\sin(n\vartheta_i/2)$, $n\ge1$.

For uniqueness, note the difference of two solutions belongs
to $ \mathcal D^{1,2}_0(S)$ and is weakly harmonic, hence is zero by \eqref{eq:front-Hardy}.
The same argument also applies to explain the independence of choice of $\chi$.
\end{proof}

We also need to use the Poisson equation version when there is a right hand side, and in this case the leading expansion need to match the given Poisson data. 
\begin{lemma}
\label{lem:front-prescribed-Poisson}
Consider the Poisson equation on $S$
$$-\Delta W=f, W|_{\tilde \Gamma}=0,$$ 
with asymptotic growth 
\begin{equation}\label{eq:front-poisson-leading-data}
W\sim  P^\pm=\sum_{\sigma\in J}R^\sigma A^\pm_\sigma(\log R,\theta_\pm),
 \qquad J\subset\mathbb N_0\text{ finite},
\end{equation}
where each $A_\sigma(t,\theta)$ is polynomial in $t$, smooth in
$\theta$, and zero at $\theta=0,\pi$. 
There is a unique solution with $W-\chi P^\pm \in  \mathcal D^{1,2}_0(S)$ 
if and only if
\begin{equation}\label{eq:front-poisson-admissibility}
 F:=f+\Delta ( \chi P^\pm) \in ( \mathcal D^{1,2}_0(S))^*.
\end{equation}
In addition, if $f$ has polyhomogeneous expansions at both ends and the nondecaying terms have been matched so that $F=O(R^{-3}(1+\log R)^M)$ with differentiated estimates, then $W$ has a full polyhomogeneous expansions at both ends.
\end{lemma}

\begin{proof}
 The same construction applies as in the previous lemma:
\begin{equation}\label{eq:front-poisson-correction}
 W= \chi P^\pm+\mathcal G F.
\end{equation}
Necessity of \eqref{eq:front-poisson-admissibility} follows from
$F=-\Delta(W-P_*)$ and the bounded map
$-\Delta:{\mathcal D_0^{1,2}(S)}\to{\mathcal D_0^{1.2}(S)}^*$. Conversely,
Lemma~\ref{lem:front-inverse} gives \eqref{eq:front-poisson-correction}
and
$\|\nabla(W- \chi P^\pm)\|_2\le C\|F\|_{{\mathcal D_0^{1.2}(S)}^*}$.
The energy identity proves uniqueness and independence of cutoff. 
The condition~\eqref{eq:front-poisson-admissibility} ensures the growing part of the expansion in $W$ is exactly given by $P^\pm$, and using
\begin{align}
 \Delta\big(R^{\sigma}(\log R)^qA(\theta)\big)
 =R^{{\sigma}-2}\big[& (\partial_\theta^2+{\sigma}^2)A(\log R)^q
       +2{\sigma} qA(\log R)^{q-1}\notag\\
       &+q(q-1)A(\log R)^{q-2}\big].
 \label{eq:indicial-identity}
\end{align}
We can inductively work out the decaying part of the polyhomogenoues expansion, which includes both nonresonant and resonant terms. Note one gains one more logarithmic terms when the right hand side hits the indicial kernel.
\end{proof}

\section{Iterative solution near the corner $F \cap O_\pm$}
\label{sec: iteration_process}
In this section we are going to iteratively solve~\eqref{eq:effective-scalar} using series approximations near the corner $F \cap O_\pm$. We solve on the $\epsilon=0$ faces, and the regularity of the solutions (proved later) will show that the compactible expansions on the two faces $F$ and $O_\pm$ gives the asymptotic expansions of $(u,\alpha)$ when
 $z$ is close to $\lambda_{0}$ and $\epsilon$ is small. At step $i$ we solve $v_{i*}$ and $w_{i*}$, then use the coefficients obtained from all the previous steps, $a_{j*k*}, j,k\leq i$ as boundary conditions to solve the next step of $i+1$. The compatibility conditions are contained in~\eqref{eq:v-coeff} and~\eqref{eq:w-coeff}. We list out the general procedure below and, to show the details, write out the first four steps in details in Appendix A.  We also include an example when $\Gamma$ is a unit circle with explicit coefficient computation in Appendix B. 

Recall the equations for $v^{in/ex}$ are given in~\eqref{eq: v_jj'} with Dirichlet boundary condition on the fixed boundary $\Gamma\setminus\{x_0\}$, while the equations for $w$ are~\eqref{eq: w_kk'} with boundary conditions~\eqref{eq:w-bdy-left}--\eqref{eq:w-bdy-right}, the aperture-center regularity condition above, and the transported tip regularity described below.

Now we describe the algorithm in detail. For the iteration, we follow $j,k$, while keeping track of $j',k'$ from top down. Here, we assume only finitely many log terms at each order, with initially unspecified cutoffs. As in Appendix A, descending from the highest logarithmic coefficients gives the bounds $J_j,K_k$ displayed below. 
The summarised procedure to compute $w_{kk'}$ and $(v_{jj'}, \alpha_{jj'})$ will be described in the steps below. Each step $n$ will compute  $w_{nk'}$ and $(v_{nj'}, \alpha_{nj'})$ for all $k'\leq K_n$ and $j'\leq J_n$. 

\textbf{Step $n$:}\\
\textbf{Input:} $w_{kk'}$ ($k\leq n-1$), $v_{jj'}$ ($j\leq n-1$), and their coefficients $a_{jj'kk'}$.
\begin{enumerate}
    \item For $j' = J_n, J_n-1, \dots, 0$: 
    \begin{enumerate}
        \item Solve \cref{eq: v_jj'} for $(v_{nj'},\alpha_{nj'})$.
        \item Expand $v_{nj'}$ as $r\to0$; record $a_{nj'kk'}$ for $k\geq n$.
    \end{enumerate}
    \item For $k' = K_n, K_n-1, \dots, 0$:
    \begin{enumerate}
        \item Solve \cref{eq: w_kk'} for $w_{nk'}$.
        \item Expand $w_{nk'}$ as ${R}\to\infty$; record $a_{jj'nk'}$ for $j\geq n+1$.
    \end{enumerate}

\end{enumerate}

\textbf{Output:} $v_{nj'}$, $\alpha_{nj'}$ ($j'\leq J_n$); $w_{nk'}$ ($k'\leq K_n$); and the new coefficients $a_{jj'kk'}$.

At each step $n$, we will record the $v_{nj'}$ asymptotic terms for all $j'\leq J_n$ first before computing $w_{nk'}$ terms using the predetermined asymptotics coming from previous steps $n-1, \dots, 0$ and $v_{nj'}$. This will be illustrated by the direction of arrows in the table of asymptotics coefficients below.

% \begin{algorithm}[h]
% \caption{Step $n$}
% \begin{algorithmic}[1]
% \Require $w_{kk'}$ ($k\leq n-1$), $v_{jj'}$ ($j\leq n-1$), and their coefficients $a_{jj'kk'}$
% \For{$j' = J_n, J_n-1, \dots, 0$}
%   \State Solve \cref{eq: v_jj'} for $(v_{nj'},\alpha_{nj'})$
%   \State Expand $v_{nj'}$ as $r\to0$; record $a_{nj'kk'}$ for $k\geq n$
% \EndFor
% \For{$k' = K_n, K_n-1, \dots, 0$}
%   \State Solve \cref{eq: w_kk'} for $w_{nk'}$
%   \State Expand $w_{nk'}$ as ${R}\to\infty$; record $a_{jj'nk'}$ for $j\geq n+1$
% \EndFor
% \Ensure $v_{nj'}$, $\alpha_{nj'}$ ($j'\leq J_n$); $w_{nk'}$ ($k'\leq K_n$); and the new coefficients $a_{jj'kk'}$
% \end{algorithmic}
% \end{algorithm}

\begin{center}
\footnotesize
\renewcommand{\arraystretch}{1.6}
\setlength{\tabcolsep}{2.5pt}
\newcolumntype{A}{>{\centering\arraybackslash}m{0.68cm}}
\begin{tabular}{|c|c?Y|Y|Y?Y|Y|Y?Y|Y|Y?Y|Y|Y?Y|Y|Y?Y|}
\hline
\multicolumn{2}{|c?}{\multirow{2}{*}{$j\,\backslash\,k$}} & \multicolumn{3}{c?}{$k=0$} & \multicolumn{3}{c?}{$k=1$} & \multicolumn{3}{c?}{$k=2$} & \multicolumn{3}{c?}{$k=3$} & \multicolumn{3}{c?}{$k=4$} & \multirow{2}{*}{$\cdots$}\\
\cline{3-17}
\multicolumn{2}{|c?}{} & $0$ & $\cdots$ & $K_{0}$ & $0$ & $\cdots$ & $K_{1}$ & $0$ & $\cdots$ & $K_{2}$ & $0$ & $\cdots$ & $K_{3}$ & $0$ & $\cdots$ & $K_{4}$ & \\
\noalign{\hrule height 1.2pt}
\multirow{3}{*}{$j=0$} & $0$ & \V & \V & \V & \V & \V & \V & \V & \V & \V & \V & \V & \V & \V & \V & \V & \V\\
\hhline{~|-|-|-|-|-|-|-|-|-|-|-|-|-|-|-|-|-|}
 & $\vdots$ & \V\tikz[remember picture,baseline=-0.6ex]\node[inner sep=0pt](hs0){}; & \V & \V & \V & \V & \V & \V & \V & \V & \V & \V & \V & \V & \V & \V & \V\tikz[remember picture,baseline=-0.6ex]\node[inner sep=0pt](he0){};\\
\hhline{~|-|-|-|-|-|-|-|-|-|-|-|-|-|-|-|-|-|}
 & $J_{0}$ & \V & \V & \V & \V & \V & \V & \V & \V & \V & \V & \V & \V & \V & \V & \V & \V\\
\noalign{\hrule height 1.2pt}
\multirow{3}{*}{$j=1$} & $0$ & \W & \W\tikz[remember picture,baseline=-0.6ex]\node[inner sep=0pt](vs0){}; & \W & \V & \V & \V & \V & \V & \V & \V & \V & \V & \V & \V & \V & \V\\
\hhline{~|-|-|-|-|-|-|-|-|-|-|-|-|-|-|-|-|-|}
 & $\vdots$ & \W & \W & \W & \V\tikz[remember picture,baseline=-0.6ex]\node[inner sep=0pt](hs1){}; & \V & \V & \V & \V & \V & \V & \V & \V & \V & \V & \V & \V\tikz[remember picture,baseline=-0.6ex]\node[inner sep=0pt](he1){};\\
\hhline{~|-|-|-|-|-|-|-|-|-|-|-|-|-|-|-|-|-|}
 & $J_{1}$ & \W & \W & \W & \V & \V & \V & \V & \V & \V & \V & \V & \V & \V & \V & \V & \V\\
\noalign{\hrule height 1.2pt}
\multirow{3}{*}{$j=2$} & $0$ & \W & \W & \W & \W & \W\tikz[remember picture,baseline=-0.6ex]\node[inner sep=0pt](vs1){}; & \W & \V & \V & \V & \V & \V & \V & \V & \V & \V & \V\\
\hhline{~|-|-|-|-|-|-|-|-|-|-|-|-|-|-|-|-|-|}
 & $\vdots$ & \W & \W & \W & \W & \W & \W & \V\tikz[remember picture,baseline=-0.6ex]\node[inner sep=0pt](hs2){}; & \V & \V & \V & \V & \V & \V & \V & \V & \V\tikz[remember picture,baseline=-0.6ex]\node[inner sep=0pt](he2){};\\
\hhline{~|-|-|-|-|-|-|-|-|-|-|-|-|-|-|-|-|-|}
 & $J_{2}$ & \W & \W & \W & \W & \W & \W & \V & \V & \V & \V & \V & \V & \V & \V & \V & \V\\
\noalign{\hrule height 1.2pt}
\multirow{3}{*}{$j=3$} & $0$ & \W & \W & \W & \W & \W & \W & \W & \W\tikz[remember picture,baseline=-0.6ex]\node[inner sep=0pt](vs2){}; & \W & \V & \V & \V & \V & \V & \V & \V\\
\hhline{~|-|-|-|-|-|-|-|-|-|-|-|-|-|-|-|-|-|}
 & $\vdots$ & \W & \W & \W & \W & \W & \W & \W & \W & \W & \V\tikz[remember picture,baseline=-0.6ex]\node[inner sep=0pt](hs3){}; & \V & \V & \V & \V & \V & \V\tikz[remember picture,baseline=-0.6ex]\node[inner sep=0pt](he3){};\\
\hhline{~|-|-|-|-|-|-|-|-|-|-|-|-|-|-|-|-|-|}
 & $J_{3}$ & \W & \W & \W & \W & \W & \W & \W & \W & \W & \V & \V & \V & \V & \V & \V & \V\\
\noalign{\hrule height 1.2pt}
\multirow{3}{*}{$j=4$} & $0$ & \W & \W & \W & \W & \W & \W & \W & \W & \W & \W & \W\tikz[remember picture,baseline=-0.6ex]\node[inner sep=0pt](vs3){}; & \W & \V & \V & \V & \V\\
\hhline{~|-|-|-|-|-|-|-|-|-|-|-|-|-|-|-|-|-|}
 & $\vdots$ & \W & \W & \W & \W & \W & \W & \W & \W & \W & \W & \W & \W & \V\tikz[remember picture,baseline=-0.6ex]\node[inner sep=0pt](hs4){}; & \V & \V & \V\tikz[remember picture,baseline=-0.6ex]\node[inner sep=0pt](he4){};\\
\hhline{~|-|-|-|-|-|-|-|-|-|-|-|-|-|-|-|-|-|}
 & $J_{4}$ & \W & \W & \W & \W & \W & \W & \W & \W & \W & \W & \W & \W & \V & \V\tikz[remember picture,baseline=-0.6ex]\node[inner sep=0pt](vs4){}; & \V & \V\\
\noalign{\hrule height 1.2pt}
\multicolumn{2}{|c?}{$\vdots$} & \W & \W\tikz[remember picture,baseline=-0.6ex]\node[inner sep=0pt](ve0){}; & \W & \W & \W\tikz[remember picture,baseline=-0.6ex]\node[inner sep=0pt](ve1){}; & \W & \W & \W\tikz[remember picture,baseline=-0.6ex]\node[inner sep=0pt](ve2){}; & \W & \W & \W\tikz[remember picture,baseline=-0.6ex]\node[inner sep=0pt](ve3){}; & \W & \W & \W\tikz[remember picture,baseline=-0.6ex]\node[inner sep=0pt](ve4){}; & \W & $\ddots$\\
\hline
\end{tabular}
\begin{tikzpicture}[remember picture,overlay,>=Stealth]
\draw[->,line width=1.2pt,color=hcol] (hs0.center) -- ([xshift=-3pt]he0.center);
\node[above right=1pt and 0pt,font=\scriptsize,text=hcol,fill=white,fill opacity=0.8,text opacity=1,inner sep=1pt] at (hs0.center) {$v_{0j'}$};
\draw[->,line width=1.2pt,color=hcol] (hs1.center) -- ([xshift=-3pt]he1.center);
\node[above right=1pt and 0pt,font=\scriptsize,text=hcol,fill=white,fill opacity=0.8,text opacity=1,inner sep=1pt] at (hs1.center) {$v_{1j'}$};
\draw[->,line width=1.2pt,color=hcol] (hs2.center) -- ([xshift=-3pt]he2.center);
\node[above right=1pt and 0pt,font=\scriptsize,text=hcol,fill=white,fill opacity=0.8,text opacity=1,inner sep=1pt] at (hs2.center) {$v_{2j'}$};
\draw[->,line width=1.2pt,color=hcol] (hs3.center) -- ([xshift=-3pt]he3.center);
\node[above right=1pt and 0pt,font=\scriptsize,text=hcol,fill=white,fill opacity=0.8,text opacity=1,inner sep=1pt] at (hs3.center) {$v_{3j'}$};
\draw[->,line width=1.2pt,color=hcol] (hs4.center) -- ([xshift=-3pt]he4.center);
\node[above right=1pt and 0pt,font=\scriptsize,text=hcol,fill=white,fill opacity=0.8,text opacity=1,inner sep=1pt] at (hs4.center) {$v_{4j'}$};
\draw[->,line width=1.2pt,color=vcol] (vs0.center) -- ([yshift=3pt]ve0.center);
\node[right=1pt,font=\scriptsize,text=vcol,fill=white,fill opacity=0.8,text opacity=1,inner sep=1pt] at (vs0.center) {$w_{0k'}$};
\draw[->,line width=1.2pt,color=vcol] (vs1.center) -- ([yshift=3pt]ve1.center);
\node[right=1pt,font=\scriptsize,text=vcol,fill=white,fill opacity=0.8,text opacity=1,inner sep=1pt] at (vs1.center) {$w_{1k'}$};
\draw[->,line width=1.2pt,color=vcol] (vs2.center) -- ([yshift=3pt]ve2.center);
\node[right=1pt,font=\scriptsize,text=vcol,fill=white,fill opacity=0.8,text opacity=1,inner sep=1pt] at (vs2.center) {$w_{2k'}$};
\draw[->,line width=1.2pt,color=vcol] (vs3.center) -- ([yshift=3pt]ve3.center);
\node[right=1pt,font=\scriptsize,text=vcol,fill=white,fill opacity=0.8,text opacity=1,inner sep=1pt] at (vs3.center) {$w_{3k'}$};
\draw[->,line width=1.2pt,color=vcol] (vs4.center) -- ([yshift=3pt]ve4.center);
\node[right=1pt,font=\scriptsize,text=vcol,fill=white,fill opacity=0.8,text opacity=1,inner sep=1pt] at (vs4.center) {$w_{4k'}$};
\end{tikzpicture}
\end{center}

\noindent
\fcolorbox{gray}{fromw}{\rule{0pt}{6pt}\rule{6pt}{0pt}}\ $k<j$: singular data of $v_{jj'}$, read off from the decaying part of $w_{kk'}$ as ${R}\to\infty$.\\
\fcolorbox{gray}{fromv}{\rule{0pt}{6pt}\rule{6pt}{0pt}}\ $k\geq j$: regular coefficients of $v_{jj'}$ as $r\to0$, the growth data for $w_{kk'}$.

\subsection{Iterative coefficients}
\begin{thm}
\label{thm:vw-constructive-hierarchy}
Assuming each $v_{j*},w_{k*}$ has
finitely many log terms, then
there exists a formal hierarchy $(v_{jj'},w_{kk'})$ satisfying
~\eqref{eq: v_jj'} and~\eqref{eq: w_kk'}, the boundary conditions and
matching. The grouped inner coefficients for $w$, written as
$$
w_{kq}+\sum_{s>q}\binom{s}{q}(\log R)^{s-q}w_{ks},
$$
are smooth on $F\setminus \tilde \Gamma$ and, after transport to the actual square-root charts,
smooth with zero bank trace at the tips.
The coefficients are holomorphic in $\zeta$.

Put $J_j=\lfloor(j-2)/2\rfloor$ for $j\ge2$ and
$K_k=\lfloor(k-1)/2\rfloor$ for $k\ge1$.
Then the admissible index families on the two faces are given by
\begin{equation}\label{eq:short-joint-indices}
\begin{aligned}
 E_F&=\{(k,q):k\ge1,\ 0\le q\le K_k\},\\
 E_O&=\{(0,0),(1,0)\}
       \cup\{(j,p):j\ge2,\ 0\le p\le J_j\}.
\end{aligned}
\end{equation}
\end{thm}
\begin{rk}
    The assumption on finite log truncations gives a finite upper triangular structure, without assuming the numerical bounds above. We do not compare with formal solutions having infinite log tails or assert uniqueness of the formal hierarchy. Once we construct the approximate solution, the Borel construction and Grushin inverse give the unique exact normalized solution with the resulting asymptotics.
\end{rk}
\begin{rk}
More precisely, the construction gives the following vanishing terms:
    \begin{equation}\label{eq:original-index-bounds}
\begin{gathered}
 v_{0p}=\alpha_{0p}=0\ (p>0),\qquad
 v_{1p}=\alpha_{1p}=0,\qquad w_{0q}=0,\\
 v_{jp}=\alpha_{jp}=0\quad(j\ge2,\ p>J_j),\qquad
 w_{kq}=0\quad(k\ge1,\ q>K_k).
\end{gathered}
\end{equation}
If we define the following joint index set
\begin{equation}\label{eq:corner-index-support}
\begin{split}
 \mathcal I_{FO}={}&\{(0,0;k,0):k\ge1\}\\
 &\cup\bigl\{(j,p;k,q):j\ge2,\ k\ge1,\ p,q\ge0,\ p\le J_j,\\
 &\hspace{37mm}p+q\le\min\{K_k,J_j+\mathbf1_{\{k>j\}}\}\bigr\}.
\end{split}
\end{equation}
where $\mathbf1_{\{k>j\}}$ is $1$ for $k>j$ and $0$ otherwise, then
all $a_{jp\,kq}$ outside this set vanish, and the formal corner
expansion is
\begin{equation}\label{eq:corner-index-series}
 u\sim\sum_{(j,p;k,q)\in\mathcal I_{FO}}
       r^k{\tilde \eps}^j(\log r)^q(\log{\tilde \eps})^p a_{jp\,kq}(\theta;\zeta).
\end{equation}
Note the index set also satisfies 
\begin{equation}\label{eq:vw-nonpositive-cross-log-identity}
 a_{jp\,kq}=\binom{p+q}{p}a_{j,p+q,k,0},\qquad k\le j.
\end{equation} 
\end{rk}
\begin{proof}
      Using the detailed analysis contained in section~\ref{ss:step0}, we can first solve $v_{0*}$, which yields the expected 0-th order term.  Here in the interior $v_{00}^{in}$ is the normalized Grushin solution and $v_{00}^{in}(\lambda_0)=u_0$; in the exterior it vanishes $v_{00}^{ex}=0$. And $\alpha_{00}$ is obtained at the same time. The homogeneous descent in Appendix A gives $v_{0j'}=\alpha_{0j'}=0$ for all $j'\geq1$, and $v_{00}$ is smooth. On the other hand, the solution on $F$ vanishes for all indices $w_{0k'}=0$, which is because these are bounded harmonic functions on $F$ with Dirichlet boundary conditions. The analysis of $v_{1j'}$ and $w_{1k'}$ is contained in the appendix and matches~\eqref{eq:short-joint-indices}.  Now suppose the results hold for $v_{j*}$ and $w_{k*}$ for all $j,k<n$, and we inductively describe the algorithm. At each step take a finite cutoff large enough to contain the prescribed data and solve downward; the polynomial indicial equations keep each fixed spatial coefficient finite. The following argument determines the upper bounds.

    \textbf{Equations for $v_{n*}$ on $O_\pm$.} The earlier inner coefficients $a_{npkk'}$ from $w_{kk'}$ with $k<n$ prescribe the negative spatial powers
$k<n$ of $v_{np}$. For the nonzero $v_{n*}$ we have the following equations
\begin{equation}\label{eq:vnp}
    (-\Delta-\zeta) v_{np}+q\alpha_{np}=f^{\rm out}_{np},\ 
v_{np}|_\Gamma=0, \ \int qv_{np}=b_{np}
\end{equation}
where
\begin{equation}\label{eq:raw-outer-descent-data}
\begin{split}
 f^{\rm out}_{np}={}&-q(x)\sum_{s>p}\binom sp
             (\log r)^{s-p}\alpha_{ns}
 -\frac{2(p+1)}r\partial_rv_{n,p+1}
 +\frac{(p+1)(p+2)}{r^2}v_{n,p+2},\\
 b_{np}={}&\delta_{n0}\delta_{p0}
 -\sum_{s>p}\binom sp\int_\Omega
          q(x)(-\log r)^{s-p}v_{ns}.
\end{split}
\end{equation}
First we note that for any $j'>J_n$ we have $v_{nj'}=0$. This argument below was shown in the appendix for $n\leq 4$. Since we are assuming finite log truncation, we can start with the biggest possible index $v_{nN}$. First, we get $\alpha_{ns}=0, s>N$ by plugging the definition of $f_{ns}^{out}$ to the first equation of~\eqref{eq:raw-outer-descent-data} and compare coefficients. And by the induction assumption, $v_{jN}$ does not contain negative powers. At the 0-th order, there cannot be any logarithm singularities either.  Hence $v_{jN}$ is a bounded function and can be extended to 0 at $x_0$. The equations in~\eqref{eq:vnp} become 
$$
(-\Delta-\zeta)v_{nN}+q\alpha_{nN}=0, \ v_{nN}|_{\Gamma}=0, \int q v_{nN}=0
$$
because all terms in~\eqref{eq:raw-outer-descent-data} vanish. Then by applying the invertibility of the Grushin operator we get $v_{nN}=\alpha_{nN}=0$. Then we can inductively go down from $v_{n,N-1}$ until $v_{n,J_n+1}$ and repeat the same argument to show these terms all vanish.

Next we can solve for $v_{nJ_n}$. For example when $n=4$, we will be solving for $v_{41}$ here. The interior and exterior solutions are obtained in a similar way. Starting with the prescribed terms $a^{in}_{nJ_nkq}, k<n$, we first construct a model solution near $x_0$ such that it has the asymptotics
\begin{equation}\label{eq:general-outer-model}
 v_{np}^{\rm model}
   =\sum_{k=0}^{n-1}\sum_{q\ge0}
        r^{k-n}(\log r)^q a_{np\,kq}(\theta) + O(1),
\end{equation}
and also solves the equation~\eqref{eq:vnp} locally. We can first locally transform the boundary to a straight line, then use separations of variables into Fourier modes to solve for the local expression. We use the local expression of the operator $(-\Delta-\zeta)=r^{-2}\left((r\partial_r)^2+\partial_\theta^2\right)-\zeta$ and the relation
\begin{equation}\label{eq:polar-indicial-calculation}
 \Delta\{r^\mu(\log r)^a A(\theta)\}
 =r^{\mu-2}\{(\log r)^a(A''+\mu^2A)
       +2\mu a(\log r)^{a-1}A+a(a-1)(\log r)^{a-2}A\}.
\end{equation}
to get the model solution. Note there will be higher order (bounded) log terms produced by $a_{nJ_nkq}, k<n, q\geq 1$ terms because when we solve $-\Delta u^{model}=\zeta^{model}$ these term appear in the right hand side which will induce $u^{model}$. That is, for $v_{nJ_n}$ there are terms $a_{nJ_n k q}$ for $k\geq n, $. For example for $v_{41}$, there are terms of $r^k\log r$ for any  $k\geq 0$ in $v_{41}$.

Now write the cutoff 
\begin{equation}\label{eq:v(0)}
    v_{np}^{(0)} = \chi(r) v_{np}^{model}.
\end{equation}
The resulting $v^{(0)}_{np}$
has exact zero trace and
$f^{\rm out}_{np}-(-\Delta-\zeta) v^{(0)}_{np}\in L^2$; further terms give
any required finite local Sobolev regularity. Set
$v_{np}=v^{(0)}_{np}+v^{(1)}_{np}$ and solve
\begin{equation}\label{eq:outer-cutoff-correction}
 \begin{pmatrix}-\Delta-\zeta&q\\q^*&0\end{pmatrix}
\binom{v_{nJ_n}^{(1)}}{\alpha_{np}} =\binom{f^{\rm out}_{np}-(-\Delta-\zeta) v^{(0)}_{np}}
              {b_{np}-\int qv^{(0)}_{np}}.
\end{equation}
To track the logarithms, note the solution to $(-\Delta-\zeta)u=f$ gains one more logarithm if the terms in $f$ is in the indicial kernel, otherwise the log terms stays the same. 
So we check each coefficient of $\lep$ in the finite expression
\[
(-\Delta-\zeta)\!\left(\sum_{p=0}^{J_n}(\lep-\log r)^pv_{np}\right)
       +q(x)\sum_{p=0}^{J_n}(\lep)^p\alpha_{np}=0.
\]
Replacing $\log\eps$ by $\log\tilde{\eps}+\log r$ gives
\begin{equation}\label{eq:spatial-degree}
 \deg_{\log r}\bigl([r^{k-n}]v_{np}\bigr)
       \le J_n-p+\ind_{\{k>n\}}.
\end{equation}
In particular, the highest coefficient $v_{n,J_n}$ has additional
logs only at positive $r$ powers.

\textbf{Solving for $w_{n*}$ on the front face $F$.}    All its nondecaying terms are now prescribed:
\[
 P_{nq}=\sum_{j=0}^{n}\sum_p
       R^{n-j}(-\log R)^pa_{jp\,nq}.
\]
By \eqref{eq:spatial-degree}, for $2\le j<n$ their logarithmic
indices satisfy
$q\le J_j-p+1\le\lfloor j/2\rfloor\le K_n$; for $j=n$ they satisfy
$q\le J_n-p\le K_n$.
Recall $v_{0*}$ is log-free and $v_{1*}$ is zero (see Appendix A for the proof). Thus $P_{nq}=0$
for $q>K_n$.

Descend from the finite highest $q$. If $q>K_n$ and the
higher-$q$ coefficients have vanished, then
\begin{equation}\label{eq:inner-data}
\begin{aligned}
 \tilde \Delta w_{nq}=f^{\rm in}_{nq}
 &:=\zeta w_{n-2,q}
   +\frac{2(q+1)}R\partial_Rw_{n,q+1}
   +\frac{(q+1)(q+2)}{R^2}w_{n,q+2}
   \end{aligned}
\end{equation}
with boundary conditions given by~\eqref{eq:w-bdy-left}-\eqref{eq:w-bdy-right}.
Both the right-hand side of~\eqref{eq:inner-data} and the boundary condition vanish by the induction hypotheses. And $w_{nq}$ itself is smooth at the origin and on the tip chart. 
So $w_{nq}\in{\mathcal D_0^{1.2}(S)}$.
Then by applying the unique inverse in Lemma~\ref{lemma:W-harmonic} to $w_{nq}$ gives $w_{nq}=0$.

For $q=K_n,\ldots,0$, all the data in \eqref{eq:inner-data},
the growth $P_{nq}$, and the growth rate near the tips are known.
Choose a representative $w_{nq}^{model}$ of these data. At $Z=0$ lift the known term in the group that needs to be smooth
\[
 -\sum_{s>q}\binom{s}{q}(\log R)^{s-q}w_{ns}.
\]
At each tip solve the local equation in the actual square-root chart and subtract the known transport terms.  Extend the expansion at infinity until the residual is $O(R^{-3}(1+\log R)^M)$, and lift the remaining screen data away from the tips. Since all the known data are compatible, including the cutoff errors, the residual is smooth at the origin, vanishes near the tips, and belongs to $(\mathcal D^{1,2}_0(S))^*$. Using Lemma~\ref{lem:front-inverse} we get
\begin{equation}\label{eq:inner-solve}
 w_{nq}=w_{nq}^{model}
          +\calG\bigl(f^{\rm in}_{nq}+\Delta w_{nq}^{model}\bigr),
 \qquad \calG=(-\Delta_S)^{-1}:(\mathcal D^{1,2}_0(S))^*\longrightarrow\mathcal D^{1,2}_0(S).
\end{equation}
Lemma~\ref{lem:front-prescribed-Poisson} applies to this residual and determines the decaying coefficients as well. The energy correction is harmonic near the tips, hence smooth in the root variable. All fixed inverses and local constructions depend holomorphically on $\zeta$. This completes the finite-log construction.

\textbf{Index bound.} For $j\ge2$ and $k\le j$ there is no extra $\log r$ in the
corresponding coefficient of $\lep$. With
$\ell=\log\tilde{\eps}$ and $t=\log r$, the finite polynomial
identity is
\begin{equation}\label{eq:polynomial}
 \sum_{p,q}a_{jp\,kq}\ell^pt^q
   =\sum_{s=0}^{J_j}a_{js\,k0}(\ell+t)^s.
\end{equation}
Therefore
\[
 a_{jp\,kq}=\binom{p+q}{p}a_{j,p+q,k,0},
 \qquad a_{js\,k0}=a_{j0\,ks}.
\]
The last coefficient vanishes for $s>J_j$ by the bound for $v$,
and for $s>K_k$ by the bound for $w$. Thus
$p+q\le\min\{J_j,K_k\}$ when $k\le j$.
For $k>j$, \eqref{eq:spatial-degree} gives $p+q\le J_j+1$,
and $K_k\ge J_j+1$. Together with $p\le J_j$, this gives the joint index bound~\eqref{eq:corner-index-support}.  The smooth zero-trace $v_{00}$ and the zero $v_{1*}$ and $w_{0*}$ give the remaining assertions.
\end{proof}

\subsection{Derivation of coefficients $\alpha_{jp}$} When solving for $v_{jp}$ inside $\Omega$, we also get the expression $\alpha_{jp}$. 
Recall the 0-th term relation:
\begin{equation}\label{eq:zeroth-pair}
\begin{gathered}
 (-\Delta-\zeta)v_{00}^{in}+q\alpha_{00}=0,\qquad
 v_{00}^{in}|_\Gamma=0,\qquad \int_\Omega qv_{00}^{in}=1,\\
 v_{00}^{ex}=0,\qquad v_{00}^{in}(\lambda_0)=u_0,\qquad
 \alpha_{00}(\zeta)=(\zeta-\lambda_0)
                  \int_\Omega v_{00}^{in}(x;\zeta)u_0(x)\,dx.
\end{gathered}
\end{equation}
The last equality follows by pairing the first equation with $u_0$ and using $\int_\Omega qu_0=1$. In particular $\alpha_{00}'(\lambda_0)=\int_\Omega u_0^2$.

At the $(j,p)$ step, we wrote
$v_{jp}=v_{jp}^{(0)}+v_{jp}^{(1)}$ as in~\eqref{eq:v(0)} and~\eqref{eq:outer-cutoff-correction}. Here $v_{jp}^{(0)}$ is the
cutoff local model with the prescribed singular terms and exact zero
boundary trace. With the known data $f_{jp}^{\mathrm{out}}$
and $b_{jp}$ from~\eqref{eq:raw-outer-descent-data}, set
\begin{equation}\label{eq:regularized-data}
 F_{jp}^{\mathrm{out}}
   =f_{jp}^{\mathrm{out}}-(-\Delta-\zeta) v_{jp}^{(0)},\qquad
 \beta_{jp}=b_{jp}-\int_\Omega qv_{jp}^{(0)}\,dx.
\end{equation}
Recall $F_{jp}^{\mathrm{out}}\in L^2(\Omega)$.
The regular correction $v_{jp}^{(1)}\in H^2(\Omega)\cap H_0^1(\Omega)$
then solves
\begin{equation}\label{eq:correction}
(-\Delta-\zeta)v_{jp}^{(1)}+q\alpha_{jp}=F_{jp}^{\mathrm{out}},\qquad
 \int_\Omega qv_{jp}^{(1)}\,dx=\beta_{jp}.
\end{equation}
Pair \eqref{eq:correction} with $v_{00}$ and integrate by parts for the two regular zero-trace functions $v_{00}$ and $v_{jp}^{(1)}$. Using
\eqref{eq:zeroth-pair} gives
\begin{align*}
 \int_\Omega v_{00}F_{jp}^{\mathrm{out}}\,dx
 &=\int_\Omega v_{00} (-\Delta-\zeta) v_{jp}^{(1)}\,dx+\alpha_{jp}\\
 &=\int_\Omega v_{jp}^{(1)}(-\Delta-\zeta)v_{00}\,dx+\alpha_{jp}\\
 &=-\alpha_{00}\beta_{jp}+\alpha_{jp}.
\end{align*}
Consequently we get the explicit computation
\begin{equation}\label{eq:scalar-coefficient}
\displaystyle
 \alpha_{jp}(\zeta)
 =\int_\Omega v_{00}(x;\zeta)F_{jp}^{\mathrm{out}}(x;\zeta)\,dx
 +\alpha_{00}(\zeta)
   \left(b_{jp}-\int_\Omega q(x)v_{jp}^{(0)}(x;\zeta)\,dx\right).
\end{equation}
We also obtain the highest logarithms by direct induction. Set $c(\zeta)=\partial_yv_{00}(0;\zeta)$, $a=(c_2-c_1)/2$, $m=(c_1+c_2)/2$, $C_I=\pi a^2/4$, and $r_\zeta=-\zeta C_I/\pi$. For $n\ge0$,
\begin{equation}\label{eq:vw-top-outer-scalar}
 v_{2n+2,n}=r_\zeta^n v_{20},\qquad
 \alpha_{2n+2,n}=C_Ic(\zeta)^2r_\zeta^n.
\end{equation}
Indeed, the matching relation~\eqref{eq:vw-nonpositive-cross-log-identity}
identifies the $R^{-1}a_{2n+2,0,\,2n+1,n}$ term of $w_{2n+1,n}$ with the $r^{-1}a_{2n+2,n,\,2n+1,0}$ term of
$v_{2n+2,n}$. As in Appendix~\ref{appendix:firstfour}, the passage from
the $r\log r$ term of $v_{2n,n-1}$ through $w_{2n+1,n}$ multiplies
this term by $r_\zeta$. The fixed Grushin inverse therefore gives
$(v_{2n+2,n},\alpha_{2n+2,n})
=r_\zeta(v_{2n,n-1},\alpha_{2n,n-1})$ for $n\ge1$.
Starting from $\alpha_{20}=C_Ic(\zeta)^2$, given by the first-step
Green pairing, induction proves~\eqref{eq:vw-top-outer-scalar}.

\subsection{Regularity at tips $T_i\cap F$}
\begin{prop}\label{prop:tip-regularity}
At either ordinary tip face the index family is
\[
 E_{T_i}=\{(n/2,0):n\ge1\}.
\]
The admissible joint support at $F\cap T_i$ is $E_F\times E_{T_i}$, with terms including 
\[
 \eps^k(\log\eps)^q\rho^{n/2},\qquad
 k,n\ge1,\quad 0\le q\le\lfloor(k-1)/2\rfloor.
\]
\end{prop}
\begin{proof}
At $F\cap T_i$, use the explicit Green kernel~\eqref{eq:front-green}
and the conformal map~\eqref{eq:front-conformal}. Take $\eta=\Xi$
near $c_2$ and $\eta=-1/\Xi$ near $c_1$. With $d=c_2-c_1$,
$\tau_1=-1$ and $\tau_2=1$, their inverses are
\begin{equation}\label{eq:tip-conformal}
 \kappa_i(\eta)
 =c_i+\tau_i\frac{d\eta^2}{1-\eta^2},\qquad
 |\kappa_i'(\eta)|^2
 =\frac{4d^2|\eta|^2}{|1-\eta^2|^4}.
\end{equation}
Thus
\begin{equation}\label{eq:tip-root-change}
 v_i(\eta)=\frac{\sqrt d\,\eta}{\sqrt{1-\eta^2}},
 \qquad
 \kappa_i(\eta)=c_i+\tau_i v_i(\eta)^2,\qquad
 |Z-c_i|=\frac{d|\eta|^2}{|1-\eta^2|}.
\end{equation}
These are smooth invertible changes of the square root variable. In
\eqref{eq:inner-solve} the residual vanishes near the tips, so the
Green formula gives a harmonic correction there; finite energy and
zero trace make it smooth in $\eta$. Together with the model solution, this gives smooth grouped coefficients with zero trace
in the root coordinate. Their Taylor expansions give $\rho^{n/2}$,
$n\ge1$, without no logarithms. Smooth transport and
$\log r=\log\eps+\log|Z|$ preserve $q\le K_k$, giving the formal
support $E_F\times E_{T_i}$.

Along $T_i$ away from $F$, use the smooth chart~\eqref{eq:short-tip-map}.
Since $\Psi_0(v)=v$, it is smoothly asymptotic to the conformal chart:
\[
 \frac{p_i(\eps)}\eps+\tau_i(\eps)\Psi_\eps(v_i(\eta))^2
 =\kappa_i(\eta)+O(\eps).
\]
Extend the formal data as smooth root functions with zero trace.
Since $\rho=|\Psi_\eps(v)|^2$ is $|v|^2$ times a positive smooth
factor near $T_i$, their Taylor expansions retain the
same half-powers. For the exact finite-energy solution, multiplying
the pulled-back equation by its Jacobian gives a smooth elliptic
Dirichlet problem; removability at the root origin and boundary
regularity give the same half-power index family.
\end{proof}

\section{The exact solution}\label{sec:exact}
We prove Theorem~\ref{thm:main} in following steps: realize the formal
expansion by a Borel sum, correct its residual using the
established Grushin inverse, and derive the resonance expansion
from the exact scalar equation. We will then prove the conormality and polyhomogeneity of the resonant states in Theorem~\ref{thm:polyhomogeneous} by adding more commutator argument with the full boundary vector fields. 

\subsection{Borel sum and exact solution}

Using Borel sum, we first obtain a model solution using the 
compatible hierarchy derived in Theorem~\ref{thm:vw-constructive-hierarchy}  at fixed $\zeta$ and record the estimates
needed below. 
\begin{lemma}[Compatible Borel realization]\label{lem:borel}
For any  $\zeta$ in a fixed ball close to $\lambda_0$,  there exists a holomorphic family $(U_\eps,a_\eps)\in D_{\eps,\theta} \oplus \CC$ with the
prescribed $v,w$ asymptotics and scalar coefficients such that $U_{\eps}|_{\Gamma_\eps}=0$. Define the error
\begin{equation}\label{eq:short-flat-residual}
 f_\eps=(A_{\eps,\theta}-\zeta)U_\eps+qa_\eps,\qquad
 c_\eps=q^*U_\eps-1.
\end{equation}
Then for every $N,k,b$, they satisfy
\begin{equation}\label{eq:short-residual-global-class}
 \|\mathcal D^k\partial_\zeta^b f_\eps\|_{L^2}
       +|D_\eps^k\partial_\zeta^b c_\eps|
 \le C_{Nkb}\eps^N,
\end{equation}
where $\mathcal D$ is the boundary vector fields defined in
\eqref{eq:geometry-material-field}.
\end{lemma}
\begin{proof}
By Proposition~\ref{prop:tip-regularity}, the grouped tip coefficients are smooth
with zero trace in the actual root charts. Apply compatible Borel
summation in all local smooth and conormal seminorms following the standard procedure. Choose
the cutoffs independently of $\zeta$ on a slightly larger closed disk. 
Patching preserves the formal expansions and exact zero trace.
For the lift to the root chart $V^{\rm app}=U_\eps\circ\Phi_i$, also need to impose
\begin{equation}\label{eq:tipvanish}
    \Delta_vV^{\rm app}(\epsilon,0)=0.
\end{equation}
which can be achieved by subtracting
\[
 \tfrac12\Delta_vV^{\rm app}(\eps,0)\,\chi(v)v_2^2,
 \qquad \chi=1\ \hbox{near }0.
\] 
This enforces the condition without changing the trace or formal expansion. (See the following remark for explanation.)

Near $F\cap O$, the Borel estimates give, for arbitrary $A,B,k$,
\begin{equation}
    |\mathcal D^k f_\eps|\le C_{A,B,k}r^{A-2}\tilde\eps^B.
\end{equation}
Note $\Delta$ cost $r^{-2}$. At smooth banks use the
ordinary normal-derivative bounds included in the summation.
Taking $A=M+2$, $B=M$ gives $O(\eps^M)$. In bounded charts near $F$
away from the tips and $O$, $\eps^2f_\eps(\eps X,\eps Y)$ is rapirdly vanishing. Since $dx\,dy=\eps^2dX\,dY$, this gives
$\|\mathcal D^kf_\eps\|_{L^2}=O(\eps^{M-1})$.

Near a tip put $s=|v|$ and define the Jacobian and lift of $\Delta$ as
\[
\begin{aligned}
 \mathfrak J_\eps
 &=4\eps^2|\Psi_\eps(v)|^2\det D\Psi_\eps(v),\\
 \mathcal Q(\eps,\zeta)
 &=-\operatorname{div}_v\!\left[
  (\det D\Psi_\eps)(D\Psi_\eps)^{-1}(D\Psi_\eps)^{-T}\nabla_v\right]
  -\zeta\mathfrak J_\eps.
\end{aligned}
\]
Then $dx\,dy=\mathfrak J_\eps\,dv$ and
$\mathfrak J_\eps\asymp\eps^2s^2$.
Since $\Psi_\eps(v)=v+O(|v|^3)$,
$\mathcal QV^{\rm app}(0)=-\Delta_vV^{\rm app}(0)=0$.
The Borel bounds therefore give, since $q=0$ here,
\[
 G_\eps=\mathcal QV^{\rm app}
       =\mathfrak J_\eps(f_\eps\circ\Phi_i)
       =sO(\eps^M),\qquad\forall M.
\]
The tip-following identity $V(p_i(\eps))=\eps p_i'(\eps)$ gives
\[
 \Phi_i^*\mathcal D
 =\eps\partial_\eps|_v+c_0(\eps,s,\omega)s\partial_s
                         +c_1(\eps,s,\omega)\partial_\omega
\]
with uniformly smooth coefficients on the polar coordinates, so its iteration preserve this vanishing order. Consequently
\[
 |(\mathcal D^kf_\eps)\circ\Phi_i|
       \le C_{Mk}\eps^{M-2}s^{-1},\qquad
 \|\mathcal D^kf_\eps\|_{L^2(\mathrm{tip})}^2
       \le C\eps^{2M-4}\int s^{-2}\mathfrak J_\eps\,dv
       \le C\eps^{2M-2}.
\]

Elsewhere there is no scaling loss. Glue to an outgoing Poisson
extension on a fixed annulus; matching formal coefficients makes
the added defect smoothly $O(\eps^\infty)$ and leaves $f_\eps$ supported in a
fixed ball. A finite cover and $M\ge N+1$ give the global bound.
The formal normalization on $\supp q$ gives
$D_\eps^kc_\eps=O(\eps^N)$. Holomorphy and Cauchy estimates on a
smaller disk supply all spectral derivatives.
\end{proof}

\begin{rk}\label{rk:tip}
   The reason to have~\eqref{eq:tipvanish} is that the Laplacian of the lifted model solution $U_\eps\circ \Phi_i$ might not vanish at the tip even though it is $O(\eps^\infty)$. When the vanishing condition is not satisfied, then locally $f_\eps$ is not $L^2$ integrable because of the half powers. By modifying the solution via~\eqref{eq:tipvanish} we guarantee this condition. It changes the local expansion near the tips by adding terms which are half-power polynomials in $(\rho, \theta)$ and vanishing to $O(\eps^\infty)$, however it does not change the statement of the theorem and the index set stays the same. 
\end{rk}

For the Borel realization
and its defects in \eqref{eq:short-flat-residual}, set
\begin{equation}\label{eq:weak-exact-correction}
 (e_\eps,\beta_\eps)
   =-\mathcal P_\eps(\zeta)^{-1}(f_\eps,c_\eps),\qquad
 (u_\eps,\alpha_\eps)=(U_\eps+e_\eps,a_\eps+\beta_\eps).
\end{equation}
Recall for $\zeta$ in the fixed spectral disk, Theorem~\ref{thm:uniform-grushin}
gives the uniform bound
\begin{equation}\label{eq:section5-grushin-bound}
 \|\mathcal P_\eps(\zeta)^{-1}(f,c)\|_{D_{\eps,\theta}\oplus\C}
 \le C(\|f\|_{L^2}+|c|).
\end{equation}
So we have
\begin{thm}
\label{thm:short-exactification}
Define the graph norm in $D_{\epsilon, \theta}$ as $\|h\|_{{\rm gr},\eps}=\|h\|_{H^1}
+\|A_{\eps,\theta}h\|_{L^2}$.
The pair in \eqref{eq:weak-exact-correction} is the unique exact
normalized Grushin solution:
\begin{equation}\label{eq:section5-exact-system}
 (A_{\eps,\theta}-\zeta)u_\eps+q\alpha_\eps=0,
 \qquad q^*u_\eps=1.
\end{equation}
It is holomorphic in $\zeta$, and, for every $N,b\ge0$,
\begin{equation}\label{eq:uniform-model-correction}
 \|\partial_\zeta^b e_\eps\|_{{\rm gr},\eps}
       +|\partial_\zeta^b\beta_\eps|
 \le C_{Nb}\eps^N,
\end{equation}
uniformly on smaller spectral disks.
\end{thm}
\begin{proof}
Applying $\mathcal P_\eps$ to \eqref{eq:weak-exact-correction}
gives \eqref{eq:section5-exact-system}; invertibility gives uniqueness.
The global residual estimate \eqref{eq:short-residual-global-class}
and \eqref{eq:section5-grushin-bound} prove
\eqref{eq:uniform-model-correction} for $b=0$. Both the Borel
realization and the inverse are holomorphic, so Cauchy estimates
on a smaller disk give every fixed spectral derivative.
\end{proof}

\subsection{Expansion for $\alpha_\epsilon$}
 Put $D_\eps=\eps\partial_\eps$, and
$J_j=\lfloor(j-2)/2\rfloor$. Recall in
Section~\ref{sec: iteration_process} we determined the scalar
coefficients $\alpha_{jp}(\zeta)$ in~\eqref{eq:scalar-coefficient}. We collect them in a formal
series
\begin{equation}\label{eq:eigenvalue-formal-alpha}
 \widehat\alpha(\eps, \zeta)
 =\alpha_{00}(\zeta)+
       \sum_{j\ge2}\sum_{p=0}^{J_j}\eps^j(\lep)^p\alpha_{jp}(\zeta).
\end{equation}
All coefficients are holomorphic in $\zeta$. We will show that $\alpha_\epsilon$ is polyhomogeneous with respect to $\epsilon$, and the expansion above matches the actual solution.

\subsection{Conormal estimate for $\alpha_\epsilon$}
Write 
$\mathbf e_\eps=(e_\eps,\beta_\eps)$, so that
$\mathcal P_\eps\mathbf e_\eps=-(f_\eps,c_\eps)$.
We use the commutator argument to prove the conormality, following the style of
\cite[Proposition~11]{MazzeoZhu1}.
All constants below are uniform on smaller spectral disks.

For a general vector field $Z=\nu D_\eps+B\cdot\nabla$, with constant
$\nu\in\{0,1\}$, let $\mathbf Z=\operatorname{diag}(Z,\nu D_\eps)$.
The full Grushin commutator, initially away from the tips, is
\begin{equation}\label{eq:regional-grushin-commutator}
 [\mathbf Z,\mathcal P_\eps]
 =\begin{pmatrix}[Z,A_{\eps,\theta}-\zeta]&B\cdot\nabla q\\
                         \ell_B&0\end{pmatrix},
 \qquad
 \ell_B u=-q^*(B\cdot\nabla u)
          =\int\operatorname{div}(qB)u.
\end{equation}
Note the off diagonal terms all vanish when away from the support of $q$.

\begin{lemma}
\label{lem:material-grushin-commutators}
Let $\mathcal D=D_\eps+V$ be \eqref{eq:geometry-material-field}.
Set $\mathcal K_1=[V,A_{\eps,\theta}]$ and
$\mathcal K_{\ell+1}=[V,\mathcal K_\ell]$. Then
every $\mathcal K_\ell$ has order at most two and satisfies
\begin{equation}\label{eq:material-weak-commutator-bound}
 \|\mathcal K_\ell h\|_{V_\eps^*}\le C_\ell\|h\|_{H^1}.
\end{equation}
The exact correction consequently satisfies
\begin{equation}\label{eq:short-material-flatness}
 \|\mathcal D^k\partial_\zeta^b e_\eps\|_{H^1}
       +|D_\eps^k\partial_\zeta^b\beta_\eps|
 \le C_{Nkb}\eps^N
 \qquad\text{for every }N,k,b.
\end{equation}
\end{lemma}
\begin{proof}
    Since $V$ vanishes in the complex scaled region, its commutator is
restricted near $F$. The identity
$[V,\partial_i]=-(\partial_iV^j)\partial_j$ gives
\begin{equation}\label{eq:material-strong-commutator}
 \begin{split}
 \mathcal K_1&=2(\partial_iV^j)\partial_{ij}
                         +(\Delta V^j)\partial_j,\\
 \mathcal K_1&=2\Delta+2C_f'(x)\partial_{xy}+C_f''(x)\partial_y
                   \quad\hbox{near }x_0,\qquad C_f=xf'(x)-f(x).
 \end{split}
\end{equation}
With
$d=\operatorname{div}V$ and
$S^{ij}=\partial_iV^j+\partial_jV^i$, its weak form is
\[
 \mathcal K_1h=\partial_i(S^{ij}\partial_jh)
                         -(\partial_jd)\partial_jh.
\]
This proves \eqref{eq:material-weak-commutator-bound} for $\ell=1$.
Repeated commutators remain second order with bounded smooth
coefficients supported in a fixed compact set, proving~\eqref{eq:material-weak-commutator-bound} for higher $\ell$. The off-diagonal entries in
\eqref{eq:regional-grushin-commutator} vanish because $V=0$ near
$\supp q$.

To justify differentiation on the moving domains, use the flow
generated by $V$ to pull the weak Grushin problems back to a fixed
slice. This flow carries $\Gamma_\eps$ to $\Gamma_{e^s\eps}$ and is the
identity near $\supp q$. The pulled-back forms depend smoothly on $s$,
with uniformly equivalent Sobolev norms for bounded $s$. The weak
inverse~\eqref{eq:merged-weak-grushin-bound} can commute with differentiation,
giving the identity
\begin{equation}\label{eq:material-differentiated-grushin}
 \mathcal P_\eps
   \binom{\mathcal D^me_\eps}{D_\eps^m\beta_\eps}
 =-\binom{\displaystyle\mathcal D^mf_\eps
       +\sum_{\ell=1}^m\binom m\ell
                    \mathcal K_\ell\mathcal D^{m-\ell}e_\eps}
                   {D_\eps^mc_\eps}.
\end{equation}
The weak inverse, \eqref{eq:material-weak-commutator-bound}, and
induction on $m$ prove \eqref{eq:short-material-flatness} for $b=0$.
Holomorphy and Cauchy estimates give the bound for $b>0$ in~\eqref{eq:material-weak-commutator-bound}.
\end{proof}

\subsection{Proof of Theorem~\ref{thm:main}}
\begin{proof}
Recall from the discussion of Section~\ref{ss:resonance-unique}, for small $\epsilon$ and $\zeta$ near $\lambda_0$, there is a simple root $\lambda_\epsilon$ satisfying $\alpha_\epsilon(\lambda_\epsilon)=0$. Using the formal expansion of $\alpha_\epsilon$ in~\eqref{eq:eigenvalue-formal-alpha}, we compute the formal expansion of $\lambda_\eps$ by substituting
\begin{equation}\label{eq:eigenvalue-formal-resonance}
 \widehat\lambda
 =\lambda_0+\sum_{j\ge2}\sum_{p=0}^{J_j}
                         \lambda_{jp}\eps^j(\log\eps)^p.
\end{equation}
into $\hat \alpha (\hat\lambda)=0$. Denote the finite cut off correction 
$\widehat\delta_{<J}=\sum_{2\le j<J}\sum_p
\lambda_{jp}\eps^j(\lep)^p$ and pick out coefficients of $\eps^J(\lep)^P$ in the expansion (denoted by $\cdot|_{[\eps^J(\lep)^P]}$),  we inductively obtain 
\begin{equation}\label{eq:vw-all-lambda-recursion}
\begin{split}
 \lambda_{JP}=-\frac1N\Bigg\{&
 \sum_{\ell=2}^{\lfloor J/2\rfloor}
       \frac{\alpha_{00}^{(\ell)}}{\ell!}
                         \widehat\delta_{<J}^{\,\ell}\\
 &+\sum_{j=2}^{J}\sum_{p=0}^{J_j}\eps^j(\lep)^p
       \sum_{\ell=0}^{\lfloor(J-j)/2\rfloor}
       \frac{\partial_\zeta^\ell\alpha_{jp}}{\ell!}
                         \widehat\delta_{<J}^{\,\ell}\Bigg\}_{[\eps^J(\lep)^P]}.
\end{split}
\end{equation}
Every positive-order factor has $j-2p\ge2$, so
product terms have $j-2p\ge4$. Thus the recursion preserves the
 logarithmic bounds, and the highest-log coefficient below
comes from linear contribution.
We give the first few terms here
\[
\begin{aligned}
 \lambda_\eps={}&\lambda_0+\lambda_{20}\eps^2+\lambda_{30}\eps^3
                 +\lambda_{41}\eps^4\log\eps+\lambda_{40}\eps^4
                 +O\!\left(\eps^5(1+|\log\eps|)\right),\\
 \lambda_{20}&=-\alpha_{20}/N,\qquad
 \lambda_{30}=-\alpha_{30}/N,\qquad
 \lambda_{41}=-\alpha_{41}/N,\\
 \lambda_{40}&=-\frac1N\left(
     \alpha_{40}+\alpha_{20}'\lambda_{20}
                       +\tfrac12\alpha_{00}''\lambda_{20}^2\right).
\end{aligned}
\]

Inductively by~\eqref{eq:vw-top-outer-scalar}
we also have
\begin{equation}\label{eq:vw-highest-lambda}
 \lambda_{2n+2,n}
 =-\frac{\alpha_{2n+2,n}(\lambda_0)}N
 =-\frac{\pi a^2\beta^2}{4N}
             \left(-\frac{\lambda_0a^2}{4}\right)^n.
\end{equation}

By~\eqref{eq:short-material-flatness}, the correction to the formal Borel sum satisfies
$$
D_\eps^k\partial_\zeta^b\beta_\eps=O(\eps^N), \forall N.
$$
Since we have all derivative control for $\beta_\eps=\alpha_\eps-a_\eps$ and $a_\eps$ is the Borel sum realization of $\hat\alpha$. By~\eqref{eq:scalar-bilipschitz}, we can apply implicit function theorem to get $\lambda_\eps$ and its derivative control
\begin{equation}\label{eq:eigenvalue-final-sharp-remainder}
\left|D_\eps^m
       \left(\lambda_\eps-\lambda_0-
          \sum_{j=2}^{J}\sum_{p=0}^{J_j}
                  \lambda_{jp}\eps^j(\log\eps)^p\right)\right|
 \le C_{Jm}\eps^{J+1}
       (1+|\log\eps|)^{\lfloor(J-1)/2\rfloor}.
\end{equation}
That is, $\lambda_\eps\sim\hat\lambda$ including all $D_\eps$ derivatives.
\end{proof}

\subsection{Conormality of the resonance states}
Recall $\mathcal V_b(\mathcal M)$ denote the smooth vector fields tangent
to every boundary face. We will prove the conormality of the remainder $e_\eps = u_\eps-U_\eps$ by commuting Grushin operator with $\calV_b(\calM)$. 
\begin{prop}[Conormality of the remainder]
\label{prop:remainder-conormality}
 For every compact set $K\subset\mathcal M$, the correction term $e_\eps=u_\eps-U_\eps$
satisfies that, for every finite product of $\mathcal W=V_1V_2\dots V_k$, $V_i \in \mathcal V_b(\mathcal M)$ and every $N,b$,
\begin{equation}\label{eq:remainder-b-conormality}
 \sup_{K}
      |\mathcal W\partial_\zeta^b e_\eps|
       \le C_{K,N,\mathcal W,b}\eps^N.
\end{equation}
The estimates are uniform with spectral
derivatives. In the tip root
chart its lift also vanishes to infinite order in every smooth root seminorm, that is,
\begin{equation}\label{eq:short-root-flatness}
 \|D_v^k\partial_\zeta^b(e_\eps\circ \Phi_i)\|_{C^m(D_0)}
       =O(\eps^N)\qquad\text{for every }N,k,b,m.
\end{equation}
\end{prop}
\begin{proof}
    It suffices to use the local generators of $\calV_b(\calM)$ in
\eqref{eq:geometry-material-field}--\eqref{eq:geometry-tip-fields};
smooth-coefficient combinations and products follow by
Leibniz's rule. We will first give the form of estimates for commutators:
\begin{equation}\label{eq:regional-commutator-sobolev-bound}
 \|[Z,P]H\|_{H^m(K_0)}
       \le C_{m,Z}\|H\|_{H^{m+2}(K_1)}
\end{equation}
for $Z=\nu D+B^j\partial_j$ is a generator for $\calV_b(\calM)$, $P=(-\Delta-\zeta)$ or its pullback to the smooth tip chart, and compact set $K_0\subset K_1$.

The computation is standard and rather tedious, so we will summarize here using a general formula. If
$P=-a^{ij}\partial_{ij}+b^j\partial_j+c$, with $a^{ij}=a^{ji}$, and
$Z=\nu D+B^j\partial_j$, where $\nu\in \RR$ and $D$ is a vector field independent of $\epsilon$, then
\begin{equation}\label{eq:outer-regional-commutators}
 \begin{split}
 [Z,P]={}&\bigl(-Za^{ij}
       +a^{ik}\partial_kB^j+a^{jk}\partial_kB^i\bigr)\partial_{ij}\\
 &+\bigl(a^{ij}\partial_{ij}B^k
               +Zb^k-b^j\partial_jB^k\bigr)\partial_k+Zc .
 \end{split}
\end{equation}
Thus uniform smooth coefficient bounds imply
\eqref{eq:regional-commutator-sobolev-bound}. The finite-rank
Grushin terms are controlled by
\eqref{eq:regional-grushin-commutator}. If $P=\mathfrak w(-\Delta-\zeta)$ for a scalar factor $\mathfrak w$,
then there is a relation
\begin{equation}\label{eq:regional-weight-commutator}
 [Z,(-\Delta-\zeta)]
 =\mathfrak w^{-1}
       \bigl([Z,P]-(Z\log\mathfrak w)P\bigr).
\end{equation}

Now we discuss the computation based on the region division in Section~\ref{ss:VbM}. In (1) (2) and (3), direct computation of these vector fields shows the commutators have uniformly smooth coefficients n on bounded patches, so \eqref{eq:regional-commutator-sobolev-bound} holds. Now for each of the three regions, fix a base point $x_*$, we will use rescaled coordinates $\tau_a(z)=x_*+az$ with scale $a\sim 1, \eps, r>C_\eps$. Set rescaled operators and derivatives of error
\[
 g_k=\mathcal D^ke_\eps,\qquad G_k=\tau_a^*g_k,\qquad
 P_a=a^2\tau_a^*(-\Delta-\zeta)(\tau_a^*)^{-1},\qquad
 \mathcal K_{\ell,a}=a^2\tau_a^*\mathcal K_\ell(\tau_a^*)^{-1}.
\]
Equation~\eqref{eq:material-differentiated-grushin} becomes 
\[
 \begin{aligned}
 P_aG_k&=\mathcal F_{k,a}
       -\sum_{\ell=1}^k\binom k\ell\mathcal K_{\ell,a}G_{k-\ell},\\
 \mathcal F_{k,a}&=-a^2\tau_a^*
                 (\mathcal D^kf_\eps+qD_\eps^k\beta_\eps).
 \end{aligned}
\]
Lemma~\ref{lem:borel} makes $\mathcal F_{k,a}$ smooth and vanishing to $\eps^\infty$, while
\eqref{eq:regional-commutator-sobolev-bound} gives
\[
 \|\mathcal K_{\ell,a}G_{k-\ell}\|_{H^s(K_1)}
       \le C_{\ell,s}\|G_{k-\ell}\|_{H^{s+2}(K_2)}.
\]
Interior or Dirichlet boundary elliptic regularity therefore yields 
\begin{equation}\label{eq:regional-elliptic-estimate}
 \begin{split}
 \|G_k\|_{H^{s+2}(K_0)}\le C_{k,s}\Bigl(
 &a^{-1}\|g_k\|_{H^1(K_a')}
       +\|\mathcal F_{k,a}\|_{H^s(K_1)}\\
 &+\sum_{\ell=1}^k\|G_{k-\ell}\|_{H^{s+2}(K_2)}\Bigr).
 \end{split}
\end{equation}
Lemma~\ref{lem:material-grushin-commutators} bounds first term by
$C_Ma^{-1}\eps^M=O(\eps^N)$ for every $N$, since $a\ge c\eps$.  Starting at $k=0$, induct on $k$, using the commutator bounds we get $\|G_k\|_{H^{s+2}(K_0)}=O(\eps^N)$ for every $s,N$.
Sobolev embedding $H^{m+2}\hookrightarrow C^m$ in dimension two
and Cauchy estimates in $\zeta$ give, for every $N,k,b,m$,
\begin{equation}\label{eq:short-local-flatness}
 \|(\mathcal D^k\partial_\zeta^b e_\eps)
                      (x_*+a\,\cdot)\|_{C^m(K_0)}=O(\eps^N),
\end{equation}
and the same bounds for products of the local boundary generators
follow by Leibniz's rule.

In region (4) around the moving tips, we need to pullback all the functions to the local smooth chart $\Phi_i$. There is no essential difference to the first three regions, except the operator $P$ is transformed to
\begin{equation}\label{eq:root}
 \mathcal Q(e_\eps\circ\Phi_i)
 =-\mathfrak J_\eps(f_\eps\circ\Phi_i).
\end{equation}
where $\mathcal Q,\mathfrak J_\eps$ are from
Lemma~\ref{lem:borel}. Put $s=|v|$ and $D_v=\eps\partial_\eps|_v$, which preserves the zero trace. Differentiating with respect to $\eps$ at fixed root coordinates ($D_v$) differs from the pull back of $\calD$  by $\epsilon$-independent terms whose coefficients vanish at the tip.
That is,  $\Phi_i^*\mathcal D-D_v$ are
$O(s)$ and smooth in the polar coordinates.  Expanding powers,
using Poincar\'e's inequality
with zero bank trace, we can control the $D_v$ derivatives by $\calD$ and lower order terms:
\begin{equation}\label{eq:H1root}
    \begin{split}
 \|D_v^k(e_\eps\circ\Phi_i)\|_{H^1}
 \le C_k\Bigl(&\|\mathcal D^ke_\eps\|_{H^1}\\
 &+\sum_{j<k}\|D_v^j(e_\eps\circ\Phi_i)\|_{H^{k-j+1}}\Bigr).
 \end{split}
\end{equation}
Using Lemma~\ref{lem:borel} and induction we get a bound for the left side. 

Commuting $D_v$ with the lifted equation~\eqref{eq:root} gives
\[
 \begin{split}
 \mathcal QD_v^k(e_\eps\circ\Phi_i)
 ={}&-D_v^k\!\left[\mathfrak J_\eps(f_\eps\circ\Phi_i)\right]-\sum_{\ell=1}^k\binom k\ell
 (D_v^\ell\mathcal Q)D_v^{k-\ell}(e_\eps\circ\Phi_i).
 \end{split}
\]
The first term is rapidly vanishing in any seminorms by Lemma~\ref{lem:borel}, and the
commutator terms $D_v^\ell\mathcal Q$ satisfy the same
$H^{m+2}\to H^m$ bound. The preceding $H^1$ estimate~\eqref{eq:H1root} and boundary
elliptic regularity therefore give the same induction, starting
Sobolev embedding and Cauchy
estimates yield~\eqref{eq:short-root-flatness}.

Every fixed product of lifted boundary fields is bounded by finitely
many smooth root seminorms, since these fields are combinations of
$D_v,s\partial_s,\partial_\omega$ with smooth polar coefficients.
Together with~\eqref{eq:short-local-flatness}, this proves
\eqref{eq:remainder-b-conormality}.

\end{proof}

\subsection{Proof of Theorem~\ref{thm:polyhomogeneous}}
\begin{proof}
We have already proved the polyhomogeneity of $\lambda_\eps$ with
the formal expansion $\widehat\lambda$. For fixed $\zeta$, apply
Lemma~\ref{lem:borel} and Proposition~\ref{prop:remainder-conormality}
to $u_\eps=U_\eps+e_\eps$. The correction satisfies
$$
 |V_1V_2\dots V_k\partial_\zeta^b e_\eps|
 \le C_N\eps^N, \forall N, \forall V_i\in \calV_b(\calM).
$$ 
Near $F\cup O$ this directly shows that the admissible index families
remain $E_F$ and $E_O$ in~\eqref{eq:joint-index-family}. At $F\cap O$,
use $\eps=r\tilde\eps$ to obtain
\[
 \eps^N=r^N\tilde\eps^N=O(r^A\tilde\eps^B),
 \qquad N\ge\max(A,B),
\]
so the compatible Borel expansions retain all mixed remainder bounds.

Near the moving tips $T_i$, as discussed in Remark~\ref{rk:tip},
there may be $O(\eps^\infty\rho^{k/2})$ corrections in $e_\eps$.
By~\eqref{eq:short-root-flatness}, Taylor expansion in the root chart
through degree $L$ has remainder $O(\eps^N\rho^{(L+1)/2})$ for every
$N$, with all conormal and spectral derivatives. Thus $E_T$ is
unchanged, including at $F\cap T_i$. Near the screens $S_\pm$,
smoothness and zero trace give the usual Taylor expansion with
index family $E_S$.

Finally, all estimates are uniform with spectral derivatives.
Theorem~\ref{thm:main} shows that $\lambda_\eps$ differs from any
conormal Borel realization of $\widehat\lambda$ by $O(\eps^\infty)$
with all derivatives.
Replacing that realization by $\lambda_\eps$ in $U_\eps$ therefore
changes it by an $O(\eps^\infty)$ term in the same seminorms, as does adding
$e_\eps(\lambda_\eps)$. Formal substitution preserves the stated
index bounds and this proves the theorem.
\end{proof}

\appendix
% Clean replacement for Appendix A, using the horizontal aperture I_{-epsilon,epsilon}.
% Replace the existing Appendix A by this file, after the existing \appendix.
% Uses the manuscript preamble, macros, cross-references, and figure assets.

\section{Explicit computation for the first four terms}\label{appendix:firstfour} \addtocontents{toc}{\protect\setcounter{tocdepth}{1}}

In this appendix we include the explicit computation for the first four terms. We hope to use the calculations to show explicitly where the logarithmic terms appear. In this computation we define
$$I_{-\epsilon,\epsilon}:=\{\gamma(x)=(x,f(x)):-\epsilon<x<\epsilon\},
\qquad \Gamma_\epsilon:=\Gamma\backslash I_{-\epsilon,\epsilon}.$$

This gives the limiting endpoints $(-1,0)$ and $(1,0)$ on the front face. The actual aperture tips are
\[
 \gamma(-\epsilon)=(-\epsilon,f(-\epsilon)),\qquad
 \gamma(\epsilon)=(\epsilon,f(\epsilon)).
\]
Their scaled positions and radii satisfy
\[
\begin{aligned}
 \frac{\pm\epsilon+if(\pm\epsilon)}{\epsilon}
 &=\pm1+i\left(\frac{f''(0)}2\epsilon
       \pm\frac{f'''(0)}6\epsilon^2
       +\frac{f^{(4)}(0)}{24}\epsilon^3\right)+O(\epsilon^4),\\
 \frac{|\gamma(\pm\epsilon)|}{\epsilon}
 &=1+\frac{f''(0)^2}{8}\epsilon^2
       \pm\frac{f''(0)f'''(0)}{12}\epsilon^3+O(\epsilon^4).
\end{aligned}
\]
This is the same aperture used in Appendix~\ref{appendix:circle}.

For reference later, the boundary conditions for $w_{kk'}$ for the first 4 steps are:
\begin{align*}
 w_{1q}|_b&=0,\\
 w_{2q}|_b&=-\sigma_b d_1^bR\partial_\theta w_{1q},\\
 w_{3q}|_b&=-\sigma_b d_1^bR\partial_\theta w_{2q}
 -R^2\left(\sigma_b d_2^b\partial_\theta
                 +\frac{(d_1^b)^2}{2}\partial_\theta^2\right)w_{1q},\\
 w_{4q}|_b&=-\sigma_b d_1^bR\partial_\theta w_{3q}
 -R^2\left(\sigma_b d_2^b\partial_\theta
                 +\frac{(d_1^b)^2}{2}\partial_\theta^2\right)w_{2q}\\
 &\quad-R^3\left(\sigma_b d_3^b\partial_\theta
       +d_1^bd_2^b\partial_\theta^2
       +\frac{\sigma_b(d_1^b)^3}{6}\partial_\theta^3\right)w_{1q}.
\end{align*}

To deal with the curved boundary, choose a one-sided local conformal boundary chart $F$, smooth up to the boundary, with $F(x_0)=0$ and $F'(x_0)=1$, which sends $\Gamma$ near $x_0$ to the real axis. Such charts are chosen separately on the interior and exterior sides. Write $G=F^{-1}$ and denote by $\hat\Delta$ the flat Laplacian in $\hat z=F(z)$; thus $\Delta_z=|F'(z)|^2\hat\Delta$ on pulled-back functions.

\begin{figure}[H]
    \centering
    \includegraphics[width=\linewidth]{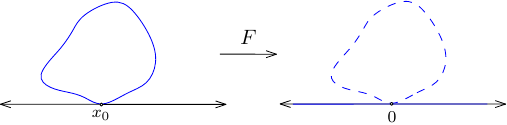}
    \caption{$x_0$ represents the bottom of the boundary. F maps a part of $\Gamma$ near $x_0$ to the real line.}
    \label{fig:F_map}
\end{figure}

Note $F$ is a conformal transform with a smooth inverse $G$, hence $|F'(z)|^{-2} = |G'(\hat z)|^2$ has a smooth asymptotic expansion at 0. We use two sets of polar coordinates here, related by $\hat z =\hat r e^{i\hat \theta}=F(re^{i\theta})$.
Since $F'(x_0)=1$, we have a Taylor expansion $|F'(z)|^{-2}=1+\sum_{k\geq1}c_k(\hat\theta)\hat r^k$; in the recurrences below, $c_0=1$. The illustration in \cref{fig:F_map} shows how the boundary is flatten while $F(x_0)=0$.

\subsection{Step 0: solve for $v_{0j'}$ and $w_{0k'}$}\label{ss:step0}

\subsubsection{$v_{0j'}$}
We start with solving $v_{0j'}$. The equations involved are
\begin{equation}
\begin{split}
    &(-\Delta-\zeta) v_{0j'} = -q\sum_{s\geq j'}\binom{s}{j'}(\log r)^{s-j'}\alpha_{0s}
       \\ &\qquad{}-\frac{2(j'+1)}{r} \partial_{r} v_{0,j'+1} +\frac{(j'+1)(j'+2)}{r^{2}}v_{0,j'+2} , \\
    & \int_{O_+} q v^{in}_{0j'}=\delta_{0j'}-\sum_{s>j'}\binom{s}{j'}\int_{O_+}q(-\log r)^{s-j'}v^{in}_{0s},\\
    &v_{0j'}|_{\Gamma\setminus{x_0}} =0,\\
    &v_{0j'}\sim  \sum_{k, k'\geq 0 } r^{k} (\log r)^{k'} a_{0j'kk'}(\theta), \qquad r\to 0.
\end{split}
\end{equation}
Recall that $q$ is only supported in $O_+$, so we will not see $q$ term when we are solving for $v_{jj'}^{ex}$. 
If $J_0\geq1$, start by solving $v_{0j'}^{in}$ from the top order of $j'$ from $J_{0}$; $v^{in}_{0J_0}$ satisfies 

\begin{equation}
\label{eq: v_0J0}
    \begin{split}
        &(-\Delta-\zeta)\, v^{in}_{0J_0} = -q\, \alpha_{0J_0}, \\
        &v^{in}_{0J_0}\big|_{\Gamma\setminus{x_0}} = 0, \\
        &\int_{O_+} q\, v^{in}_{0J_0} = 0, \\
        &v^{in}_{0J_0} \sim \sum_{k,k'\geq 0} r^{k} (\log r)^{k'}\, a^{in}_{0J_0kk'}(\theta), \qquad r\to 0.
    \end{split}
\end{equation}
Since the asmptotics near $x_0$ does not have growing terms, the boundary condition is extended to the whole $\Gamma$.
The operator 
$P(\zeta)$ is invertible, therefore with a right hand side $\begin{pmatrix} 0\\ 0 \end{pmatrix}$ we get $v^{in}_{0J_{0}}=0$ and $\alpha_{0J_{0}}=0$. The condition that needs to be satisfied by $v^{ex}_{0J_0}$ is almost the same except that the equation for $v_{0J_0}^{ex}$ is 
$$(-\Delta-\zeta)\, v^{ex}_{0J_0}=0$$
and $v_{jj'}^{ex}$ are defined on the domain $O_-$. Here, $v_{0J_0}^{ex}$ has no source, is outgoing, vanishes on $\Gamma$, has no non-decaying asymptotics as $r\to 0$ at $x_0$. Since $\zeta$ is not a resonance of the exterior problem, these facts give $v_{0J_0}^{ex}=0$.

Going down through $j'$, the same argument then continues and we can show $v^{in/ex}_{0j'}=0$ and $\alpha_{0j'}=0$ for all $1\leq j'\leq J_{0}$.  
At each descending step the higher logarithmic rows have already vanished, so the additional source and normalization sums vanish. If $J_0=0$, we proceed directly to the following system for $v_{00}^{in}$.

The equation for $v_{00}^{in}$ is different for the integral condition:
\begin{equation}
\begin{split}
    &(-\Delta-\zeta) v^{in}_{00}+q\alpha_{00}=0,\\
    &\int_{O_+} q v^{in}_{00}=1,\\
    &v^{in}_{00}|_{\Gamma}=0,\\
    &v^{in}_{00} \sim \sum_{k,k'\geq 0} r^{k} (\log r)^{k'}\, a^{in}_{00kk'}(\theta), \qquad r\to 0.
\end{split}
\end{equation}

This has a unique solution $(v_{00}^{in}, \alpha_{00})$ by isomorphism of the Grushin operator. Note that the solution depends on $\zeta$. Integrating against $u_{0}$ we have $$(\lambda_{0}-\zeta)\langle v_{00}^{in}, u_{0} \rangle=-\alpha_{00}(\zeta)\langle q, u_0 \rangle = -\alpha_{00}$$
since $\langle q, u_0\rangle =1 $ by our assumption on $q$.  

We will now find the coefficients $a_{00kk'}^{in}$ in the expansion of $v_{00}^{in}$. Recall that $q$ is compactly supported away from $x_0$, hence near $x_0$ the system is given by
$$(-\Delta-\zeta)v_{00}^{in}= 0.$$

Using the diffeomorphism $F$ described in the beginning, the equation we solve becomes (locally)
\begin{equation}
    -\hat\Delta v_{00}^{in} =|F'|^{-2} \zeta v_{00}^{in}, \ v_{00}^{in}|_{\overline{\RR}\setminus\{0\}}=0.
\end{equation}
Since $|F'|^{-2}$ is smooth, $v_{00}^{in}$ is smooth by elliptic regularity. Working out the expansion for $v_{00}^{in}$ in the $\hat z$ coordinates (note there are no logarithmic terms):
\begin{equation}
v_{00}^{in} \sim \sum_{k\geq 1} \hat a_{00k0}(\hat \theta) {\hat r}^k
\end{equation}
That is
\begin{equation}
    ((\hat r\partial_{\hat r})^2 + \partial_{\hat \theta}^2)\sum \hat a^{in}_{00k0}(\hat \theta) {\hat r}^k = -\zeta{\hat r}^2 (1+\sum_{k\geq 1} c_k(\hat \theta) {\hat r}^k) (\sum \hat a^{in}_{00j0}(\hat \theta) {\hat r}^j) .
\end{equation}

With the Dirichlet boundary condition, we have $\hat a_{0010}(\hat \theta)=C_1\sin(\hat \theta)$ and $\hat a_{0020}(\hat \theta) = C_2\sin (2\hat \theta)$, and the later coefficients satisfy 
$$
\hat a''_{00k0} + k^2\hat a_{00k0}=-\zeta\sum_{i+j=k-2}c_i(\hat \theta)\hat a_{00j0}(\hat \theta), \ \hat a_{00k0}|_{\hat \theta=0,\pi}=0.
$$
and are determined up to a multiple of $\sin(k\hat{\theta})$, fixed by the global solution. 
Since the boundary curve $\Gamma$ could be curved near $x_0$,  $c_i(\hat \theta)$ might not vanish, hence the curvature of the boundary shows up in the expansion.
Once we obtain the expansion,
using the relation $\hat r e^{i\hat \theta}=F(re^{i\theta})$ we obtain the expansion with respect to the original polar coordinates:
\begin{equation}
    v_{00}^{in} \sim \sum_{k\geq 1} \hat a_{00k0}(\hat \theta) {\hat r}^k \sim \sum_{k\geq 1} a_{00k0}(\theta) r^k.
\end{equation}
We note here that since $F$ is smooth at 0, the map $(\hat r,\hat \theta) \rightarrow (r,\theta)$ does not introduce extra logs.
Note that the first term is still the same
$$
a_{0010}^{in} = C_1\sin(\theta),
$$
but the terms after will be altered by the expansion of $(\hat r,\hat \theta)$.

Now we turn to $v_{00}^{ex}$; for the same reason that $v_{0J_0}^{ex}=0$, we have $v_{00}^{ex}=0$. Therefore, $a_{00kk'}^{ex}=0$.

\subsubsection{$w_{0k'}$}
Near the front face, we want to solve for $w_{0k'}$ such that it satisfies
\begin{equation}
\begin{split}
    -\tilde\Delta w_{0k'}=\frac{2(k'+1)}{{R}} \partial_{{R}} w_{0, k'+1} + \frac{(k'+1)(k'+2)}{{R}^{2}}w_{0, k'+2}\\
    w_{0k'}|_{\tilde \Gamma}=0\\
    w_{0k'}\sim \sum_{j\geq 1 ,j'\geq 0} {R}^{-j}(-\log{R})^{j'}a_{jj'0k'}(\theta).
\end{split}    
\end{equation}

By our assumption discussed in \cref{subsec: equation_faces}, solving for $w_{0k'}$ top-down, the first potentially non-zero $w_{0k'}$ is at some $k'=K_0$. However, this means that for $k'=K_0$,

\begin{equation}
\begin{split}
    -\tilde\Delta w_{0K_0}=0\\
    w_{0K_0}|_{\tilde \Gamma}=0\\
    w_{0K_0}\sim \sum_{j\geq 1, j'\geq 0} {R}^{-j}(-\log{R})^{j'}a_{jj'0K_0}(\theta).
\end{split}    
\end{equation}
 Since $w_{0K_0}$ decays at $\infty$ and vanishes on ${\tilde \Gamma}$, by the maximum principle applied to $w_{0K_0}$ so $w_{0K_0}=0$. Following the same justification down until $k'=0$, we have that $w_{0k'}=0$ for all $k'$.

\subsection{Step 1: Solve for $v_{1j'}$ and $w_{1k'}$}

\subsubsection{$v_{1j'}$}
First, we need to solve for $v_{1j'}$ satisfying 
\begin{equation}
    \begin{split}
        &(-\Delta -\zeta) v_{1j'}=-q\sum_{s\geq j'}\binom{s}{j'}(\log r)^{s-j'}\alpha_{1s}
           \\ &\qquad{}- \frac{2(j'+1)}{r}\partial_{r} v_{1, j'+1}+\frac{(j'+1)(j'+2)}{r^2}v_{1, j'+2},\\
        &\int_{O_+} q v^{in}_{1j'}=-\sum_{s>j'}\binom{s}{j'}\int_{O_+}q(-\log r)^{s-j'}v^{in}_{1s},\\
        &v_{1j'}|_{{\Gamma\setminus{x_0}}}=0,\\
        &v_{1j'} \sim \sum_{k,k'\geq 0} r^{k-1} (\log r)^{k'}\, a_{1j'kk'}(\theta), \qquad r\to 0.
    \end{split}
\end{equation}

From $w_{0k'}=0$, the predetermined asymptotics coefficient $a_{1j'0k'}(\theta)=0$ for all $k'$ and $j'$. By the same justification in Step 0, $v^{in/ex}_{1j'}=0$ for all $j'$, and $\alpha_{1j'}(\zeta)=0$. 

\subsubsection{$w_{1k'}$}
As $\epsilon\to 0$, the boundary on the front face is written as ${\tilde \Gamma}=\{({R}, \theta_{\pm}): {R}\geq 1, \theta_-= \pi, \theta_+=0\}$. Given our boundary condition computed earlier, and the fact that $w_{0k'}=0$ for all $k'$, $w_{1k'}$ satisfies
\begin{equation}\label{eq: w_1k'}
    \begin{split}
         &-\tilde\Delta w_{1k'}=\frac{2(k'+1)}{{R}} \partial_{{R}} w_{1, k'+1} + \frac{(k'+1)(k'+2)}{{R}^{2}}w_{1, k'+2}\\
        &w_{1k'}|_{\tilde \Gamma}=0\\
        &w_{1k'}\sim \sum_{j,j'\geq 0} {R}^{1-j}(-\log{R})^{j'} a_{jj'1k'}(\theta), \qquad {R} \to \infty
    \end{split}
\end{equation}

If $K_1\geq1$, solve this top-down, starting from $k'=K_1$; $w_{1K_1}$ satisfies

\begin{equation}
    \begin{split}
         &-\tilde\Delta w_{1K_1}=0,\\
        &w_{1K_1}|_{\tilde \Gamma}=0,\\
        &w_{1K_1} \sim \sum_{j\geq 2, \:
        j'\geq 0} {R}^{1-j}(-\log{R})^{j'} a_{jj'1K_1}(\theta), \qquad {R}\to \infty.   \end{split}
\end{equation}
We do not have non-decaying predetermined asymptotics for $k'\geq 1$, so by the same justification as in Step 0, $w_{1K_1}=0$. Laddering down through $k'$ until $k'=1$ to solve \cref{eq: w_1k'}, we have that $w_{1k'}=0$ for $k'\geq 1$.

When $k'=0$, the predetermined leading term is $a^{in}_{0010}=C_{1}\sin(\theta)$ on the upper end and $a^{ex}_{0010}=0$ on the lower end. If $K_1=0$, we start directly with this row. Therefore, $w_{10}$ has to satisfy
\begin{equation} \label{eq: w_10}
    \begin{split}
        &-\tilde \Delta w_{10}=0,\\
        &w_{10}|_{{\tilde \Gamma}}=0,\\
        &w_{10}\sim a_{0010}(\theta) {R} + \sum_{j\geq 2, \:
        j'\geq 0} {R}^{1-j}(-\log{R})^{j'} a_{jj'10}(\theta), \qquad {R}\to \infty. 
    \end{split}
\end{equation}

 From the expansion near ${R} \to \infty$,
 $$
 w_{10}\sim\sum_{j\geq 0, j'\geq 0} {R}^{1-j} (-\log{R})^{j'}a_{jj'10}(\theta)\sim {R} a_{0010}+ {R}^{-1}a_{2010}+\dots
 $$
 we determine all the coefficients $a_{j010}$ and also determine that $a_{jj'1k'}=0$ for any nonzero $j',k'$. Note $a_{1010}$ should be zero, since it is predetermined by $v_{10}=0$.

Let $\Tilde{z}= {R} \cos\theta + i {R} \sin \theta$ and $\phi({R})$ be a smooth cutoff function such that $\phi({R}) =1$ for $R>N$ and $\phi({R})=0$ for $R< N-1$. Note that even when $\phi$ is not compactly supported, its first and second derivative with respect to $(X,Y)= ({R} \cos \theta, {R} \sin \theta)$ are. By product rule,
$$\Delta(\phi f )=f \Delta(\phi) + 2 \nabla f \cdot \nabla \phi + \phi \Delta f$$
$$= f \Delta(\phi) + 2 \nabla f \cdot \nabla \phi$$
since $f=a_{0010} R$ is harmonic.
Since $\Delta(\phi)$ and $\nabla \phi$ are compactly supported, $\Delta(\phi f )$ is compactly supported.  
We can write 
$$w_{10}^{(0)}:= \phi ({R}) \cdot a_{0010}(\theta){R}.$$

In order to resolve the error coming from the cutoff function, we define $w_{10}^{(1)}$ such that $w_{10}=w_{10}^{(0)}+w_{10}^{(1)}$ and 

\begin{equation}
    \begin{split}
        &-\Tilde{\Delta} w_{10}^{(1)} =\Tilde{\Delta} w_{10}^{(0)}\\
    &w_{10}^{(1)}|_{{\tilde \Gamma}}=0\\
    \end{split}
\end{equation}

By Green's function, $w_{10}^{(1)}$ exists and is unique. Away from the annulus $N -1\leq R \leq N$, $w_{10}^{(0)}$ will be harmonic. Since we also require that $w_{10}^{(1)}$ decays as ${R} \to \infty$ along with its boundary condition, we will not have log terms in its asymptotics and instead take the form 

$$w_{10}^{(1)} \sim \begin{cases}
    \sum_{j\geq 2} C^{in}_{j}{R}^{1-j} \sin((j-1)\theta), \quad 0 <\theta <\pi \\
    \sum_{j\geq 2} C^{ex}_{j}{R}^{1-j} \sin((j-1)\theta), \quad \pi <\theta <2\pi 
\end{cases}$$
for some constant $C^{in/ex}_{j}$; only $a_{j010}$ can be non-zero. 

Notice that $w_{10}$ is even in $\tilde{x}$; let$\bar{w}_{10}:= w_{10}(-\tilde{x}, \tilde{y})$, after change of variable $({R}, \theta) \to (\tilde{x}, \tilde{y})$. Then, 
$\bar{w}_{10}$ is a solution for \cref{eq: w_10}, but since the solution is unique, we have that $w_{10}$ is even; $a_{j010}\neq 0$ only when $j$ is even. This symmetry is from the choice of the aperture.

 \subsection{Step 2: solve for $v_{2j'}$ and $w_{2k'}$}
 \subsubsection{$v_{2j'}$}
 We solve for $v_{2j'}$ satisfying the Dirichlet problem 

\begin{equation}
    \begin{aligned}
         &(-\Delta-\zeta) v_{2j'} = -q\sum_{s\geq j'}\binom{s}{j'}(\log r)^{s-j'}\alpha_{2s}
            \\ &\qquad{}-\frac{2(j'+1)}{r} \partial_{r} v_{2,j'+1} +\frac{(j'+1)(j'+2)}{r^{2}}v_{2,j'+2}\\
     &v_{2j'}|_{{\Gamma\setminus{x_0}}}=0\\
     &\int_{O_+} qv_{2j'}^{in}=-\sum_{s>j'}\binom{s}{j'}\int_{O_+}q(-\log r)^{s-j'}v^{in}_{2s} \\
     &v_{2j'} \sim \sum_{k,k'\geq 0} r^{k-2}(\log r)^{k'}a_{2j'kk'}(\theta), \qquad r\to 0
    \end{aligned}
\end{equation}

Since our predetermined asymptotics are $a_{2j'0k'}= a_{2j'1k'}=0$ for all $k'$ and $j'>0$, along with the trivial boundary condition and the normalization with respect to $q$, we have that $v_{2j'}=0$ and $\alpha_{2j'}=0$ for $j'\geq 1$.

Now, we work on $v_{20}^{in}$. 
Unlike $v_{00}$,  $v^{in}_{20}$ has a predetermined leading asymptotic $v_{20}^{in}\sim a_{2010}(\theta) r^{-1} +  O(1)$. We first transform the leading term into the new coordinates
$$
\hat a_{2010}(\hat \theta) \hat r^{-1}  + O(1) = a_{2010}(\theta)r^{-1}.
$$
As for $v_{00}^{in}$, we perform the diffeomorphism $F(z)=\hat z$ so that locally $\Gamma$ is mapped to the real line, and the equation for $v_{20}^{in}(z)=\hat v_{20}^{in}(\hat z)$ on the upper half plane is given by
 
\begin{equation}
\begin{split}
    -\hat\Delta \hat{v}_{20}^{in} &=|F'|^{-2} \zeta \hat{v}_{20}^{in},\\ \hat{v}_{20}^{in}|_{\overline{\RR}\setminus\{0\}}&=0\\
    \hat{v}_{20}^{in} &\sim \hat{a}_{2010}(\hat{\theta})\hat{r}^{-1}+ \sum_{k\geq 2, k'\geq 0} \hr^{k-2}(\log \hr)^{k'} \hat{a}_{20kk'}(\hat{\theta}), \quad \hr \to 0
\end{split}
\end{equation}
where only $\hat{a}_{2010}(\hat{\theta})$ is a predetermined coefficient term. 

Recall the two sets of coordinates are related by $F(re^{i\theta}) = \hat r e^{i\hat \theta}$, where $F$ is smooth and $F(z)\sim z$ at $x_0$, hence $(r,\theta)\sim (\hat r, \hat\theta)$ and is given by a smooth expansion with respect to $(\hat r, \hat \theta)$. 

Now we require the leading term of $v_{20}^{in}$ to be fixed as $\hat a_{2010}^{in} (\hat \theta) \hat r^{-1}$. We will first find an ansatz solution near $x_0$. 

From the expansion of $w_{10}$, we know that $a_{2010}= B \sin(\theta)$; $\Delta (a_{2010}(\theta)r^{-1}) =0$ and vanishes on the boundary $\overline{\RR}\backslash \{0\}$. Since $F(z)=z+O(z^2)$, in the $\hat{z}$ coordinate, $\hat{a}_{2010}\hat{r}^{-1}= B \sin (\hat{\theta})\hat{r}^{-1}$ differs from $a_{2010}(\theta)r^{-1}$ by $O(1)$. 

The leading term is exactly harmonic in either coordinate:
\[
 \Delta\bigl(a_{2010}(\theta)r^{-1}\bigr)=0,
 \qquad
 \hat\Delta\bigl(\hat a_{2010}(\hat\theta)\hat r^{-1}\bigr)=0.
\]
The two harmonic $r^{-1}$ leading terms differ by a smooth bounded function after the conformal change of variables.

Therefore, writing $v_{20}^{model}=\hat a_{2010}^{in} (\hat \theta) \hat r^{-1} + v'$, we need to solve for $v'$ satisfying 

\begin{equation}\label{eq:bv_v20}
\begin{split}
    &-\hat r^2\hat\Delta v' = \hat r^2  |F'|^{-2} \zeta (\hat a_{2010}^{in} (\hat \theta) \hat r^{-1} + v') +\hat r^2 \hat\Delta(\hat a_{2010}^{in} (\hat \theta) \hat r^{-1}). 
\end{split}
\end{equation}

The last term in~\eqref{eq:bv_v20} is zero. The remaining prescribed term is $O(\hat r)$ in resolved polar coordinates. The indicial operator is
\[
 -\hat r^2\hat\Delta
 =-\bigl((\hat r\partial_{\hat r})^2+\partial_{\hat\theta}^2\bigr).
\]
On a sufficiently small half-disk the Dirichlet problem for the remainder is invertible; its unweighted source is locally in $H^{-1}$. Expanding in angular sine modes gives a bounded polyhomogeneous $v'$ and the recurrence below. One can take the model to solve the local equation exactly, so that its cutoff error is supported away from the origin. Thus
the polyhomogeneous expansion for $v_{20}^{model}$ given by
$$
v_{20}^{model} \sim \hat a_{2010}(\hat\theta) {\hat r}^{-1}  + \sum_{k\geq 2, k'\geq 0} \hat a_{20kk'}\hat r^{k-2} (\log \hat r)^{k'}
$$
where the expansion coefficients satisfy
$$
\hat a''_{20kk'} + (k-2)^2\hat{a}_{20kk'}+2(k-2)(k'+1)\hat{a}_{20k(k'+1)}+(k'+1)(k'+2)\hat{a}_{20k(k'+2)} = -\zeta \sum_{i}c_{i}\hat{a}_{20(k-2-i)k'}$$
$$\hat a_{20kk'}|_{\hat \theta=0,\pi}=0. 
$$
Here $c_i$ are the coefficients in the local expansion of $|F'|^{-2}\sim \sum_{i\geq 0} c_i \hat r^i$ which reflect the curvature of $\Gamma$ near $x_0$. Working out the first few terms here, we see that the first possible logarithmic term is $\hat r\log\hat r$, precisely because the term $\hat r^2\hat a_{2010}^{in} (\hat \theta) \hat r^{-1}$ on the right hand side of~\eqref{eq:bv_v20} is an indicial kernel for $\hat r^2\hat\Delta$. Solving out explicitly, we get
$$
\hat a_{2031}=\frac{-\zeta}{2} \hat a_{2010}, 
$$
Iteratively, logarithmic terms may propagate to higher powers. For a general smooth conformal factor they appear in all later powers, and individual coefficients can vanish. The beginning of the expansion is
$$
v_{20}^{model}\sim \hat a_{2010}(\hat\theta)\hat r^{-1}+\hat a_{2031}\hat r\log\hat r+\hat a_{2030}\hat r+\hat a_{2041}\hat r^2\log\hat r+\hat a_{2040}\hat r^2+\hat a_{2051}\hat r^3\log\hat r+\hat a_{2050}\hat r^3+\dots
$$

Transforming back to $r, \theta$ coordinates, and noting the expansion of $\hat r, \hat \theta$ will introduce new terms in the expansion, we get 
\begin{equation}\label{v20model}
v_{20}^{model}\sim a_{2010} r^{-1}+ a_{2020} + a_{2031} r\log r + a_{2030} r + a_{2041}r^2\log r + a_{2040}r^2 + a_{2051}r^3\log r + a_{2050}r^3 + \dots.
\end{equation}

The ansatz above gives the local solution for $v_{20}^{in}$, now we will use the local model to get the actual solution on $O_+$.
Let $\chi$ be a 1D smooth cutoff function on $[0,\infty)$ such that it is 1 between 0 and $\delta$, and 0 between $2\delta$ and $\infty$. Here $\delta$ is a fixed small number such that $\delta<<diam(O_+)$. 

Define $v_{20}^{(0)}$ by
$$
v^{(0)}_{20}:=\chi(r)v_{20}^{model}.
$$

We will need to resolve the error coming from the cutoff. We need to solve for $v_{20}^{(1)}$ such that $v^{in}_{20}=v_{20}^{(0)}+ v_{20}^{(1)}$, and satisfy

\begin{equation}
    \begin{split}
         (-\Delta -\zeta) v_{20}^{(1)}+ q\alpha_{20} = (\Delta+\zeta)v_{20}^{(0)}\\
    \int_{O_+} qv_{20}^{(1)}= - \int_{O_+} q v_{20}^{(0)} 
    \end{split}
\end{equation}

By elliptic regularity coupled with the Dirichlet boundary condition, we find that $v_{20}^{(1)}$ is smooth and $v_{20}^{(1)}=O(r)$.

Therefore, the asymptotic expansion for $v_{20}^{in}$ has exactly the same form as $v_{20}^{model}$ in~\eqref{v20model} as $r\to 0$.

Using integration against $u_{0}$ we get an expression for $\alpha_{20}$. 
$$
\alpha_{20}= \langle (\Delta+\zeta)v_{20}^{(0)}, u_0 \rangle-(\lambda_0-\zeta) \langle v^{(1)}_{20}, u_{0} \rangle
$$
The term $(\Delta+\zeta)v_{20}^{(0)}$ is supported in $\delta\leq r\leq2\delta$. The complete expression for $\alpha_{20}$ is independent of the cutoff.

For the exterior problem $v^{ex}_{20}$, we first construct a local model near $x_0$ using the computed predetermined asymptotics for $a_{2010}^{ex}$ cutoff with $\chi$.
We then use the invertibility of the outgoing exterior resolvent to solve away the error; the invertibility is due to the fact that $\zeta$ is not an exterior resonance. Since the structure of the singular coefficients is exactly the same as the interior case,
we will have that $v^{ex}_{20}$ has an expansion of the same form as $v^{in}_{20}$. 

\subsubsection{$w_{2k'}$}
On the front face, we need to solve $w_{2k'}$ such that 

\begin{equation}
    \begin{split}
        &-\tilde\Delta w_{2k'}=\zeta w_{0k'} +\frac{2(k'+1)}{{R}}\, \partial_{{R}} w_{2,k'+1} + \frac{(k'+1)(k'+2)}{{R}^{2}}\,w_{2,k'+2}, \\
        &w_{2k'}\big|_{\theta_\pm} = -{\sigma}_{\pm}\,d^\pm_1\,{R}\,\partial_\theta w_{1k'}, \quad {R}>1.
    \end{split}
\end{equation}

Solving this top-down and based on the predetermined asymptotics (we have $a_{202k'}(\theta)=a_{102k'}(\theta)= a_{002k'}(\theta)=0$ for $k'>0$), $w_{2k'}=0$ for $k'>0$. For $k'=0$, $w_{20}$ is still harmonic on the slit plane (no right hand side) and there is still no log. Recalling the fact that $a_{1020}(\theta)=0$ from the previous step, $w_{20}$ has to satisfy the equation

\begin{equation}
    \begin{split}
        &-\tilde\Delta w_{20}= 0  \\
&w_{20}({R},\theta_\pm) = -{\sigma}_\pm d^\pm_1{R}\partial_\theta w_{10}\\
& w_{20} \sim a_{0020}(\theta) {R}^2 + a_{2020}(\theta) + \sum_{j\geq 3, j'\geq 0} {R}^{2-j} (-\log {R})^{j'}a_{jj'20}(\theta), \quad {R} \to \infty
    \end{split}
\end{equation}
where $a_{0020}(\theta)$ and $a_{2020}(\theta)$ are predetermined but the other coefficients for the decaying polyhomogeneous asymptotic terms are to be determined, similar to previous steps. 

Here, we potentially have 4 different directions of boundary condition coming from top and bottom sides of each component of ${\tilde \Gamma}$. For this reason, we will use the conformal map $\xi$ to transform our space; refer to \cref{fig:xitransform} to see how our boundary condition changes with respect to this map. 

 We need to match the asymptotics expansion as ${R} \to \infty$, 
 $$
 w_{20}=\sum_{j\geq 0, j'\leq J_j} {R}^{2-j} (-\log{R})^{j'}a_{jj'20}(\theta)\sim{R}^{2} a_{0020} +  {R} a_{1020}+ {R}^{0} a_{2020} + {R}^{-1}a_{3020}+\dots
 $$

The potentially nonzero prescribed coefficients from the previous steps are $a_{0020}^{in}$ and $a_{2020}$, the rest of decaying terms are to be determined by our solution. The interior and exterior values of $a_{2020}$ need not agree; let the model solution be
$$w_{20}^{(0)} := \begin{cases} \phi({R})\cdot \left (a_{0020}^{in}(\theta) {R}^2 + a_{2020}^{in}(\theta)\right ), \quad \theta \in (0, \pi)\\
\phi({R})\cdot (a^{ex}_{2020}(\theta)), \quad \theta \in (\pi, 2\pi)
\end{cases}.$$

We want to find $w_{20}^{(1)}$ and $w_{20}^{(2)}$ such that 
$w_{20}= w_{20}^{(0)}+ w_{20}^{(1)}+w_{20}^{(2)}$, and they satisfy
\begin{equation}
    \begin{split}
        -\tilde\Delta w_{20}^{(1)} &= \tilde\Delta w_{20}^{(0)}\\
        w_{20}^{(1)}|_{\tilde \Gamma}&=0\\
        w_{20}^{(1)}&\sim \sum_{j\geq 3, j'<j} {R}^{2-j} (-\log {R})^{j'}b_{jj'20}(\theta), \quad {R} \to \infty
    \end{split}
\end{equation}
and 
\begin{equation}
    \begin{split}
        \tilde\Delta w_{20}^{(2)}&= 0\\
        w_{20}^{(2)}({R}, \theta_{\pm}) &= - {\sigma}_{\pm}d_{1}^{\pm}{R}\partial_\theta w_{10}- w_{20}^{(0)}\\
        w_{20}^{(2)}&\sim \sum_{j\geq 3, j'<j} {R}^{2-j} (-\log {R})^{j'}c_{jj'20}(\theta), \quad {R} \to \infty.
    \end{split}
\end{equation}
where $b_{jj'20}$ and $c_{jj'20}$ are not predetermined and $a_{jj'20}:= b_{jj'20}+ c_{jj'20}$. As in Step 1, $w_{20}^{(1)}$ can be solved by Green's function and would contribute ${R}^{-\ell} \sin (\ell \theta)$ terms to the asymptotics; only the coefficients $a_{j020}(\theta)$ can be non-zero and 

$$w_{20}^{(1)}\sim \sum_{\ell\geq 1}b_\ell {R}^{-\ell} \sin (\ell \theta), \quad {R} \to \infty.$$

$w_{20}^{(2)}$ is obtained from the conformal map $\xi$ and the Poisson integral after the prescribed tip terms have been lifted. Its boundary coefficients at the two ends of each semicircle have the parity required by the corresponding cosine mode, since $a_{j010}=0$ for odd $j$. Thus its expansion is log-free, with cosine and sine terms of order $R^{2-j}$.

For such $w_{20}^{(2)}$ to exist with the correct decay condition at $\infty$, we need to make sure that the boundary data of $w_{20}^{(2)}({R}, \theta)$ decay as ${R} \to \infty$.

As ${R} \to \infty$,
\begin{align*}
&\Big(-{\sigma}_\pm d_1^{\pm}\,{R}\,\partial_\theta w_{10}-w^{(0)}_{20}\Big)\Big|_{\theta_\pm}
=-{\sigma}_\pm d_1^{\pm}\,{R}\,\partial_\theta\Big(\sum_{\substack{j\geq 0\\ j\ \text{even}}}{R}^{\,1-j}\,a_{j010}(\theta)\Big)\Big|_{\theta_\pm}-w^{(0)}_{20}\big|_{\theta_\pm}\\[2mm]
&=\begin{cases}
-{R}^{2}\big({\sigma}_\pm d_1^{\pm}\,a'^{\,in}_{0010}+a^{in}_{0020}\big)
-\big({\sigma}_\pm d_1^{\pm}\,a'^{\,in}_{2010}+a^{in}_{2020}\big)
-{\sigma}_\pm d_1^{\pm}\displaystyle\sum_{\substack{j\geq 4\\ j\ \text{even}}}{R}^{\,2-j}\,a'^{\,in}_{j010},
& \theta_\pm=0^{+},\ \pi^{-},\\[6mm]
-\big({\sigma}_\pm d_1^{\pm}\,a'^{\,ex}_{2010}+a^{ex}_{2020}\big)
-{\sigma}_\pm d_1^{\pm}\displaystyle\sum_{\substack{j\geq 4\\ j\ \text{even}}}{R}^{\,2-j}\,a'^{\,ex}_{j010},
& \theta_\pm=2\pi^{-},\ \pi^{+},
\end{cases}
\end{align*}
Therefore, by \cref{eq: boundary_compatibility}, the $R^2$ and $R^0$ boundary coefficients vanish, and the remaining data are $O(R^{-2})$ at infinity. Together with the prescribed tip terms this gives $w_{20}^{(2)}$ by the inverse described above.

For this centered horizontal aperture one can also check the complete second inner coefficient directly:
\[
\begin{aligned}
 w_{20}={}&-\frac{C_1f''(0)}4
   \Re\left(\Tilde z^2+\frac{\Tilde z^3}{\sqrt{\Tilde z^2-1}}\right)\\
 &+\frac{\partial_x\partial_yv_{00}(0)}4
   \Im\left(\Tilde z^2+\Tilde z\sqrt{\Tilde z^2-1}\right).
\end{aligned}
\]
The square root has positive imaginary part on the aperture and behaves as $\pm\Tilde z$ at the two ends. Its Laurent series has no $R^{-1}$ term, so $a_{3020}=0$. The first term also illustrates why a raw $w_{20}$ can have an inverse-square-root singularity at a limiting tip.

\subsection{Step 3: solve for  $v_{3j'}$ and $w_{3k'}$}  

\subsubsection{$v_{3j'}$.}
Solve for $v_{3j'}$ first such that 
\begin{equation}
    \begin{split}
        (-\Delta-\zeta) v_{3j'} &= -q\sum_{s\geq j'}\binom{s}{j'}(\log r)^{s-j'}\alpha_{3s}
        \\ &\quad{}-\frac{2(j'+1)}{r} \partial_{r} v_{3,j'+1} +\frac{(j'+1)(j'+2)}{r^{2}}v_{3,j'+2}\\
     v_{3j'}|_{{\Gamma\setminus{x_0}}} &=0\\
     \int_{O_+} q v_{3j'}^{in} &=-\sum_{s>j'}\binom{s}{j'}\int_{O_+}q(-\log r)^{s-j'}v^{in}_{3s}
    \end{split}
\end{equation}

For $j'\geq1$, there are no nonzero prescribed singular coefficients, so the descending Grushin argument gives $v_{3j'}=\alpha_{3j'}=0$. The calculation below records the generic construction for a leading $r^{-1}$ term. In the centered horizontal case just considered, $a_{3020}=0$; consequently its model and correction are zero and $v_{30}=\alpha_{30}=0$.

For $j'=0$, solve for $v_{30}^{in}$ first, 
$$
 (-\Delta-\zeta)v^{in}_{30}=-q\alpha_{30}, \:v^{in}_{30}|_{{\Gamma\setminus{x_0}}}=0,\:
 \int_{O_+} q v_{30}^{in}=0.$$
 
Transforming the leading term of the asymptotics into the new coordinates, 
$$\hat{a}_{3020}(\hat{\theta})\hat{r}^{-1}  + O(1)= a_{3020}(\theta)r^{-1}.$$

Notice that $\Delta(a_{3020}(\theta)r^{-1}) = r^{-3}(a''_{3020}+a_{3020})$. By the harmonicity of $w_{20}$ and the boundary condition of $w_{20}$, $a_{3020}$ has to satisfy $a_{3020}(\theta)=0$ for $\theta =0, \pi$ and $a''_{3020}+a_{3020}=0$; this means that $a_{3020}r^{-1}= B_3 \sin  \theta r^{-1}$ for some constant $B_3$. ($B_3$ could potentially be 0.)

Using the conformal mapping we defined above, we can translate this problem into our upper half space,
\begin{equation}\label{eq: v_30}
    \begin{split}
        (-\hat{\Delta}-|F'(z)|^{-2}\zeta) \widehat{v}_{30}^{in}&=0\\
        \widehat{v}_{30}^{in} |_{\bar{\RR}\backslash\{0\}}&=0\\
        \widehat{v}_{30}^{in} &\sim \hat{a}_{3020}(\hat{\theta})\hat{r}^{-1} +  \sum_{k\geq 3, k'\geq 0} \hat{r}^{k-3}(\log \hat{r})^{k'} \hat{a}_{30kk'}\text{ as } \hat{r} \to 0 
    \end{split}
\end{equation}
 where $\hat{a}_{30kk'}$ for $k\geq 3 $ is to be determined. 
Similar to Step 2, we find an ansatz that satisfies \cref{eq: v_30}, $v_{30}^{model}:=  \hat{a}_{3020}(\hat{\theta})\hat{r}^{-1}  + v'$ such that $v'$ is defined by 
\begin{equation}\label{eq:bv30}
    ( -\hat r^2\hat\Delta - \hat r^2  |F'|^{-2} \zeta)v' =\hat{r}^2 |F'|^{-2}\zeta(\hat{a}_{3020}(\hat{\theta})\hat{r}^{-1} ) +\hat r^2 \hat\Delta(\hat{a}_{3020}(\hat{\theta})\hat{r}^{-1} ).
\end{equation}

As in Step 2, the leading transformed $\hat r^{-1}$ term is exactly harmonic:
\begin{equation}
 \hat\Delta\bigl(\hat a_{3020}(\hat\theta)\hat r^{-1}\bigr)=0.
\end{equation}
The prescribed right-hand side of~\eqref{eq:bv30} is $O(\hat r)$ in the resolved polar variables. The term $\hat r^2|F'|^{-2}\zeta$ is lower order for the indicial calculation, and the same local Dirichlet construction gives a bounded polyhomogeneous remainder.

$$v_{30}^{model}\sim \hat{a}_{3020}(\hat{\theta})\hat{r}^{-1} + \sum_{k \geq 3, k'\geq 0}\hat{a}_{30kk'}(\hat{\theta})\hat{r}^{k-3}(\log \hat{r})^{k'}$$

The leading $\hat r^{-1}$ term lies in the indicial kernel. Its potential term is resonant at the right hand side, giving $\hat a_{3041}=-(\zeta/2)\hat a_{3020}$. Further logarithmic coefficients are determined recursively and may vanish. Here $a_{3020}=0$, so the entire third outer row vanishes.

Bringing $v_{30}^{model}$ back to the original coordinates $(r, \theta)$, we obtain
$$v_{30}^{model} \sim a_{3020}(\theta)r^{-1} + \sum_{k\geq 3, k'\geq 0} a_{30kk'}(\theta)r^{k-3}(\log r)^{k'}$$
as desired.

Let $v_{30}^{(0)}:= \chi (r) \cdot v_{30}^{model}$ and define $v_{30}^{(1)}$ such that $v^{in}_{30}=v_{30}^{(1)}+v_{30}^{(0)}$. We need to solve $v_{30}^{(1)}$ such that it satisfies
$$(-\Delta -\zeta)v_{30}^{(1)}=-q\alpha_{30}+(\Delta +\zeta) v_{30}^{(0)}$$
$$\int_{O_+} qv_{30}^{(1)}= - \int_{O_+} qv_{30}^{(0)}$$

By the isomorphism of $P(\zeta)$, the existence of $(v_{30}^{(1)}, \alpha_{30})$  is guaranteed. Integrating our equation for $v_{30}$ against $u_0$, we see that $\alpha_{30}$ decomposes with respect to $v_{30}^{(1)}$ and $v_{30}^{(0)}$, just as $\alpha_{20}$ does with respect to $v_{20}^{(1)}$ and $v_{20}^{(0)}$; 

\[
 \alpha_{30}(\zeta)
 =\langle(\Delta+\zeta)v_{30}^{(0)},u_0\rangle
   +(\zeta-\lambda_0)\langle v_{30}^{(1)},u_0\rangle.
\]

From the equation for $v_{30}$, we obtain the relation
\begin{equation}
    (a_{30kk'}(\theta))''+(k-3)^2a_{30kk'}(\theta)=-2(k-3)(k'+1)a_{30k,k'+1}(\theta)
    -(k'+1)(k'+2)a_{30k,k'+2}(\theta) - \zeta a_{30,k-2,k'}(\theta)
\end{equation}

As in Step 2, $v_{30}^{ex}$ will have an expansion of the same form as $v_{30}^{in}$. 

\subsubsection{$w_{3k'}$.}
Solve for $w_{3k'}$ such that
\begin{equation}
    \begin{split}
        -\tilde\Delta w_{3k'}&=\zeta w_{1, k'} +\frac{2(k'+1)}{{R}} \partial_{{R}} w_{3, k'+1} + \frac{(k'+1)(k'+2)}{{R}^{2}}w_{3, k'+2}\\
        w_{3k'}\big|_{\theta_\pm} &= -{\sigma}_\pm\,d^\pm_1\,{R}\,\partial_\theta w_{2k'}
   -{R}^{2}\Big({\sigma}_\pm\,d^\pm_2\,\partial_\theta+\tfrac{(d^\pm_1)^2}{2}\,\partial_\theta^{2}\Big)w_{1k'}\\
        w_{3k'} &\sim \sum_{j\geq 0, j'\geq 0} ({R})^{3-j}(-\log {R})^{j'}a_{jj'3k'}, \quad {R} \to \infty
    \end{split}
\end{equation}

$w_{3k'}=0$ for $k'\geq 2$ since there are no non-zero predetermined growing terms of the asymptotics. 

For $k'=1$, the prescribed leading term is ${R}a_{2031}^{in/ex}$ from $v_{20}^{in/ex}$, giving a possibly nontrivial solution for $w_{31}$. $w_{31}$ has to satisfy
\begin{equation}
    \begin{split}
        -\Tilde{\Delta}w_{31}&=0\\
        w_{31}|_{\tilde \Gamma}&=0\\
        w_{31} & \sim a_{2031}(\theta){R} + \sum_{j\geq 4, j'\geq 0} {R}^{3-j}(-\log {R})^{j'}a_{jj'31}(\theta), \quad {R} \to \infty
    \end{split}
\end{equation}

Define $w_{31}^{(0)}$ as 
$$w_{31}^{(0)}:= \phi({R})\cdot  a_{2031}(\theta) {R}$$

Let $w_{31}^{(1)}$ be such that $w_{31}= w_{31}^{(0)}+ w_{31}^{(1)}$. Then, by Green's function, we can solve a unique $w_{31}^{(1)}$ since it satisfies the equation

\begin{equation}
    \begin{split}
        - \tilde\Delta w_{31}^{(1)}= \tilde \Delta w_{31}^{(0)}\\
        w_{31}^{(1)}|_{\tilde \Gamma}= 0.
    \end{split}
\end{equation}

Furthermore, we know from previous steps that the only non-zero asymptotics of $w_{31}$ are $a_{j031}(\theta)$ since $w_{31}^{(1)}$ is harmonic away from the compact annulus of $N-1 \leq {R} \leq N$.

Now, we will solve for $w_{30}$ such that it satisfies

\begin{equation}\label{eq: w_30}
    \begin{split}
        -\tilde\Delta w_{30}&=\zeta w_{10} +\frac{2}{{R}} \partial_{{R}} w_{31} \\
         w_{30}\big|_{\theta_\pm} &= -{\sigma}_\pm\,d^\pm_1\,{R}\,\partial_\theta w_{20}
   -{R}^{2}\Big({\sigma}_\pm\,d^\pm_2\,\partial_\theta+\tfrac{(d^\pm_1)^2}{2}\,\partial_\theta^{2}\Big)w_{10}\\
        w_{30} &\sim \sum_{j\geq 0, j'\geq 0} ({R})^{3-j}(-\log {R})^{j'}a_{jj'30}, \quad {R} \to \infty
    \end{split}
\end{equation}

Let $$w_{30}^{(0)}:= \phi ({R}) \cdot \left (a_{3030}(\theta) + a_{2030}(\theta) {R} + a_{0030}(\theta) {R}^3 \right ).$$

As ${R} \to \infty$,
\begin{multline*}
-\tilde\Delta\Big(a_{0030}(\theta)\,{R}^{3}+a_{2030}(\theta)\,{R}+a_{3030}(\theta)\Big)
-\zeta\sum_{j,j'\geq 0}{R}^{\,1-j}(-\log{R})^{j'}a_{jj'10}(\theta)\\
-\frac{2}{{R}}\,\partial_{{R}}\Big(\sum_{j,j'\geq 0}{R}^{\,3-j}(-\log{R})^{j'}a_{jj'31}(\theta)\Big)\\
=-\Big[\big(a''_{0030}+9a_{0030}+\zeta a_{0010}\big){R}
+\big(a''_{2030}+a_{2030}+\zeta a_{2010}+2a_{2031}\big){R}^{-1}\\
+\big(a''_{3030}\big){R}^{-2}+O\big({R}^{-3}\big)\Big]
\end{multline*}

By the recursive relation between the asymptotic coefficients of $v_{j0}$, we have that 
$$-\tilde{\Delta}w_{30}^{(0)} - \left (\zeta w_{10} +\frac{2}{{R}} \partial_{{R}} w_{31} \right )=O({R}^{-3})$$

We solve for $w_{30}^{(1)}$ and $w_{30}^{(2)}$ such that $w_{30}= w_{30}^{(0)} + w_{30}^{(1)}+ w_{30}^{(2)}$ and 
\begin{equation}
    \begin{split}
        -\tilde\Delta w_{30}^{(1)} &= \tilde\Delta w_{30}^{(0)}+\zeta w_{10} +\frac{2}{{R}} \partial_{{R}} w_{31}\\
        w_{30}^{(1)}|_{\tilde \Gamma}&=0\\
        w_{30}^{(1)}&\sim \sum_{j\geq 4, j'<j} {R}^{3-j} (-\log {R})^{j'}b_{jj'30}(\theta), \quad {R} \to \infty
    \end{split}
\end{equation}
and 
\begin{equation}
    \begin{split}
        \tilde\Delta w_{30}^{(2)}&= 0\\
        w_{30}^{(2)}({R},\theta_\pm) &=-{\sigma}_\pm\,d^\pm_1\,{R}\,\partial_\theta w_{20}
   -{R}^{2}\Big({\sigma}_\pm\,d^\pm_2\,\partial_\theta+\tfrac{(d^\pm_1)^2}{2}\,\partial_\theta^{2}\Big)w_{10}
        - w_{30}^{(0)}\\
        w_{30}^{(2)}&\sim \sum_{j\geq 4, j'<j} {R}^{3-j} (-\log {R})^{j'}c_{jj'30}(\theta), \quad {R} \to \infty.
    \end{split}
\end{equation}
where $b_{jj'30}$ and $c_{jj'30}$ are determined by these solves and $a_{jj'30}=b_{jj'30}+c_{jj'30}$. The boundary coefficients on these screens have the compatible harmonic parity inherited from $w_{20}$ and $w_{10}$, so the harmonic boundary correction is log-free at infinity. The $R^{-1}$ source is canceled by $w_{30}^{(0)}$. At the next order, $a_{4010}=C_4\sin3\theta$ and $a_{4031}=D\sin\theta$ give the source $(\zeta a_{4010}-2a_{4031})R^{-3}$. Since
\[
 -\tilde\Delta\bigl(R^{-1}\log R\sin\theta\bigr)
 =2R^{-3}\sin\theta,
\]
its resonant part produces $-R^{-1}\log R\,a_{4130}$, with $a_{4130}=a_{4031}$. This sign agrees with the $(-\log R)^{j'}$ matching convention.

We still need to check if $w_{30}^{(2)}$ exists by checking that the boundary condition decays as ${R} \to \infty$, from all the 4 directions close to the boundary. As ${R} \to \infty$,
\begin{equation}
w_{30}^{(2)}\big|_{\tilde \Gamma} \sim
\begin{cases}
\displaystyle\sum_{j=0}^{3}{R}^{\,3-j}
\Big[-d^{+}_1\,a'^{\,in}_{j020} - \tfrac{(d^{+}_1)^2}{2}\,a''^{\,in}_{j010} - d^{+}_2\,a'^{\,in}_{j010}
- a^{in}_{j030}\Big](0) \\[4mm]
\displaystyle\qquad + \sum_{\substack{j\geq4\ \text{or}\ j'\geq1}}{R}^{\,3-j}(-\log{R})^{j'}
\Big[-d^{+}_1\,a'^{\,in}_{jj'20} - \tfrac{(d^{+}_1)^2}{2}\,a''^{\,in}_{jj'10} - d^{+}_2\,a'^{\,in}_{jj'10}\Big](0),
& \theta = 0^{+},\\[8mm]
\displaystyle\sum_{j=0}^{3}{R}^{\,3-j}
\Big[\,d^{-}_1\,a'^{\,in}_{j020} - \tfrac{(d^{-}_1)^2}{2}\,a''^{\,in}_{j010} + d^{-}_2\,a'^{\,in}_{j010}
- a^{in}_{j030}\Big](\pi) \\[4mm]
\displaystyle\qquad + \sum_{\substack{j\geq4\ \text{or}\ j'\geq1}}{R}^{\,3-j}(-\log{R})^{j'}
\Big[\,d^{-}_1\,a'^{\,in}_{jj'20} - \tfrac{(d^{-}_1)^2}{2}\,a''^{\,in}_{jj'10} + d^{-}_2\,a'^{\,in}_{jj'10}\Big](\pi),
& \theta = \pi^{-},\\[8mm]
\displaystyle\sum_{j=0}^{3}{R}^{\,3-j}
\Big[-d^{+}_1\,a'^{\,ex}_{j020} - \tfrac{(d^{+}_1)^2}{2}\,a''^{\,ex}_{j010} - d^{+}_2\,a'^{\,ex}_{j010}
- a^{ex}_{j030}\Big](2\pi) \\[4mm]
\displaystyle\qquad + \sum_{\substack{j\geq4\ \text{or}\ j'\geq1}}{R}^{\,3-j}(-\log{R})^{j'}
\Big[-d^{+}_1\,a'^{\,ex}_{jj'20} - \tfrac{(d^{+}_1)^2}{2}\,a''^{\,ex}_{jj'10} - d^{+}_2\,a'^{\,ex}_{jj'10}\Big](2\pi),
& \theta = 2\pi^{-},\\[8mm]
\displaystyle\sum_{j=0}^{3}{R}^{\,3-j}
\Big[\,d^{-}_1\,a'^{\,ex}_{j020} - \tfrac{(d^{-}_1)^2}{2}\,a''^{\,ex}_{j010} + d^{-}_2\,a'^{\,ex}_{j010}
- a^{ex}_{j030}\Big](\pi) \\[4mm]
\displaystyle\qquad + \sum_{\substack{j\geq4\ \text{or}\ j'\geq1}}{R}^{\,3-j}(-\log{R})^{j'}
\Big[\,d^{-}_1\,a'^{\,ex}_{jj'20} - \tfrac{(d^{-}_1)^2}{2}\,a''^{\,ex}_{jj'10} + d^{-}_2\,a'^{\,ex}_{jj'10}\Big](\pi),
& \theta = \pi^{+},
\end{cases}
\end{equation}
which by \cref{sec: sol_ff}, $w_{30}^{(2)}|_{\tilde \Gamma}\sim O({R}^{-1})$ as ${R}\to \infty$.

\subsection{Step 4: solve for $v_{4j'}$ and $w_{4k'}$}  

\subsubsection{$v_{4j'}$}
We need to solve for $v_{4j'}$ satisfying 
\begin{equation}
\begin{split}
(-\Delta-\zeta)\, v_{4j'} &= -q\sum_{s\geq j'}\binom{s}{j'}(\log r)^{s-j'}\alpha_{4s}
  \\ &\quad{}- \frac{2(j'+1)}{r}\,\partial_{r} v_{4,j'+1}
  + \frac{(j'+1)(j'+2)}{r^{2}}\,v_{4,j'+2},\\
v_{4j'}\big|_{\Gamma\setminus{x_0}} &= 0,\\
\int_{O_+} v_{4j'}^{in}\,q &=-\sum_{s>j'}\binom{s}{j'}\int_{O_+}q(-\log r)^{s-j'}v^{in}_{4s}.
\end{split}
\end{equation}

The coefficient $a_{4130}$ coming from $w_{30}$ may be nonzero, so $v_{41}$ is the first potentially nonzero outer logarithmic row. Using $F(z)=\hat z$ as before, its local equation near $x_0$ is

\begin{equation}
\begin{split}
     -\hat\Delta v_{41}^{in} =|F'|^{-2} \zeta v_{41}^{in}\\
     v_{41}^{in}|_{\overline{\RR}\setminus\{0\}}=0
\end{split}
\end{equation}

Transforming the predetermined asymptotics into the new coordinate, 
$$\hat{a}_{4130}(\hat{\theta})\hat{r}^{-1} +O(1) = a_{4130}(\theta)r^{-1}.$$

By the harmonic identity for the leading $\hat r^{-1}$ term from Step 3,
\[
 \hat\Delta\bigl(\hat a_{4130}(\hat\theta)\hat r^{-1}\bigr)=0.
\]
Write our ansatz that satisfies our equation to be $v_{41}^{model}= \hat{a}_{4130}(\hat{\theta})\hat{r}^{-1} +v'_{41} $ such that $v'_{41}$ satisfies
\begin{equation}\label{eq:bv41}
     -\hat r^2\hat\Delta v'_{41} = \hat r^2  |F'|^{-2} \zeta (\hat a_{4130} (\hat \theta) \hat r^{-1} + v'_{41}) +\hat r^2 \hat\Delta(\hat a_{4130} (\hat \theta) \hat r^{-1}).
\end{equation}
As in Step 2, the local Dirichlet construction and the indicial recurrence give a bounded polyhomogeneous remainder $v'_{41}$. 

The indicial Laplacian annihilates the leading $\hat r^{-1}$ term. The Helmholtz potential then gives $\hat a_{4151}=-(\zeta/2)\hat a_{4130}$ at the resonant power $\hat r\log\hat r$. Subsequent logarithmic coefficients are determined recursively and need not all be nonzero.

Take $v_{41}^{model}$ after change of variable from $(\hr, \hat{\theta})$ to $(r, \theta)$, define $v_{41}^{(0)}:= \chi(r) \cdot v_{41}^{model}$ and $v_{41}^{(1)}$ such that $v_{41}^{in}= v_{41}^{(0)}+ v_{41}^{(1)}$.
The correction $v_{41}^{(1)}$ solves
\[
 (-\Delta-\zeta)v_{41}^{(1)}+q\alpha_{41}
    =(\Delta+\zeta)v_{41}^{(0)},\qquad
 \int_{O_+}qv_{41}^{(1)}=-\int_{O_+}qv_{41}^{(0)}.
\]
Pairing with $u_0$ gives
\[
 \alpha_{41}
 =\langle(\Delta+\zeta)v_{41}^{(0)},u_0\rangle
   +(\zeta-\lambda_0)\langle v_{41}^{(1)},u_0\rangle.
\]

The exterior coefficient $v_{41}^{ex}$ is obtained in the same way and is nonzero whenever its prescribed $r^{-1}$ coefficient $a_{4130}^{ex}$ is nonzero.

Next, near $x_0$, where $q=0$, the raw coefficient $v_{40}$ satisfies 
\begin{equation}\label{eq: 2}
    (-\hat{\Delta}-\zeta |G'(\hat{z})|^2)\hat{v}_{40}^{in}= - \frac{2}{\hat{r}}\left ( \Re \left (\frac{\hat{z}G'(\hat{z})}{G(\hat{z})}\right )\partial_{\hat{r}}-\frac{1}{\hat{r}}\Im  \left (\frac{\hat{z}G'(\hat{z})}{G(\hat{z})}\right )\partial_{\hat{\theta}}\right)\hat{v}_{41}.
\end{equation}

Since we have Taylor's expansion $G(\hat z)=\hat{z}+ \mu_1 \hat{z}^2+ \mu_2 \hat{z}^3+\dots $, we can write \cref{eq: 2} in the form of 
\begin{equation} \label{eq: 3}
\hr^2(-\hat{\Delta}-\zeta |G'(\hat{z})|^2)\hat{v}_{40}^{in}= -2\hr\partial_{\hr} \hat{v}_{41}  + O(\hr^2)\partial_{\hr}\hat{v}_{41} + O(\hr)\partial_{\hat{\theta}}\hat{v}_{41}.
\end{equation}

Let $v^{model}_{40}:= \hat{r}^{-3}\hat{a}^{in}_{4010}(\hat{\theta})+ \hat{r}^{-2}\hat{a}^{in}_{4020}(\hat{\theta}) + \hat{r}^{-1}\hat{a}^{in}_{4030}(\hat{\theta})+ \hat{r}^{-1}\log \hat{r} \hat{a}_{4031}+    v'_{40}$

The remaining terms on the right hand side of \cref{eq: 3} are bounded and polyhomogeneous in the resolved polar variables:

\begin{equation} \label{eq: rhs_1}
     - \frac{2}{\hat{r}}\left ( \Re \left (\frac{\hat{z}G'(\hat{z})}{G(\hat{z})}\right )\partial_{\hat{r}}-\frac{1}{\hat{r}}\Im  \left (\frac{\hat{z}G'(\hat{z})}{G(\hat{z})}\right )\partial_{\hat{\theta}}\right)\hat{v}_{41} = O(1).
\end{equation}
Furthermore, applying $\hr\partial_{\hr}$ to the remaining expansion of $\hat v_{41}$ preserves its bounded polyhomogeneous form,

\begin{equation} \label{eq: rhs_2}
    2\hr\, \partial_{\hr}\left( \sum\limits_{k\geq 4,\, k'\geq 0} \ha_{41kk'}\hr^{k-4} (\log \hr)^{k'} \right) = O(1).
\end{equation}

\begin{equation}
\begin{split}
(-\hr^2 \hd - \hr^2 |G'(\hat z)|^2 \zeta)\, v'_{40}
&= (\hr^2 \hd + \hr^2 |G'(\hat z)|^2 \zeta)
   \Bigl( \hr^{-3}\ha^{in}_{4010}(\hat\theta) + \hr^{-2}\ha^{in}_{4020}(\hat\theta) \\
&\qquad + \hr^{-1}\ha^{in}_{4030}(\hat\theta)
   + \hr^{-1}\log\hr\,\ha^{in}_{4031}(\hat\theta) \Bigr) \\
&\quad - 2\hr\,\partial_{\hr}\bigl(\ha_{4130}\hr^{-1}\bigr) + O(1)
\end{split}
\end{equation}

Taking the $\hat{r}^{-1}$ coefficient of \cref{eq: 3} and using $\hat{a}_{4031}= \hat{a}_{4130}$, we get the relation

\begin{equation}\label{eq: r_1 relation}
  \hat{a}''_{4030}+ \hat{a}_{4030}+\zeta |G'(0)|^2 \hat{a}_{4010}+ 2 \hat{a}_{4130}- 2 \hat{a}_{4031}=0
\end{equation}

By \cref{eq: rhs_1} and \cref{eq: rhs_2}, we only need to make sure that 
$$(\hr^2 \hd + \hr^2 |G'(\hat z)|^2 \zeta)\left( \hat{r}^{-3}\hat{a}^{in}_{4010}(\hat{\theta}) + \hat{r}^{-2}\hat{a}^{in}_{4020}(\hat{\theta}) + \hat{r}^{-1}\hat{a}^{in}_{4030}(\hat{\theta}) +
\hat{r}^{-1}\log \hat{r}\hat{a}_{4031}(\hat{\theta}
) \right) - 2 \hr\, \partial_{\hr} \left( \ha_{4130}\hr^{-1}  \right)$$
is bounded and polyhomogeneous. Indeed, by \cref{eq: r_1 relation} and the equations for $w_{20}$ and $w_{10}$, we have

\begin{equation}
\begin{aligned}
&\big(\hr^2\hd+\hr^2|G'(\hat z)|^2\zeta\big)\Big(\hr^{-3}\ha_{4010}+\hr^{-2}\ha_{4020}+\hr^{-1}\ha_{4030}+\hr^{-1}\log\hr\,\ha_{4031}\Big)\\
&\qquad-2\hr\,\partial_{\hr}\big(\ha_{4130}\hr^{-1}\big)\\
&\quad=\hr^{-3}\big(\ha''_{4010}+9\ha_{4010}\big)+\hr^{-2}\big(\ha''_{4020}+4\ha_{4020}\big)+\hr^{-1}\log\hr\,\big(\ha''_{4031}+\ha_{4031}\big)\\
&\qquad+\hr^{-1}\Big(\ha''_{4030}+\ha_{4030}+\zeta|G'(0)|^2\ha_{4010}-2\ha_{4031}+2\ha_{4130}\Big)+O(1),
\end{aligned}
\label{eq: coeff_terms}
\end{equation}
where $O(1)=\zeta\big(|G'(\hat z)|^2-|G'(0)|^2\big)\hr^{-1}\ha_{4010}+\zeta|G'(\hat z)|^2\big(\ha_{4020}+\hr\,\ha_{4030}+\hr\log\hr\,\ha_{4031}\big)$ is bounded.

The complete singular sum must be transformed before its coefficients are collected. In the straight boundary chart its $\hat r^{-3}$ and $\hat r^{-2}$ coefficients satisfy the homogeneous angular equations and zero boundary conditions, so $\hat a_{4010}$ and $\hat a_{4020}$ are multiples of $\sin3\hat\theta$ and $\sin2\hat\theta$, respectively. The raw coefficient $a_{4020}$ need not vanish on the limiting rays: its boundary values contain the curvature correction. Thus it cannot be assumed to be a multiple of $\sin\theta$. Matching gives $\hat a_{4031}=\hat a_{4130}$, a multiple of $\sin\hat\theta$, so the $\hat r^{-1}\log\hat r$ coefficient also vanishes. The remaining $\hat r^{-1}$ coefficient is exactly~\eqref{eq: r_1 relation}. Hence the displayed residual is bounded and polyhomogeneous.

Therefore, $v'_{40}$ is a bounded polyhomogenous solution and $v_{40}^{model}$ satisfies the predetermined asymptotics.

Take $v_{40}^{model}$ after change of variable from $(\hr, \hat{\theta})$ to $(r, \theta)$, we can define $v_{40}^{(0)}$ such that 
$$v_{40}^{(0)}:=\chi(r)\cdot v_{40}^{model}. $$

\[
\begin{aligned}
 F_{40}&=-\frac{2}{r}\partial_rv_{41}
          -q(\log r)\alpha_{41}-(-\Delta-\zeta)v_{40}^{(0)},\\
 \beta_{40}&=\int_{O_+}q(\log r)v_{41}
                  -\int_{O_+}qv_{40}^{(0)},\\
 \begin{pmatrix}-\Delta-\zeta&q\\q^*&0\end{pmatrix}
 \binom{v_{40}^{(1)}}{\alpha_{40}}
     &=\binom{F_{40}}{\beta_{40}}.
\end{aligned}
\]
\[
\begin{aligned}
 \alpha_{40}
 &= (\zeta-\lambda_0)\int_{O_+}u_0v_{40}^{(1)}
                  +\int_{O_+}u_0F_{40}\\
 &=\int_{O_+}v_{00}(x;\zeta)F_{40}(x;\zeta)\,dx
                  +\alpha_{00}(\zeta)\beta_{40}.
\end{aligned}
\]
The pairings are understood via Green's identity as for $\alpha_{20}$. 
 Solve out $v_{40}^{(1)}$ using the invertibility of $\mathcal P_0(\zeta)$ as in the steps above. For $v_{40}^{ex}$, the prescribed asymptotic coefficients are $a_{4010}^{ex}$, $a_{4020}^{ex}$, $a_{4031}^{ex}$ and $a_{4030}^{ex}$ from $w_{20}$, $w_{31}$ and $w_{30}$.

\subsubsection{$w_{4k'}$}
For the front face side, none of our predetermined asymptotics has a non-zero $(\log r)^2$ terms yet, so the highest potentially nonzero logarithmic row is $w_{41}$. With prescribed growth coefficients $a_{2041}(\theta)$ and $a_{4041}(\theta)$, we have to solve $w_{41}$ satisfying 
\begin{equation}
\begin{split}
-\tilde\Delta w_{41} &= 0,\\
w_{41}\big|_{\theta_\pm} &= -{\sigma}_\pm\, d_1^{\pm}\,{R}\,\partial_\theta w_{31}\big|_{\theta_\pm},
\qquad {R}>1,\\
w_{41} &\sim a_{2041}(\theta)\,{R^2}
  + a_{4041}(\theta) + \sum_{j\geq 5,\, j'\geq 0} {R}^{\,4-j}(-\log {R})^{j'}\, a_{jj'41}(\theta),
  \qquad {R} \to \infty.
\end{split}
\end{equation}
where $a_{jj'41}(\theta)$ where $j\geq 5$ are yet to be determined. We solve $w_{41}$ by decomposing into 3 components $w_{41}= w_{41}^{(0)}+ w_{41}^{(1)} + w_{41}^{(2)}$, where we define 
$$w_{41}^{(0)}:=\phi({R}) \cdot \left ( a_{2041}(\theta)\,{R^2}
  + a_{4041}(\theta) \right ). $$

Then, $w_{41}^{(1)}$ and $w_{41}^{(2)}$ will respectively satisfy the equation 
\begin{equation}
    \begin{split}
        -\tilde \Delta w_{41}^{(1)} &= \tilde\Delta w_{41}^{(0)}\\
        w_{41}^{(1)}({R}, \theta_{\pm})&=0\\
        w_{41}^{(1)} & \sim  \sum_{j\geq 5,\, j'\geq 0} {R}^{\,4-j}(-\log {R})^{j'}\, b_{jj'41}(\theta), \quad {R} \to \infty  
    \end{split}
\end{equation}

\begin{equation}
\begin{split}
-\tilde\Delta w_{41}^{(2)} &= 0,\\
w_{41}^{(2)}({R},\theta_{\pm}) &= -{\sigma}_{\pm}d_1^{\pm}\,{R}\,\partial_\theta w_{31}
  - w_{41}^{(0)}\big|_{\theta=\theta_\pm},\\
w_{41}^{(2)} &\sim \sum_{j\geq 5,\, j'\geq 0} {R}^{\,4-j}(-\log{R})^{j'}\, c_{jj'41}(\theta),
  \qquad {R}\to\infty.
\end{split}
\end{equation}

The source for $w_{41}^{(1)}$ is compactly supported. The boundary data for $w_{41}^{(2)}$ inherit from $w_{31}$ the compatible even-power parity at the two ends of each semicircle. Consequently both corrections are log-free at infinity and contribute only to $a_{j041}$ with $j\geq5$. On top of that, we also have that $w_{41}^{(2)}|_{\tilde \Gamma}\sim O({R}^{-1}) $ as ${R} \to \infty$ by the asymptotics described coming from outside of the front face in \cref{sec: equation_faces}. 

For $k'=0$, the prescribed terms in the general formula for $w_{40}$ are $a^{in}_{0040}$, $a_{2040}$, $a_{3040}$, $a_{4040}$ and $a_{4140}$, with $a_{3040}=0$ here. Solve for $w_{40}$ such that
\begin{equation}
    \begin{split}
        -\Tilde{\Delta}w_{40} &= \zeta w_{20}+ \frac{2}{{R}} \partial_{{R}} w_{41}\\
    w_{40}\big|_{\theta_\pm} ={}& -\sigma_\pm d_1^{\pm}\,{R}\,\partial_\theta w_{30}
-{R}^{2}\Big(\sigma_\pm d_2^{\pm}\,\partial_\theta+\tfrac{(d_1^{\pm})^2}{2}\,\partial_\theta^{2}\Big)w_{20}\\
&-{R}^{3}\Big(\sigma_\pm d_3^{\pm}\,\partial_\theta+d_1^{\pm}d_2^{\pm}\,\partial_\theta^{2}+\sigma_\pm\tfrac{(d_1^{\pm})^3}{6}\,\partial_\theta^{3}\Big)w_{10},
\qquad {R}>1 , \\
        w_{40} &\sim a_{0040}{R}^4 + a_{2040}{R}^2 + a_{3040}{R} + a_{4040}-a_{4140}\log {R}\\
        &\qquad+ \sum_{j\geq 5,\, j'\geq 0} {R}^{\,4-j}(-\log {R})^{j'}\, a_{jj'40}(\theta),
    \end{split}
\end{equation}
 where $a_{jj'40}(\theta)$ for $j\geq 5$ are to be determined. 
Decompose $w_{40}$ into 3 functions, $w_{40}= w_{40}^{(0)}+w_{40}^{(1)}+ w_{40}^{(2)}$, where $w_{40}^{(1)}$ and $w_{40}^{(2)}$ satisfy 
\begin{equation}
    \begin{split}
        -\Tilde{\Delta}w_{40}^{(1)} &= \zeta w_{20}+ \frac{2}{{R}} \partial_{{R}} w_{41} + \tilde{\Delta} w_{40}^{(0)}\\
    w_{40}^{(1)}({R}, \theta_{\pm}) &=0\\
        w_{40}^{(1)}&\sim \sum_{j\geq 5,\, j'\geq 0} {R}^{\,4-j}(-\log {R})^{j'}\, b_{jj'40}(\theta), 
    \end{split}
\end{equation}

\begin{equation}
    \begin{split}
        -\Tilde{\Delta}w_{40}^{(2)} &= 0\\
    w^{(2)}_{40}\big|_{\theta_\pm} ={}& -\sigma_\pm d_1^{\pm}\,{R}\,\partial_\theta w_{30}
-{R}^{2}\Big(\sigma_\pm d_2^{\pm}\,\partial_\theta+\tfrac{(d_1^{\pm})^2}{2}\,\partial_\theta^{2}\Big)w_{20}\\
&-{R}^{3}\Big(\sigma_\pm d_3^{\pm}\,\partial_\theta+d_1^{\pm}d_2^{\pm}\,\partial_\theta^{2}+\sigma_\pm\tfrac{(d_1^{\pm})^3}{6}\,\partial_\theta^{3}\Big)w_{10}
\;-\;w^{(0)}_{40}\big|_{\theta_\pm},\\
        w_{40}^{(2)} &\sim  \sum_{j\geq 5,\, j'\geq 0} {R}^{\,4-j}(-\log {R})^{j'}\, c_{jj'40}(\theta), 
    \end{split}
\end{equation}
where 
\[
w^{(0)}_{40}=\phi({R})\Big(a_{0040}{R}^4+a_{2040}{R}^2+a_{3040}{R}+a_{4040}-a_{4140}\log{R}\Big),
\]
with the coefficients taken from the interior ($0<\theta<\pi$) or exterior ($\pi<\theta<2\pi$) side of the face.
$w_{40}^{(2)}$ contributes to the coefficients $a_{jj'40}$ with $j\geq5$. Its boundary data inherit logarithms from $w_{30}$, so harmonicity does not eliminate the terms with $j'>0$. 
Similarly as before, $w_{40}^{(2)}|_{\tilde \Gamma}\sim O({R}^{-1})$ as ${R} \to \infty$, compatible with the required asymptotics condition.

\section{Explicit example when $\Gamma$ is a circle}\label{appendix:circle}

% Replacement for the BODY of Appendix B, following the supplied TeX.
% Retains the manuscript's custom columns, colours, and \W/\V macros.
% Retains the original labels eq:w30 and eq:w40 and external \cref references.
% Paste after the existing Appendix B heading; no new preamble is needed.

In this section, we explicitly compute the first few $v_{jj'}$ and $w_{kk'}$ along with their asymptotic coefficients for $\Gamma=\{|w-i|=1\}$ and $\Omega=\{|w-i|<1\}$. As in \cref{appendix:firstfour}, we use the horizontal aperture
\[
I_{-\epsilon,\epsilon}
 :=\{x+i(1-\sqrt{1-x^2}):-\epsilon<x<\epsilon\},
\qquad \Gamma_\epsilon:=\Gamma\backslash I_{-\epsilon,\epsilon}.
\]

\begin{figure}[!h]
    \centering
    \includegraphics[width=0.8\linewidth]{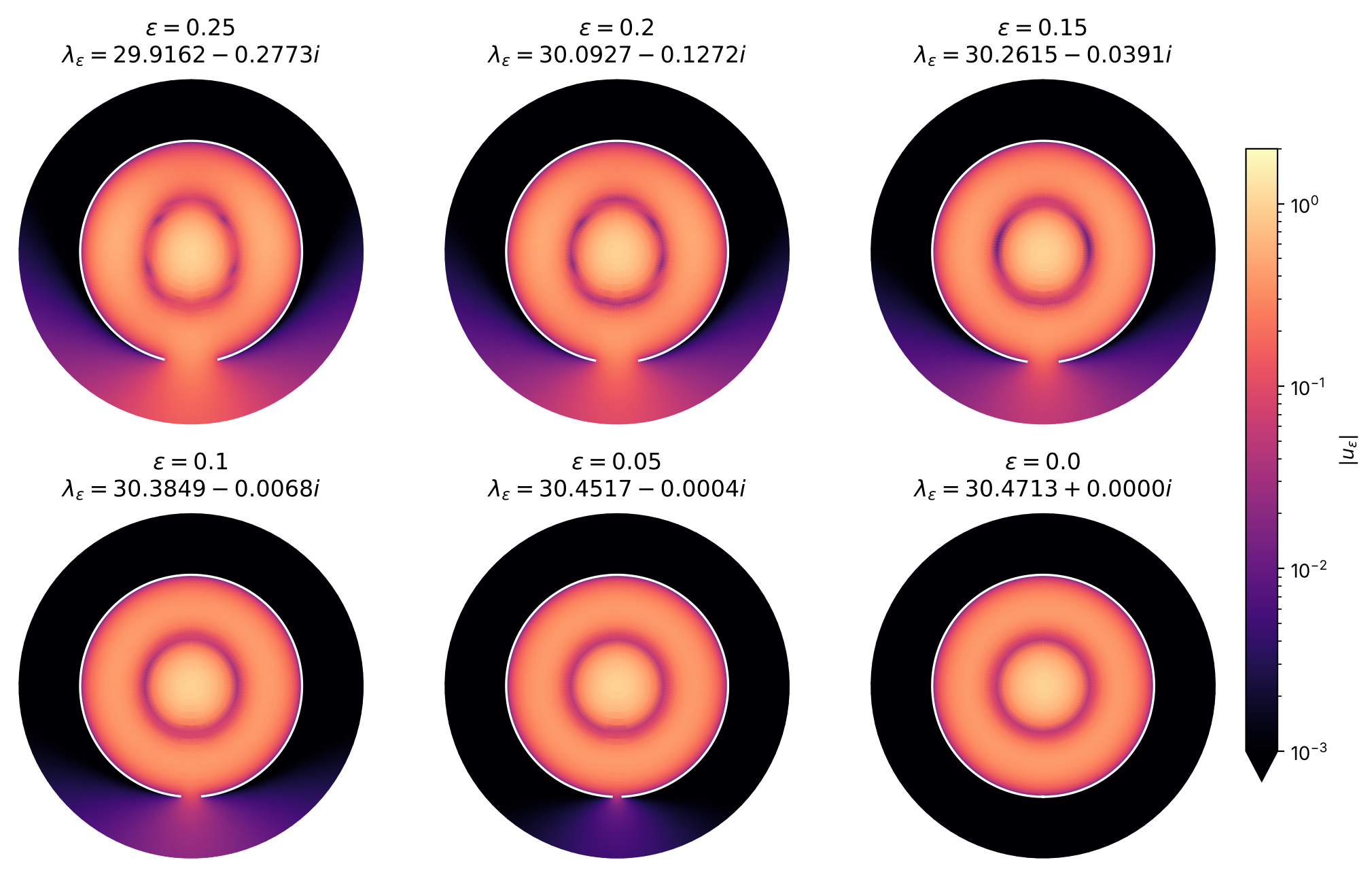}
    \caption{As the gap shrinks, $u_\epsilon$ approaches $u_0= J_0(j_{0,2}\rho)$ in the cavity. The modes in each plot are normalized by $u_\epsilon(i)=1$.  $|u_\epsilon|$ is plotted using a logarithmic color scale in the range $10^{-3}$ to $2$ with anything below $10^{-3}$ is plotted in black. For $u_0$, the region beyond the disk are trivial.}
    \label{fig:u_epsilon}
\end{figure}

\begin{figure}[!h]
    \centering
    \includegraphics[width=0.9\linewidth]{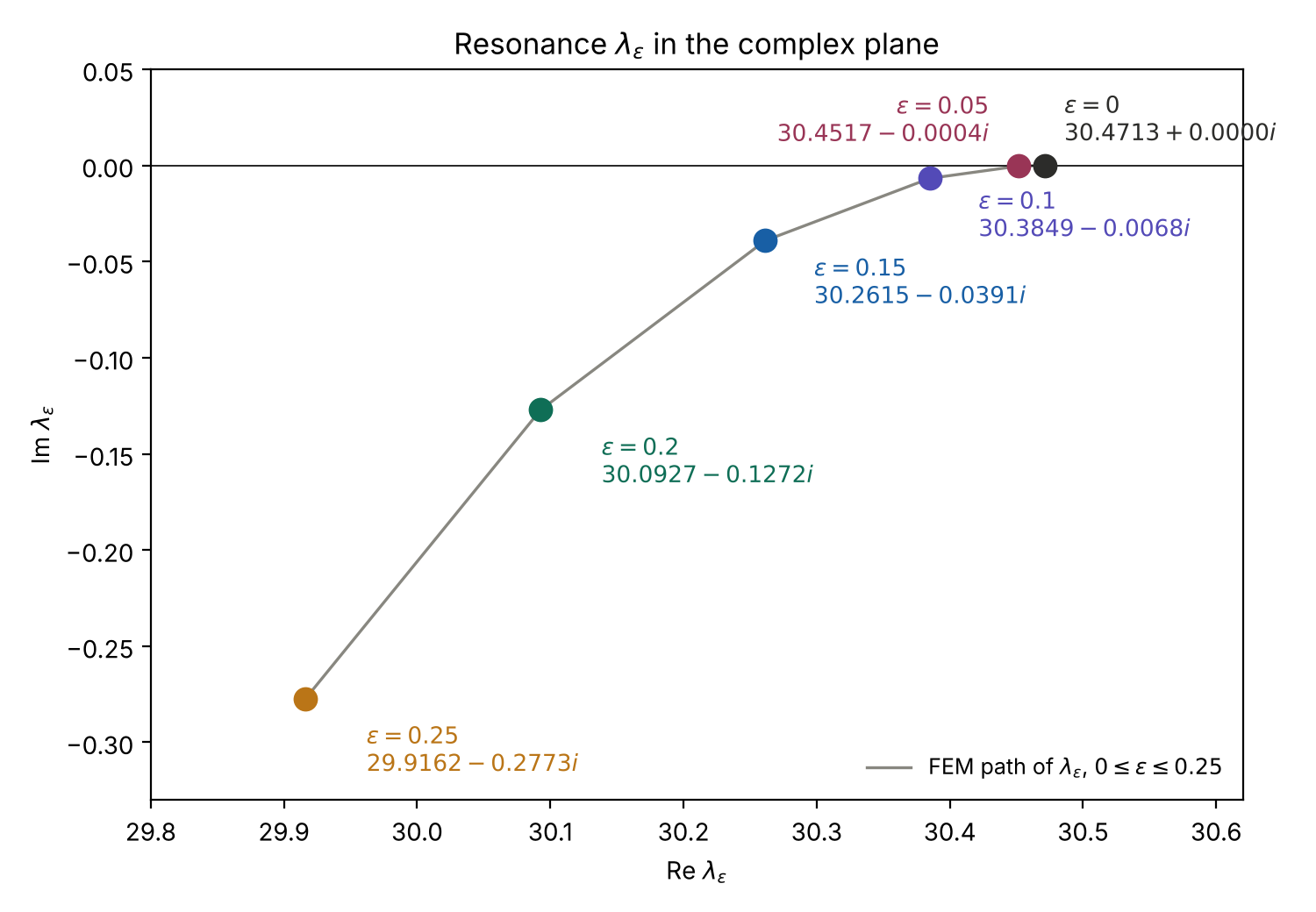}
    \caption{As $\epsilon \to 0$, $\lambda_\epsilon$ approaches $\lambda_0= 30.4713$. }
    \label{fig:lambda_epsilon}
\end{figure}

Here using finite element method we include the following numerical data. We choose the closed-cavity eigenvalue $\lambda_0=j_{0,2}^2\approx 30.4713$, and the corresponding eigenfunction as $u_0= J_0(j_{0,2} |w-i|)$. Note $\lambda_0$ has multiplicity 1. We plot the resonance state and resonance over $\epsilon=0.25, 0.2, 0.15, 0.1, 0.05, 0$ in Figure~\ref{fig:u_epsilon} and Figure~\ref{fig:lambda_epsilon}. The figures show that the `leakage' of $u_\epsilon$ from the opening diminishes as the gap in the boundary shrinks.  

Near the boundary face, consider the local conformal map $F(z)=\frac{2z}{2+iz}$. We keep the original collision coordinates $\tlz=w/\epsilon={R}e^{i\theta}$. The actual tips and the half-width of their image under $F(w)/\epsilon$ are
\[
\tlz_\pm(\epsilon)=\pm1+i\frac{1-\sqrt{1-\epsilon^2}}{\epsilon},
\qquad
a_\epsilon=\frac{2}{1+\sqrt{1-\epsilon^2}}
           =1+\frac{\epsilon^2}{4}+O(\epsilon^4).
\]

Put $k=j_{0,\ell}$, $\zeta=\lambda_0=k^2$, $\varrho=|w-i|$, $u_0=J_0(k\varrho)$, $c=kJ_1(k)$ and $N=\pi J_1(k)^2=\pi c^2/\zeta$. To choose a compactly supported $q$, let
\[
b(t)=\begin{cases}e^{-1/t},&t>0,\\0,&t\leq0,\end{cases}
\qquad
\chi_o(\varrho)=\frac{b(4\varrho-2)}{b(4\varrho-2)+b(3-4\varrho)},
\qquad \chi_i=1-\chi_o,
\]
and define
\begin{align*}
h_b(\varrho)&=\frac{\varrho J_1(k\varrho)}{2kN}
       +\frac{kY_1(k)}{4c}J_0(k\varrho)-\frac14Y_0(k\varrho),\\
a_q&=\frac{\int_\Omega\chi_o h_bu_0}{\int_\Omega\chi_i u_0^2},
\qquad h=\chi_o h_b-a_q\chi_i u_0,\\
q&=\frac{u_0}{N}+(-\Delta-\zeta)h,
\qquad \mu=\int_\Omega qh.
\end{align*}
Here $Y_n$ is the Bessel function of the second kind, and $\chi_oh_b$ is extended by zero near $\varrho=0$. The Bessel identities give
\[
(-\Delta-\zeta)h_b=-u_0/N,\qquad
h_b(1)=h_b'(1)=h_b''(1)=0,\qquad \int_\Omega hu_0=0.
\]
Consequently $q\in C_c^\infty(\Omega;\mathbb R)$, $\operatorname{supp}q\subset\{\varrho\leq3/4\}$ and $\int_\Omega qu_0=1$. 

Referring to \cref{sec: equation_faces}, we introduce parametrizations $(r,g^+(r))$ and $(r,g^-(r))$ for the right and left branches near the aperture, respectively. Here $g^\pm$ denote the actual angles, with Taylor expansions at $r=0$
$$g^{+}(r) = \arcsin \left( \frac{r}{2}\right) = \frac{r}{2}+ \frac{r^3}{48}+ \frac{3r^5}{1280}+O(r^7), \qquad |r|<2$$
$$g^{-}(r)= \pi - \arcsin \left( \frac{r}{2}\right) = \pi - \left ( \frac{r}{2}+ \frac{r^3}{48}+ \frac{3r^5}{1280}+O(r^7)\right ), \qquad |r|<2. $$

Therefore, for $k= 0, \dots, 4$, we compute the boundary condition for $w_{kk'}$. 
For ${R}>1$, $\theta_+=0$, $\theta_-=\pi$, ${\sigma}_\pm=\pm1$, with all right-hand sides evaluated at $({R},\theta_\pm)$, separately on both banks of each ray:
\begin{align}
    w_{0k'}({R},\theta_\pm) &= 0, \\
    w_{1k'}({R},\theta_\pm) &= -{\sigma}_\pm\frac{{R}}{2}\,\partial_\theta w_{0k'}, \\
    w_{2k'}({R},\theta_\pm) &= -{\sigma}_\pm\frac{{R}}{2}\,\partial_\theta w_{1k'}
        - \frac{{R}^2}{8}\,\partial_\theta^2 w_{0k'}, \\
    w_{3k'}({R},\theta_\pm) &= -{\sigma}_\pm\frac{{R}}{2}\,\partial_\theta w_{2k'}
        - \frac{{R}^2}{8}\,\partial_\theta^2 w_{1k'}
        - {\sigma}_\pm\frac{{R}^3}{48}\big(\partial_\theta+\partial_\theta^3\big) w_{0k'}, \\
    w_{4k'}({R},\theta_\pm) &= -{\sigma}_\pm\frac{{R}}{2}\,\partial_\theta w_{3k'}
        - \frac{{R}^2}{8}\,\partial_\theta^2 w_{2k'}
        - {\sigma}_\pm\frac{{R}^3}{48}\big(\partial_\theta+\partial_\theta^3\big) w_{1k'} \notag\\
        &\quad - \frac{{R}^4}{384}\big(4\partial_\theta^2+\partial_\theta^4\big) w_{0k'}.
\end{align}

 We illustrated what the total space looks like given that we have this domain in \cref{fig:eigenvalue_problem}. The table below shows the computed $w_{kk'}$ and $(v_{jj'}, \alpha_{jj'})$ for the first 4 steps, along with their asymptotics coefficients in the next 2 tables.

\textbf{Notation.} $k=j_{0,\ell}$, $\zeta=\lambda_0=k^2$, $c=kJ_1(k)$, $u_0=v_{00}^{in}=J_0(k\varrho)$, with the compact $q$ defined above.
Outer variables: $w=re^{i\theta}$, $\varrho=|1+iw|$, $C_n=\Re\big((1+iw)^n\big)/\varrho^{n}$, and
\begin{align*}
\mathcal S&=\sum_{n\geq1}\frac{J_n(k\varrho)}{J_n(k)}C_n, &
\mathcal M&=\sum_{n\geq1}n^{2}\frac{J_n(k\varrho)}{J_n(k)}C_n,\\
\mathcal H&=\frac{H^{(1)}_0(k\varrho)}{H^{(1)}_0(k)}+2\sum_{n\geq1}\frac{H^{(1)}_n(k\varrho)}{H^{(1)}_n(k)}C_n, &
\mathcal M^{H}&=\sum_{n\geq1}n^{2}\frac{H^{(1)}_n(k\varrho)}{H^{(1)}_n(k)}C_n .
\end{align*}
The interior and exterior solutions with a dipole $\pm\gamma\,\frac{\sin\theta}{r}$ at the gap are
\[
\begin{aligned}
\mathcal D(\gamma)&=\gamma\Big[\mathcal S+\tfrac{k}{2c}\varrho J_1(k\varrho)
       -\tfrac{1}{2c}u_0-\pi c h+\pi c\mu u_0\Big],\\
\mathcal E(\gamma)&=\tfrac{\gamma}{2}\,\mathcal H .
\end{aligned}
\]
They satisfy $(-\Delta-\zeta)\mathcal D(\gamma)=-\pi c\gamma q$, $\int_\Omega q\mathcal D(\gamma)=0$ and $\int_\Omega q\mathcal M=0$.
Inner variables: $\tlz={R} e^{i\theta}$, $s=\sqrt{\tlz^{2}-1}$ ($s\sim\pm\tlz$ on the interior/exterior side), $t=\tlz+s$. Choose $s$ with positive imaginary part on the aperture, so that $0<\arg t<\pi$.
Constants (with $q^*u_\epsilon=1$ and the original logarithmic convention):
\begin{align*}
E_0&=\sum_{n\geq1}\Big(\tfrac{kJ_{n+1}(k)}{2J_n(k)}-\tfrac{k^{2}}{4(n+1)}\Big), &
E^{e}&=\sum_{n\geq1}\Big(2n-\tfrac{kH^{(1)}_{n+1}(k)}{H^{(1)}_n(k)}-\tfrac{k^{2}}{2n}\Big),\\
B^{c}&=c\Big(-\tfrac18+\tfrac{E_0}{2}-\tfrac{\zeta}{8}+\tfrac{N\zeta\mu}{4}\Big), &
B^{e}&=\tfrac{c}{8}\Big(\tfrac{kH^{(1)}_1(k)}{H^{(1)}_0(k)}-2E^{e}\Big),\\
\alpha_3&=\tfrac{\zeta c}{192}-\tfrac{c}{24}, &
\alpha_1&=\tfrac{B^{c}}{2}+\tfrac{\zeta c}{32}+\tfrac{\zeta c}{16}\log2-\tfrac{c}{8},\\
\beta_1&=\tfrac{B^{e}}{2}-\tfrac{\zeta c}{64}-\tfrac{\zeta c}{16}\log2, &
A_1&=\tfrac{B^{c}-B^{e}}{4}+\tfrac{\zeta c}{16}\log2+\tfrac{\zeta c}{128}+\tfrac{c}{16},\\
\gamma_0&=A_1+\tfrac{c}{32}+\tfrac{\zeta c}{128}.
\end{align*}
$B^{c}$ and $B^{e}$ are the coefficients of $r\sin\theta$ in $v^{in}_{20}$ and $v^{ex}_{20}$; $B^{e}$ is complex because of the outgoing condition. Complex constants multiply the displayed real or imaginary parts from outside those operators.
\begin{center}
\footnotesize
\renewcommand{\arraystretch}{1.7}
\setlength{\tabcolsep}{4pt}
\begin{tabular}{Ic?L{3.05cm}IL{2.05cm}?L{3.45cm}IL{2.25cm}?C{1.05cm}IC{1.05cm}I}
\hline
\multirow{2}{*}{Step} & \multicolumn{2}{c?}{$w_{nk'}$} & \multicolumn{2}{c?}{$v_{nj'}$} & \multicolumn{2}{c|}{$\alpha_{nj'}$}\\
\cline{2-7}
 & \multicolumn{1}{cI}{$k'=0$} & \multicolumn{1}{c?}{$k'=1$} & \multicolumn{1}{cI}{$j'=0$} & \multicolumn{1}{c?}{$j'=1$} & $j'=0$ & $j'=1$\\
\noalign{\hrule height 1.2pt}
$k=j=0$ & \W$w_{00}=0$ & \W -- &
\V$\begin{aligned}[t]v^{in}_{00}&=J_0(k\varrho)\\ v^{ex}_{00}&=0\end{aligned}$ & \V -- & \V$0$ & \V --\\
\noalign{\hrule height 1.2pt}
$k=j=1$ & \W$w_{10}=\tfrac{c}{2}\Im t$ & \W -- & \V$v_{10}=0$ & \V -- & \V$0$ & \V --\\
\noalign{\hrule height 1.2pt}
$k=j=2$ & \W$w_{20}=-\tfrac{c}{4}\Re\Big(\tlz^{2}+\tfrac{\tlz^{3}}{s}\Big)$ & \W -- &
\V$\begin{aligned}[t]v^{in}_{20}&=\mathcal D\big(\tfrac{c}{4}\big)\\ v^{ex}_{20}&=\mathcal E\big(\tfrac{c}{4}\big)\end{aligned}$ & \V -- & \V$\tfrac{\pi c^{2}}{4}$ & \V --\\
\noalign{\hrule height 1.2pt}
$k=j=3$ & \W$w_{30}$: see \eqref{eq:w30} & \W$w_{31}=-\tfrac{\zeta c}{8}\Im s$ & \V$v_{30}=0$ & \V -- & \V$0$ & \V --\\
\noalign{\hrule height 1.2pt}
$k=j=4$ & \W$w_{40}$: see \eqref{eq:w40} & \W$w_{41}=\tfrac{\zeta c}{16}\Re\tfrac{\tlz^{3}}{s}$ &
\V$\begin{aligned}[t]v^{in}_{40}&=-\tfrac{c}{32}\mathcal M+\mathcal D(\gamma_0)\\
 &\quad +(\log r)v^{in}_{41}\\
 v^{ex}_{40}&=-\tfrac{c}{32}\mathcal M^{H}+\mathcal E(\gamma_0)\\
 &\quad +(\log r)v^{ex}_{41}\end{aligned}$ &
\V$\begin{aligned}[t]v^{in}_{41}&=\mathcal D\big(-\tfrac{\zeta c}{16}\big)\\ v^{ex}_{41}&=\mathcal E\big(-\tfrac{\zeta c}{16}\big)\end{aligned}$ &
\V$\pi c\,\gamma_0$ & \V$-\tfrac{\pi\zeta c^{2}}{16}$\\
\noalign{\hrule height 1.2pt}
\end{tabular}
\end{center}
A dash means that the level does not occur at that step. With the original convention
\[
u_\epsilon\sim\sum_{j,j'}\epsilon^j\bigl(\log(\epsilon/r)\bigr)^{j'}v_{jj'},
\qquad
u_\epsilon\sim\sum_{k,k'}\epsilon^k(\log r)^{k'}w_{kk'},
\]
the $v_{40}$ entries include $(\log r)v_{41}$ and satisfy
$\int_\Omega qv^{in}_{40}=\int_\Omega q(\log r)v^{in}_{41}$.
The longer inner solutions:
\begin{equation}\label{eq:w30}
\begin{split}
w_{30}={}&-\tfrac{\zeta c}{16}\big({R}^{2}\Im t+2\tilde y\log|t|\big)+\alpha_3\Im t^{3}+\alpha_1\Im t+\beta_1\Im\tfrac1t\\
&+\tfrac{\zeta c}{8}\log{R}\,\Im s+\tfrac{c}{16}\Im\Big(\tfrac1{s^3}-\tfrac2s\Big),
\end{split}
\end{equation}
\begin{equation}\label{eq:w40}
\begin{split}
w_{40}={}&\tfrac{\zeta c}{8}\,\tilde y\,\Im\Big(\tfrac{\tlz^{3}}{3}+\tfrac{s^{3}}{3}+s\Big)
+\tfrac{\zeta c}{32}\Re\big(\tlz^{3}T+2\tlz^{2}\log t\big)\\
&-\tfrac{3\alpha_3}{2}\Re\big(\tlz\,t^{2}T\big)-\tfrac{\alpha_1}{2}\Re\big(\tlz T\big)
+\tfrac{\beta_1}{2}\Re\tfrac{\tlz T}{t^{2}}\\
&-\tfrac{c}{32}\Re\Big(4\tlz^{4}+\tfrac{9\tlz^{5}}{s}-\tfrac{8\tlz^{7}}{s^{3}}+\tfrac{3\tlz^{9}}{s^{5}}+\tfrac{\tlz^{5}-5\tlz^{3}}{s^{5}}\Big)
+\tfrac{\pi\zeta c}{32}\Im\big(\tlz^{2}\big)-\tfrac{\zeta c}{16}\log{R}\,\Re\tfrac{\tlz^{3}}{s},
\end{split}
\end{equation}
where $\tilde y=\Im\tlz$ and $T=\tlz+\tlz^{2}/s$. The rational corrections use $a_\epsilon=1+\epsilon^2/4+O(\epsilon^4)$; the combinations $w_{30}+(\log R)w_{31}$ and $w_{40}+(\log R)w_{41}$ are smooth at $\tlz=0$.

We will separate each asymptotics $a_{jj'kk'}$ into $a_{jj'kk'}^{in}= a_{jj'kk'}|_{0<\theta<\pi} $ and $a_{jj'kk'}^{ex}=a_{jj'kk'}|_{\pi<\theta<2\pi}$. Here, we have $J_0=J_1=J_2=J_3=0$, $J_4=1$ and $K_0=K_1=K_2=0$ and $K_3=K_4=1$. 

The matching convention for these tables is
\[
v_{jj'}\sim\sum_{k,k'}r^{k-j}(\log r)^{k'}a_{jj'kk'},
\qquad
w_{kk'}\sim\sum_{j,j'}R^{k-j}(-\log R)^{j'}a_{jj'kk'}.
\]

\subsection*{Interior asymptotics coefficients, $a_{jj'kk'}^{in}, \:0<\theta<\pi$}
\begin{center}\footnotesize
\renewcommand{\arraystretch}{1.8}\setlength{\tabcolsep}{2.5pt}
\begin{tabular}{|c|c?A?A?A?A|A?A|A|}\hline
\multicolumn{2}{|c?}{\multirow{2}{*}{$j\,\backslash\,k$}} & $k=0$ & $k=1$ & $k=2$ & \multicolumn{2}{c?}{$k=3$} & \multicolumn{2}{c|}{$k=4$}\\ \cline{3-9}
\multicolumn{2}{|c?}{} & $k'=0$ & $k'=0$ & $k'=0$ & $k'=0$ & $k'=1$ & $k'=0$ & $k'=1$\\ \noalign{\hrule height 1.2pt}
$j=0$ & $j'=0$ & \V$0$ & \V$c\sin\theta$ & \V$-\tfrac{c}{2}\cos2\theta$ & \V$a^{in}_{0030}$ & \V$0$ & \V$a^{in}_{0040}$ & \V$0$\\
\noalign{\hrule height 1.2pt}
$j=1$ & $j'=0$ & \W$0$ & \V$0$ & \V$0$ & \V$0$ & \V$0$ & \V$0$ & \V$0$\\
\noalign{\hrule height 1.2pt}
$j=2$ & $j'=0$ & \W$0$ & \W$\tfrac{c}{4}\sin\theta$ & \V$-\tfrac{c}{8}$ & \V$B^{c}\sin\theta$ & \V$-\tfrac{\zeta c}{8}\sin\theta$ & \V$a^{in}_{2040}$ & \V$\tfrac{\zeta c}{16}\cos2\theta$\\
\noalign{\hrule height 1.2pt}
$j=3$ & $j'=0$ & \W$0$ & \W$0$ & \W$0$ & \V$0$ & \V$0$ & \V$0$ & \V$0$\\
\noalign{\hrule height 1.2pt}
\multirow{2}{*}{$j=4$} & $j'=0$ & \W$0$ & \W$\tfrac{c}{16}\sin3\theta$ & \W$-\tfrac{3c}{32}\cos2\theta$ & \W$a^{in}_{4030}$ & \W$-\tfrac{\zeta c}{16}\sin\theta$ & \V$a^{in}_{4040}$ & \V$\tfrac{\zeta c}{32}$\\
\hhline{~|-|-|-|-|-|-|-|-|}
 & $j'=1$ & \W$0$ & \W$0$ & \W$0$ & \W$-\tfrac{\zeta c}{16}\sin\theta$ & \W$0$ & \V$\tfrac{\zeta c}{32}$ & \V$0$\\
\noalign{\hrule height 1.2pt}
\end{tabular}\end{center}

\subsection*{Exterior asymptotic coefficients, $a_{jj'kk'}^{ex}, \:\pi<\theta<2\pi$}
\begin{center}\footnotesize
\renewcommand{\arraystretch}{1.8}\setlength{\tabcolsep}{2.5pt}
\begin{tabular}{|c|c?A?A?A?A|A?A|A|}\hline
\multicolumn{2}{|c?}{\multirow{2}{*}{$j\,\backslash\,k$}} & $k=0$ & $k=1$ & $k=2$ & \multicolumn{2}{c?}{$k=3$} & \multicolumn{2}{c|}{$k=4$}\\ \cline{3-9}
\multicolumn{2}{|c?}{} & $k'=0$ & $k'=0$ & $k'=0$ & $k'=0$ & $k'=1$ & $k'=0$ & $k'=1$\\ \noalign{\hrule height 1.2pt}
$j=0$ & $j'=0$ & \V$0$ & \V$0$ & \V$0$ & \V$0$ & \V$0$ & \V$0$ & \V$0$\\
\noalign{\hrule height 1.2pt}
$j=1$ & $j'=0$ & \W$0$ & \V$0$ & \V$0$ & \V$0$ & \V$0$ & \V$0$ & \V$0$\\
\noalign{\hrule height 1.2pt}
$j=2$ & $j'=0$ & \W$0$ & \W$-\tfrac{c}{4}\sin\theta$ & \V$\tfrac{c}{8}$ & \V$B^{e}\sin\theta$ & \V$\tfrac{\zeta c}{8}\sin\theta$ & \V$a^{ex}_{2040}$ & \V$-\tfrac{\zeta c}{16}\cos2\theta$\\
\noalign{\hrule height 1.2pt}
$j=3$ & $j'=0$ & \W$0$ & \W$0$ & \W$0$ & \V$0$ & \V$0$ & \V$0$ & \V$0$\\
\noalign{\hrule height 1.2pt}
\multirow{2}{*}{$j=4$} & $j'=0$ & \W$0$ & \W$-\tfrac{c}{16}\sin3\theta$ & \W$\tfrac{3c}{32}\cos2\theta$ & \W$-a^{in}_{4030}$ & \W$\tfrac{\zeta c}{16}\sin\theta$ & \V$a^{ex}_{4040}$ & \V$-\tfrac{\zeta c}{32}$\\
\hhline{~|-|-|-|-|-|-|-|-|}
 & $j'=1$ & \W$0$ & \W$0$ & \W$0$ & \W$\tfrac{\zeta c}{16}\sin\theta$ & \W$0$ & \V$-\tfrac{\zeta c}{32}$ & \V$0$\\
\noalign{\hrule height 1.2pt}
\end{tabular}\end{center}

\noindent
\fcolorbox{gray}{fromw}{\rule{0pt}{6pt}\rule{6pt}{0pt}}\ $k<j$: singular data of $v_{jj'}$, read off from the decaying part of $w_{kk'}$ as ${R}\to\infty$.\\[2pt]
\fcolorbox{gray}{fromv}{\rule{0pt}{6pt}\rule{6pt}{0pt}}\ $k\geq j$: regular coefficients of $v_{jj'}$ as $r\to0$, the growth data for $w_{kk'}$.

\medskip
\noindent Long entries and constants:
\begin{align*}
a^{in}_{0030}&=-\tfrac{\zeta c}{8}\sin\theta+\Big(\tfrac{\zeta c}{24}-\tfrac{c}{3}\Big)\sin3\theta,\\
a^{in}_{0040}&=\tfrac{\zeta c}{24}\cos2\theta+\Big(\tfrac{c}{4}-\tfrac{\zeta c}{24}\Big)\cos4\theta,\\
a^{in}_{2040}&=\tfrac{\zeta c}{16}\sin^{2}\theta-\tfrac{\zeta c}{16}\Big(\theta-\tfrac{\pi}{2}\Big)\sin2\theta-\tfrac{B^{c}}{2}\cos2\theta,\\
a^{ex}_{2040}&=-\tfrac{\zeta c}{16}\sin^{2}\theta+\tfrac{\zeta c}{16}\Big(\theta-\tfrac{3\pi}{2}\Big)\sin2\theta-\tfrac{B^{e}}{2}\cos2\theta,\\
a^{in}_{4030}&=A_1\sin\theta+\tfrac{\zeta c}{128}\sin3\theta,\\
a^{in}_{4040}&=-\tfrac{\gamma_0}{2}+\tfrac{\zeta c}{64}-\tfrac{3\zeta c}{128}\cos2\theta,
\qquad a^{ex}_{4040}=-a^{in}_{4040},\\
A_1&=\tfrac{B^{c}-B^{e}}{4}+\tfrac{\zeta c}{16}\log2+\tfrac{\zeta c}{128}+\tfrac{c}{16},
\qquad \gamma_0=A_1+\tfrac{c}{32}+\tfrac{\zeta c}{128},
\end{align*}
with $B^{c}$, $B^{e}$ as in the summary table.

\textbf{Eigenvalue.} With $N=\pi c^2/\zeta$, spectral derivatives at $\zeta=\lambda_0$ and the compact $q$ held fixed, we have
\[
\partial_\zeta v^{in}_{00}=-Nh+N\mu u_0,\qquad
\alpha_{00}'=N,\qquad \alpha_{00}''=2N^2\mu,\qquad
\alpha_{20}'=\tfrac{N^2\zeta\mu}{2}.
\]
Thus $\lambda_{20}=-\alpha_{20}/N=-\zeta/4$ and $\lambda_{41}=-\alpha_{41}/N=\zeta^2/16$, while
\[
\lambda_{40}=-\frac{\alpha_{40}+\alpha_{20}'\lambda_{20}
                  +\frac12\alpha_{00}''\lambda_{20}^2}{N}
       =-\frac{\zeta\gamma_0}{c}+\frac{N\zeta^2\mu}{16}.
\]
Consequently,
\[
\lambda(\varepsilon)=\zeta-\tfrac{\zeta}{4}\varepsilon^2
 +\tfrac{\zeta^2}{16}\varepsilon^4\log\varepsilon
 +\Big(-\tfrac{\zeta\gamma_0}{c}+\tfrac{N\zeta^2\mu}{16}\Big)\varepsilon^4
 +O\big(\varepsilon^5(1+|\log\varepsilon|)\big).
\]
Inserting $B^c$ and $\gamma_0$ cancels the $\mu$ terms and gives
\[
\lambda_{40}=-\zeta\Big(
 \tfrac1{16}+\tfrac{E_0}{8}-\tfrac{\zeta}{64}
 +\tfrac{\zeta}{16}\log2
 -\tfrac1{32}\tfrac{kH^{(1)}_1(k)}{H^{(1)}_0(k)}
 +\tfrac{E^e}{16}\Big).
\]

\bibliographystyle{plain}
\bibliography{ref, ref2}

\end{document}